\pdfoutput=1
\documentclass[11pt]{article}
\usepackage{amsmath}
\usepackage{amsthm}
\usepackage{amssymb}
\usepackage{amsfonts}
\usepackage{latexsym}
\usepackage{graphicx}
\usepackage{tikz}
\usetikzlibrary{arrows.meta}
\usetikzlibrary{external}
\definecolor{oiblue}{HTML}{0072B2}
\definecolor{oivermillion}{HTML}{D55E00}
\definecolor{oigreen}{HTML}{009E73}
\definecolor{oiorange}{HTML}{E69F00}
\definecolor{oisky}{HTML}{56B4E9}
\definecolor{oipurple}{HTML}{CC79A7}
\definecolor{oiyellow}{HTML}{F0E442}
\usepackage{caption}
\usepackage[pdftex,bookmarks=true,bookmarksnumbered=true]{hyperref}
\usepackage{color}
\usepackage{enumitem}
\graphicspath{ {./figures/} }
\renewcommand{\epsilon}{\varepsilon}
\renewcommand{\rho}{\varrho}
\renewcommand{\phi}{\varphi}

\newcommand{\N}{{\mathbb N}}
\newcommand{\Z}{{\mathbb Z}}
\newcommand{\Q}{{\mathbb Q}}
\newcommand{\R}{{\mathbb R}}
\newcommand{\C}{{\mathbb C}}

\newcommand{\X}{M}
\renewcommand{\P}{{\mathbb P}}

\newcommand{\cA}{{\mathcal A}}
\newcommand{\cB}{{\mathcal B}}
\newcommand{\cC}{{\mathcal C}}
\newcommand{\cD}{{\mathcal D}}

\newcommand{\cM}{{\mathcal M}}

\newcommand{\cP}{{\mathcal P}}
\newcommand{\cQ}{{\mathcal Q}}

\newcommand{\cS}{{\mathcal S}}
\newcommand{\cT}{{\mathcal T}}
\newcommand{\cU}{{\mathcal U}}
\newcommand{\cV}{{\mathcal V}}
\newcommand{\cW}{{\mathcal W}}
\newcommand{\cX}{{\mathcal X}}

\newcommand{\gpart}[1]{\langle\!\langle #1 \rangle\!\rangle}
\begin{document}
\newtheorem{definition}{Definition}[section]
\newtheorem{theorem}[definition]{Theorem}
\newtheorem{proposition}[definition]{Proposition}
\newtheorem{corollary}[definition]{Corollary}
\newtheorem{lemma}[definition]{Lemma}
\newtheorem{hypothesis}[definition]{Hypothesis}
\newtheorem{remark}[definition]{Remark}
\newtheorem{conjecture}[definition]{Conjecture}
\newtheorem{problem}[definition]{Problem}
\newtheorem{assumption}[definition]{Assumption}
\title{Global dynamics via multivector fields on Lefschetz complexes}
\author{ Justin Thorpe\thanks{
   Department of Mathematical Sciences,
   George Mason University,
   Fairfax, Virginia 22030,
   USA
   ({\tt jthorpe3@gmu.edu}).}
\and Thomas Wanner\thanks{
   Department of Mathematical Sciences,
   George Mason University,
   Fairfax, Virginia 22030,
   USA
   ({\tt twanner@gmu.edu}). Corresponding author.}
}
\date{\today}
\maketitle
\begin{abstract} 
Combinatorial topological dynamics provides a Conley theory for
multivector fields on finite spaces. Here we use this theory
to study the global dynamics of classical flows. Starting from an
arbitrary finite cellular decomposition of a compact region in phase
space, which only has to be transverse to the flow along its boundary
up to external tangencies, we show that the flow induces a canonical
finest multivector field on the underlying Lefschetz complex. This
construction is based on a general result which guarantees, for any
prescribed collection of dynamical transitions, the existence of a unique
minimal multivector field realizing them, and it requires no transversality
in the interior of the region. We prove that every locally closed union
of multivectors gives rise to an isolating block for the flow, whose exit
set and Conley index can be computed combinatorially. In particular, the
Morse sets of the combinatorial dynamics give rise to isolating blocks
with the same Conley index. Under a mild additional boundary condition,
coupling the multivector field to the reversed flow yields a unique finest
multivector field whose multivectors are strong isolating blocks. Based on
a generalized notion of brick decompositions, this leads to a criterion
for the existence of periodic orbits in which, apart from one dynamical
hypothesis on the individual multivectors, all assumptions can be verified
combinatorially, once the dynamical transitions have been over-approximated.
Our results are dimension-independent, and they contain
the earlier approach based on admissible flows as a special case.


\end{abstract}
\newpage
\setcounter{tocdepth}{2}
\tableofcontents
\section{Introduction}
\label{sec:intro}
Nonlinear differential equations are fundamental models in the applied sciences,
yet the rigorous mathematical analysis of their global dynamics remains challenging.
This is especially true in parameter-dependent problems. Among the more useful techniques,
topological methods stand out as being both robust and capable of encoding
global information. In particular, Conley theory~\cite{conley:78a}, which
generalizes ideas from Morse theory, leads to global
decompositions of the dynamics into recurrent and gradient behavior, called
Morse decompositions. Their Morse sets are compact isolated invariant sets
which contain all recurrent dynamics, such as equilibria, periodic solutions,
or chaotic attractors. Outside the Morse sets the dynamics is gradient-like,
and one obtains a flow-induced ordering of the Morse sets via a partial order.

For the vast majority of systems, Morse decompositions can only be found
with the help of computers. Based on a combinatorial description of phase
space, for example through a triangulation, one can try to
identify isolating neighborhoods for the Morse sets as unions of cells. In
the pioneering work~\cite{eidenschink:95a}, a triangulation is adapted to the
flow until the flow crosses every face of codimension one transversally, and
isolating neighborhoods are then found via a strongly connected components
computation. Since this construction can fail, especially in three dimensions,
it was proposed in~\cite{boczko:etal:07a} to merge simplices across
non-transverse faces into polygonal regions, and more general boundary shapes
and random perturbations were considered in~\cite{cochran:etal:13a,
stephens:wanner:14a}. Common to all of these approaches is that the detected 
recurrent sets can be considerably larger than in the underlying system, 
and the dynamics within a Morse set, such as chaotic behavior or heteroclinic 
networks, cannot immediately be analyzed further. What is missing is a dynamical
theory which mimics Conley's approach, and which is formulated directly on the 
underlying combinatorial structure.

This gap has been closed over the last decade through the development
of {\em combinatorial topological dynamics\/}. Forman~\cite{forman:98a,
forman:98b} showed that Morse theory has a combinatorial analogue through
discrete vector fields, and this was extended to a complete Conley theory
in~\cite{batko:etal:20a, kaczynski:etal:16a, mrozek:wanner:21a}. For the more
general {\em combinatorial multivector fields\/}, a Conley theory on finite
topological spaces has been presented in~\cite{lipinski:etal:23a, mrozek:17a}.
It applies in particular to Lefschetz complexes~\cite{lefschetz:42a}, which
include simplicial~\cite{munkres:84a}, cubical~\cite{kaczynski:etal:04a}, and
regular CW complexes~\cite{massey:91a}. Moreover, the classical connection
matrix theory~\cite{franzosa:89a} has been carried over to this setting
in~\cite{mrozek:wanner:25a}, and it is implemented in~\cite{wanner:25a}.

In the present paper, we use the theory of combinatorial multivector fields
to study the global dynamics of flows. We start from an arbitrary finite
cellular decomposition of a compact region in phase space, which only has to
be transverse to the flow along its boundary, up to external tangencies, and
which can incorporate any available a priori numerical knowledge about the
flow. For every cell of this decomposition, we determine the possible
dynamical transitions directly from the vector field, construct the
best-possible multivector field which allows for them, and translate its
combinatorial Conley theory back to the flow. Several of our results are
based on ideas which were first developed in~\cite{thorpe:26a}. More 
precisely, in Sections~\ref{sec:construction} and~\ref{sec:periodic} we
establish the following results:
\begin{itemize}
\item {\em Minimal multivector fields via dynamical transitions.\/} For
an arbitrary collection of subsets of a Lefschetz complex, there exists a
unique minimal multivector field which contains each of these subsets in a
single multivector. It can be constructed by an iterative merging procedure,
and if all prescribed transitions are connected, then so are the
multivectors, see Theorem~\ref{thm:dyntrans}.
\item {\em Canonical multivector fields for flows.\/} Using a set-valued
notion of immediate future, every flow induces dynamical transitions on
any cellular decomposition as above. The resulting flow-induced multivector
field is the finest {\em accumulating\/} multivector field, i.e., the finest
one in which every multivector contains the immediate future of each of its
cells, and the accumulating multivector fields are precisely its coarsenings,
see Theorem~\ref{thm:flowmvf}. Any lack of transversality in the interior of
the region is automatically absorbed into larger multivectors.
\item {\em Isolating blocks and Conley indices.\/} For every accumulating
multivector field, the closure of every locally closed union of
multivectors is an isolating block for the flow, whose exit set is the
support of the combinatorial mouth, and whose Conley index coincides with
the combinatorial Conley index, see Theorem~\ref{thm:isoblock}. This applies
in particular to all isolated invariant sets, Morse sets, and Morse
intervals of the multivector field, see Corollary~\ref{cor:isoblock}.
\item {\em Strong isolating blocks.\/} The above isolating blocks need not
be strong isolating blocks, see Remark~\ref{rem:ouroboros}. By coupling the
multivector field to an accumulating multivector field for the reversed
flow, we obtain a unique finest {\em strongly accumulating\/} multivector
field, whose multivectors are strong isolating blocks with combinatorially
described entry sets, see Theorems~\ref{thm:strongisoblock}
and~\ref{thm:strongflowmvf}. All of its multivectors are connected, see
Proposition~\ref{prop:strongcomponents}. Prescribed connected sets can
be merged in a controlled way, for example to remove artifacts of a
triangulation, see Theorem~\ref{thm:strongflowmvf}(b).
\item {\em Periodic orbits.\/} Generalizing the brick decompositions
of~\cite{mrozek:etal:22a}, the multivectors of a strongly accumulating
multivector field form a brick decomposition, whose brick paths are the
paths of a directed graph on the multivectors. This leads to a criterion
for the existence of periodic orbits in which all assumptions, with the
exception of one hypothesis on the individual multivectors, can be
verified by finite computations, once the dynamical transitions have been
over-approximated, see Theorem~\ref{thm:mvfperiodic}.
\end{itemize}
In contrast to~\cite{boczko:etal:07a, eidenschink:95a}, our construction
keeps the initial cellular decomposition fixed, does not require
transversality in the interior of the region, and is formulated in
arbitrary dimensions. The dynamical transition of a face of codimension one
only contains both adjacent toplexes if solutions starting on the face can
actually enter both of them, and any further merging is caused only by the
requirement that multivectors are locally closed. Moreover, the role of the re-entry freeness condition
in~\cite[Theorem~2.20]{boczko:etal:07a} is taken over by local closedness,
which is automatically satisfied for all Morse sets of the multivector
field. The method of~\cite{stephens:wanner:14a} rigorously validates a
single candidate isolating block which has to be provided a priori, while
our approach generates isolating blocks for all Morse sets and Morse
intervals from a single decomposition, and the two approaches are
complementary. The approach of~\cite{mrozek:etal:22a} was the first to
rigorously link the dynamics of a multivector field to a flow. It
requires {\em admissible\/} flows, which are essentially transverse to
every face of codimension one, and our construction reduces to it for
such flows, see Proposition~\ref{prop:admissiblecase}. The algorithm
of~\cite{woukeng:etal:24a} merges the simplices of a planar
triangulation until the flow becomes admissible, using interval
arithmetic. It requires that all merged sets are homeomorphic to balls
and that the equilibria are located first, while our approach always
produces a valid multivector field, although possibly a coarse one, works
in arbitrary dimensions, and needs no a priori knowledge of
the equilibria. Near equilibria around which the flow
rotates strongly, however, the resulting multivector field can be coarse
at every resolution, unless the cellular decomposition is adapted to the
dynamics, see Section~\ref{sec:outlook}. While the current implementation of our
construction is based on sampling, any verified over-approximation of the
dynamical transitions leads to a valid accumulating multivector field, see
Remark~\ref{rem:computetransitions}.

Our approach will be illustrated using the Julia~\cite{bezanson:17a}
package {\tt ConleyDynamics.jl\/}~\cite{wanner:25a}, which has already
been briefly introduced in~\cite{thorpe:wanner:25a}. Based on a classical
vector field in two or three space dimensions and a simplicial, cubical,
or more general Lefschetz complex, it determines the flow-induced multivector
field, its finest Morse decomposition, and the associated Conley indices
and connection matrices, for rational coefficients or coefficients in any
finite field of prime order.

The remainder of this paper is organized as follows.
In Section~\ref{sec:useful_example} we illustrate the main results of
the paper in a non-technical way, using three examples.
Section~\ref{sec:background} collects the necessary background from
combinatorial topological dynamics, as well as the cellular decompositions
which link Lefschetz complexes to classical phase spaces.
Section~\ref{sec:construction} contains our main results on the
construction of multivector fields from flows and their isolating
blocks. In Section~\ref{sec:periodic} we generalize the brick
decompositions of~\cite{mrozek:etal:22a}, and we show that strongly
accumulating multivector fields give rise to them, which leads to our
existence criterion for periodic orbits. Finally, Section~\ref{sec:outlook}
discusses directions for future work.
\section{Illustration of the main results}
\label{sec:useful_example}
Before introducing the necessary background, we illustrate the main
results of this paper in a non-technical way. Section~\ref{subsec:ch3d}
treats isolating blocks and Conley indices for a three-dimensional
gradient system, Section~\ref{subsec:vdp} the periodic orbit of the van
der Pol oscillator, and Section~\ref{subsec:knot} a global computation
for a flow whose attracting periodic orbit is a trefoil knot. All
computations were performed with version~0.9.0 of the Julia package
{\tt ConleyDynamics.jl\/}~\cite{wanner:25a}, which determines the
dynamical transitions by sampling the vector field. The computations are
therefore not rigorous, but any verified over-approximation of the
transitions would make them rigorous, see
Remark~\ref{rem:computetransitions}. The Julia programs and the data
files which reproduce all numbers and figures of this section are
available in the repository
\url{https://github.com/almost6heads/global-mvf-dynamics}, see
also~\cite{thorpe:wanner:p26b}. For every statement of this section, the
documentation of the repository names the program and the output file
from which it is taken.
\subsection{A Galerkin approximation of the Cahn-Hilliard equation}
\label{subsec:ch3d}
The Cahn-Hilliard equation
\begin{equation} \label{eq:ch}
   u_t \; = \; -\Delta \left( \Delta u + \lambda f(u) \right)
   \quad\mbox{ in }\quad \Omega \; ,
   \qquad\mbox{ with }\qquad
   f(u) \; = \; u - u^3 \; ,
\end{equation}
and homogeneous Neumann boundary conditions for both~$u$ and~$\Delta u$,
is a classical model for phase separation in binary
alloys~\cite{cahn:hilliard:58a, novickcohen:98a}.
In this model, the function~$u$ describes the concentration difference of 
the two components of the alloy, and the parameter~$\lambda = 1/\varepsilon^2$ 
is related to a small interaction length~$\varepsilon$. The equation conserves
mass, i.e., the spatial average of~$u$ is a constant~$\mu$. If the mass lies
in the spinodal region, then the homogeneous state~$\mu$ is unstable, and 
for increasing~$\lambda$ numerous nonhomogeneous equilibria bifurcate
from it~\cite{maier:etal:07a}.

We consider the rectangle $\Omega = (0,1) \times (0,b)$ with $b = 0.9$,
the mass $\mu = 0.1$, and the three-dimensional Galerkin approximation
\begin{displaymath}
   u(t,x,y) \; = \; \mu + \alpha_1(t) \cos(\pi x)
     + \alpha_2(t) \cos(\pi y / b)
     + \alpha_3(t) \cos(\pi x) \cos(\pi y / b) \; .
\end{displaymath}
The three functions in this expansion are eigenfunctions of~$-\Delta$
with Neumann boundary conditions, with eigenvalues $\kappa_1 = \pi^2$,
$\kappa_2 = \pi^2 / b^2$, and $\kappa_3 = \kappa_1 + \kappa_2$. Projecting
the Cahn-Hilliard equation onto their span leads to the system of ordinary
differential equations
\begin{equation} \label{eq:ch3d}
\begin{array}{rcl}
\dot{\alpha}_1 & = & \kappa_1 \left( (\lambda f'(\mu) - \kappa_1)\, \alpha_1
  - \lambda \left( 3\mu\alpha_2\alpha_3 + \frac{3}{4} \alpha_1^3
  + \frac{3}{2} \alpha_1 \alpha_2^2 + \frac{9}{8} \alpha_1 \alpha_3^2
  \right) \right) , \\[1.5ex]
\dot{\alpha}_2 & = & \kappa_2 \left( (\lambda f'(\mu) - \kappa_2)\, \alpha_2
  - \lambda \left( 3\mu\alpha_1\alpha_3 + \frac{3}{4} \alpha_2^3
  + \frac{3}{2} \alpha_1^2 \alpha_2 + \frac{9}{8} \alpha_2 \alpha_3^2
  \right) \right) , \\[1.5ex]
\dot{\alpha}_3 & = & \kappa_3 \left( (\lambda f'(\mu) - \kappa_3)\, \alpha_3
  - \lambda \left( 6\mu\alpha_1\alpha_2 + \frac{9}{16} \alpha_3^3
  + \frac{9}{4} \alpha_1^2 \alpha_3 + \frac{9}{4} \alpha_2^2 \alpha_3
  \right) \right) ,
\end{array}
\end{equation}
where $f'(\mu) = 1 - 3\mu^2$. We omit the straightforward derivation.
Like the Cahn-Hilliard equation itself, the system~\eqref{eq:ch3d} is a
gradient system with respect to the projected free energy and a suitable
weighted inner product. Thus, there are no periodic orbits, and since
there are only finitely many equilibria in the situation considered
below, every bounded solution converges to an equilibrium in forward
time, and every bounded full solution also in backward time. Moreover, 
the reflections $x \mapsto 1 - x$ and $y \mapsto b - y$ of the domain 
imply that~\eqref{eq:ch3d} is invariant under changing the signs of 
any two of the three coordinates. For $\mu \neq 0$, however, it
is not invariant under changing the sign of a single coordinate.

Between $\lambda = 28.5$ and~$29$, the two equilibria on the
$\alpha_3$-axis change their Morse index from two to one, and four new
equilibria of index two appear close to them. For $\lambda = 36$, the
system~\eqref{eq:ch3d} has~$15$ equilibria, all of which are hyperbolic.
The homogeneous state has Morse index three, and four stable equilibria
lie on the $\alpha_1$-axis and the $\alpha_2$-axis. Two equilibria of
index one lie on the $\alpha_3$-axis, and four further equilibria of
index one and four of index two lie away from the axes. Two of the
latter lie close to each equilibrium on the $\alpha_3$-axis, at a
distance of about~$0.3$.

\begin{figure}[tb]
\centering
\includegraphics[width=0.49\textwidth]{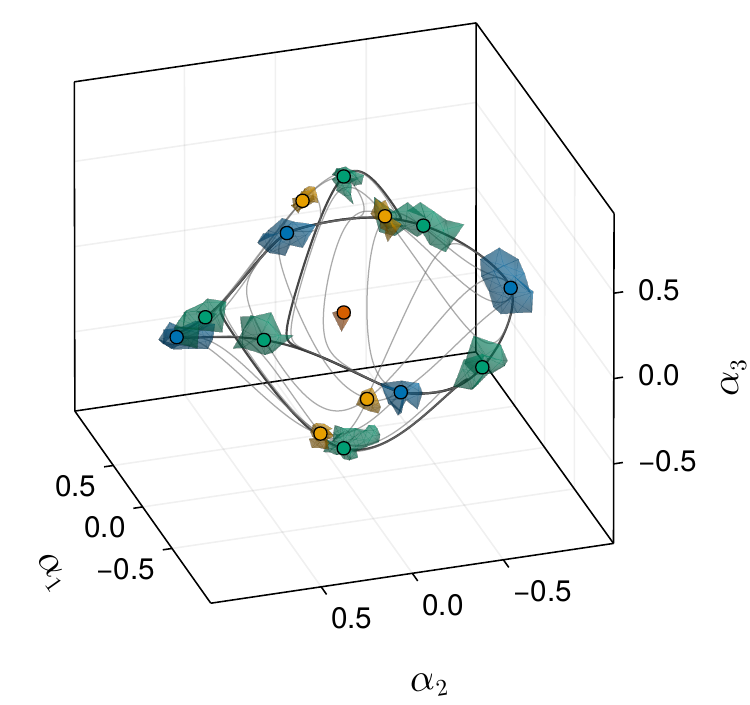}
\hfill
\includegraphics[width=0.49\textwidth]{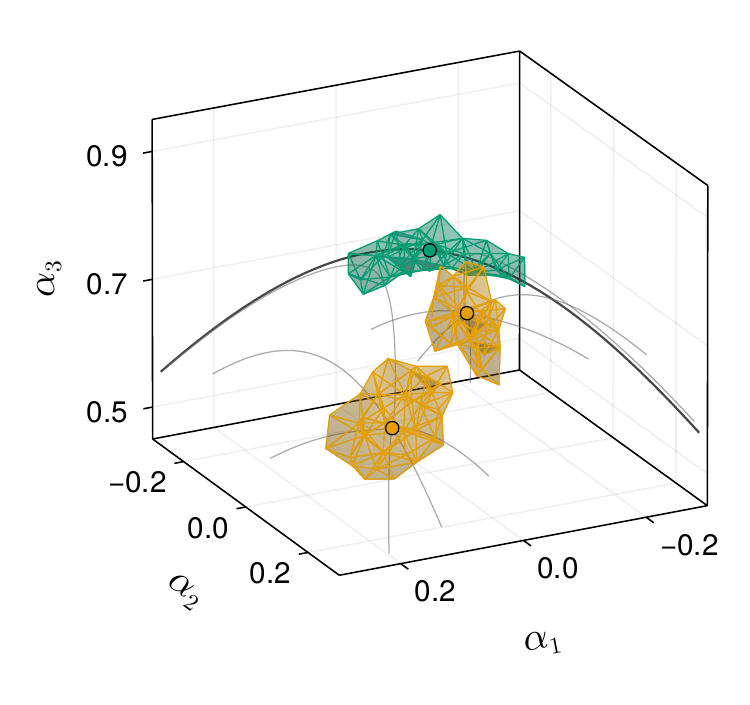}
\caption{The Morse decomposition of the flow-induced multivector field
for the Galerkin system~\eqref{eq:ch3d} with $\lambda = 36$, $\mu = 0.1$,
and $b = 0.9$. The tetrahedral mesh of the attracting box consists of
158{,}699 tetrahedra, and it is locally refined near the two equilibria
on the $\alpha_3$-axis. Each of the 15 Morse sets contains exactly one
equilibrium, and its Conley index is the one of a hyperbolic equilibrium
with the same Morse index. Morse sets and equilibria are colored by
index, i.e., index~0 in blue, index~1 in green, index~2 in orange, and
index~3 in vermillion. The dark curves are the unstable manifolds of the
index-1 equilibria, and the light curves are orbits in the unstable
manifolds of the index-2 equilibria. (a)~The whole box. (b)~Close-up of
the cluster near the positive $\alpha_3$-axis, i.e., of the equilibrium
on the axis and its two neighbors of index two. Each of the three Morse
sets is a single multivector, and it is shown through its tetrahedra.}
\label{fig:ch3d}
\end{figure}
\medskip\noindent
{\bf An attracting box.}
Consider the rectangular box
$\X = [-R_1,R_1] \times [-R_2,R_2] \times [-R_3,R_3]$
with $R \approx (1.158, 1.105, 0.967)$. An elementary estimate of the
cubic terms in~\eqref{eq:ch3d}, based on the arithmetic-geometric mean
inequality, shows that the flow points strictly into~$\X$ along its
boundary. Thus, every boundary point of~$\X$ is a strong entrance point,
and we are in the attractor case~$\X^- = \emptyset$ of hypothesis~(H2)
in Section~\ref{subsec:admissibility}. In particular, the box~$\X$ is
an isolating block for the global attractor of~\eqref{eq:ch3d}.

\medskip\noindent
{\bf The flow-induced multivector field.}
We decompose~$\X$ into an unstructured tetrahedral mesh, which is
generated by the quality Delaunay mesh generator
TetGen~\cite{si:15a}. This mesh is a simplicial complex, and therefore
a Lefschetz complex in the sense of Section~\ref{subsec:lefschetz}.
Note that it is neither a regular triangulation, nor is it adapted to
the vector field in any way. On this complex we then compute the
flow-induced multivector field of Definition~\ref{def:flowmvf} with the
function {\tt create\_spatial\_mvf} of {\tt ConleyDynamics.jl\/}. It
approximates the dynamical transition of every cell of dimension at most
two, see Remark~\ref{rem:computetransitions}. For a triangle, for example,
the transition consists of the triangle and one or both of the adjacent
tetrahedra, depending on whether the normal component of the vector field
has a constant sign at the sample points. The minimal multivector field
which allows for all of these transitions is then constructed by the
iterative merging procedure of Theorem~\ref{thm:dyntrans}.

Finally, we determine the finest Morse decomposition of the multivector
field, as well as the Conley indices of its Morse sets. According to
Corollary~\ref{cor:isoblock}, for every Morse set~$M_p$ the closure
$|\mathrm{cl}\,M_p|$ of the union of its cells is an isolating block
for the flow of~\eqref{eq:ch3d}, whose Conley index coincides with the
combinatorial Conley index of~$M_p$. In particular, every Morse set with
nontrivial Conley index contains a nonempty invariant set of the flow.

\medskip\noindent
{\bf Results.}
On a uniform mesh with 18{,}864 tetrahedra, we obtain 11 Morse sets.
Each of the eight equilibria of index zero and one away from the
$\alpha_3$-axis, as well as the homogeneous state, lies in a Morse set of
its own, and the Conley index of this Morse set is the one of a hyperbolic
equilibrium of the same Morse index. The remaining six equilibria form
two clusters, each consisting of an equilibrium on the $\alpha_3$-axis
and its two neighbors of index two, and each cluster is contained in a
single Morse set. The Conley index of this Morse set is the one of a
hyperbolic equilibrium of index two, which is correct for the cluster as
a whole.

Interestingly, uniform refinement of the mesh does not reliably separate
these clusters. On a mesh with 95{,}203 tetrahedra, for example, the
equilibrium on the $\alpha_3$-axis and one of its neighbors are contained
in a single multivector, but in no Morse set. This multivector is an
isolating block for the flow which contains two equilibria of index one
and two, but its Conley index is trivial. Therefore, it is a regular
multivector, and it cannot be detected through the combinatorial
dynamics. In contrast, if the mesh is refined only near the two clusters,
we obtain the result shown in Figure~\ref{fig:ch3d}. Here we use a maximal
tetrahedron volume of $3 \cdot 10^{-4}$ in general, and of $2 \cdot
10^{-5}$ in the two regions $|\alpha_1|, |\alpha_2| < 0.45$ and $|\alpha_3|
> 0.35$, which leads to a mesh with 158{,}699 tetrahedra. Now each of the
15 Morse sets contains exactly one equilibrium, and its Conley index is the
one of a hyperbolic equilibrium of the same Morse index. In fact, each of
these Morse sets consists of a single multivector, with between one and 121
tetrahedra, see Figure~\ref{fig:ch3d}(b). The complete computation takes
less than a minute on a laptop. The connecting orbits in
Figure~\ref{fig:ch3d} were computed by numerical integration, and they
are not part of the combinatorial computation.
\subsection{Strongly rotating foci and the van der Pol oscillator}
\label{subsec:vdp}
Our second example illustrates Theorem~\ref{thm:mvfperiodic}, which
establishes the existence of periodic orbits through finite computations.
A global computation on a region which contains a periodic orbit
usually has to deal with an equilibrium inside the orbit. Near a
strongly rotating focus, the iterative merging of
locally closed hulls in Theorem~\ref{thm:dyntrans} propagates around the
equilibrium, and the multivector which contains the equilibrium can
swallow nearby periodic orbits, see also Section~\ref{sec:outlook}. This
example shows how a triangulation which is adapted to the flow
overcomes this obstacle in the plane. We consider the van der Pol
oscillator
\begin{equation} \label{eq:vdp}
   \dot{x} \; = \; y \; , \qquad
   \dot{y} \; = \; \mu \left( 1 - x^2 \right) y - x \; ,
   \qquad\mbox{ with }\qquad \mu = 1 \; ,
\end{equation}
which is also the example of~\cite[Figure~3]{mrozek:etal:22a}. Its only
equilibrium is the origin, which is an unstable focus with eigenvalues
$(1 \pm i \sqrt{3})/2$, i.e., its rotation rate exceeds its expansion
rate by the factor~$\sqrt{3} \approx 1.73$. All other solutions of this
system converge to an attracting limit cycle, which is traversed clockwise 
and crosses the positive $x$-axis at  $x \approx 2.009$. Already for this 
moderate rotation rate, the finest strongly accumulating multivector
field~$\cV_\varphi^s$ of Theorem~\ref{thm:strongflowmvf}(a) is useless on a
triangulation which is not adapted to the flow. For the region~$\X$
described below and a Delaunay triangulation with~14{,}233 triangles, which
is refined near the equilibrium, it consists of a single multivector, which 
contains all cells of~$\X$, see Figure~\ref{fig:vdpmesh}(b).

\medskip\noindent
{\bf Rotated vector fields as firewalls.}
However, if one uses numerically obtained information about the system,
this problem can be overcome. For this, let~$f$ denote the right-hand side 
of~\eqref{eq:vdp}, and for $\alpha \in (-\pi,\pi]$ let $f_\alpha = R_\alpha f$, 
where~$R_\alpha$ is the rotation by the angle~$\alpha$. These vector fields 
form a complete family of rotated vector fields in the sense of~\cite{duff:53a}. In particular, periodic orbits of
distinct members of the family do not intersect, and their limit cycles
expand or contract monotonically with~$\alpha$. The crucial observation
for our purposes is that the original vector field~$f$ crosses every
periodic orbit~$\Gamma_\alpha$ of~$f_\alpha$ at the constant angle~$|\alpha|$,
and always in the same direction. Suppose now that a polygon
approximating~$\Gamma_\alpha$ is a subcomplex of the triangulation, and
that the dynamical transitions of all of its vertices and edges point to
the same side. If we assign the cells of the polygon to this side, then
every dynamical transition and every merging step in the construction of
Theorem~\ref{thm:dyntrans} only joins cells from the same side. Thus, no
multivector of the flow-induced multivector field contains triangles on
both sides of the polygon, which therefore acts as a {\em firewall\/}
for the merging of hulls. For~\eqref{eq:vdp}, each orbit~$\Gamma_\alpha$
can be computed by shooting along the ray $\{ y = 0, \, x > 0 \}$. For
$\alpha < 0$, the orbit~$\Gamma_\alpha$ lies inside the limit cycle and
is crossed by~$f$ outward. It shrinks to the origin as~$\alpha$ decreases. 
For $\alpha > 0$, the orbit~$\Gamma_\alpha$ encloses the limit cycle and 
is crossed inward.

As region of interest we choose the closed set~$\X$ bounded by the closed 
curve~$\Gamma_{0.2}$. Since the vector field~$f$ crosses its boundary inward 
at the angle~$0.2$, every boundary point is a strong entrance point, and as 
in Section~\ref{subsec:ch3d} we are in the
attractor case $\X^- = \emptyset$ of hypothesis~(H2). Inside~$\X$ we use the
four firewalls~$\Gamma_\alpha$ with $\alpha = -0.46$, $-0.4$, $-0.02$,
and~$0.02$, i.e., two around the equilibrium and two close to the limit
cycle on either side.

\begin{figure}[tb]
\centering
\includegraphics[width=0.49\textwidth]{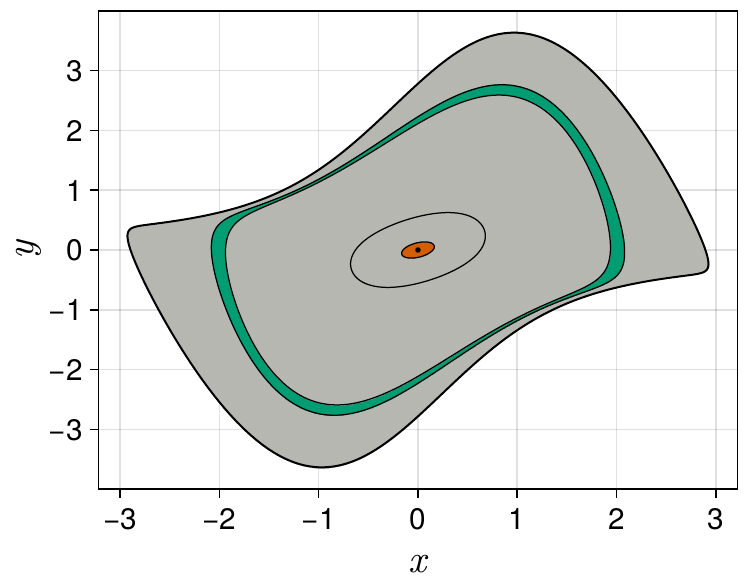}
\hfill
\includegraphics[width=0.49\textwidth]{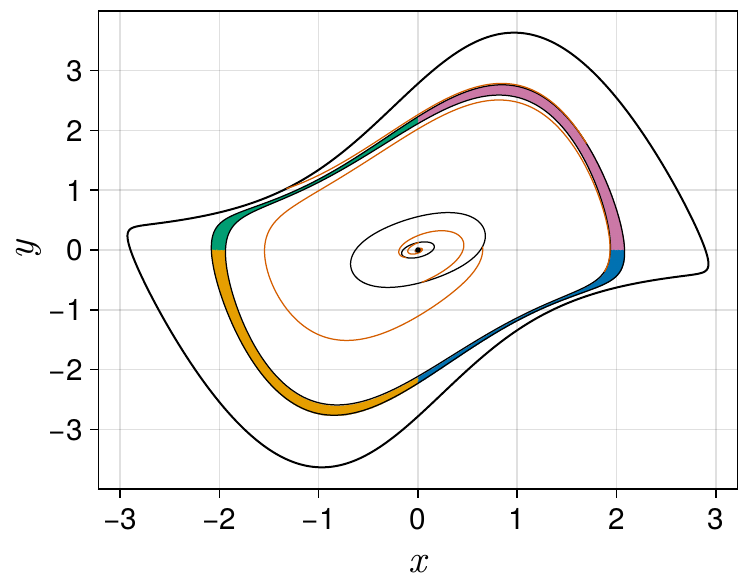}
\caption{Morse decompositions for the van der Pol
oscillator~\eqref{eq:vdp} with $\mu = 1$. The region~$\X$ is bounded by
the periodic orbit~$\Gamma_{0.2}$ of the rotated vector field~$f_{0.2}$
(thick black curve), and the thin black curves are the
firewalls~$\Gamma_\alpha$ with $\alpha = -0.46$, $-0.4$, $-0.02$,
and~$0.02$. The left panel depicts only the firewalls, on a triangulation 
with~187{,}321 triangles. The finest Morse decomposition consists of the 
following five Morse sets. The disk inside~$\Gamma_{-0.46}$, which contains 
the equilibrium (vermillion), the annulus between~$\Gamma_{-0.02}$ 
and~$\Gamma_{0.02}$, which contains the limit cycle (green), and the 
three remaining annuli between consecutive curves, whose Conley index 
is trivial (gray). In contrast, the panel on the right shows
firewalls and dams (vermillion curves), which are arcs of orbits
of~$f_\beta$ with $\beta = -0.23$, $-0.2$, $-0.01$, and~$0.01$, on a
triangulation with~244{,}351 triangles. Now the finest Morse decomposition
consists of two Morse sets. The Morse set~$\cU$ of the limit cycle is the
annulus between~$\Gamma_{-0.02}$ and~$\Gamma_{0.02}$, and it is colored
by the subcollections~$\cC_0$ (blue), $\cC_1$ (orange), $\cC_2$ (green),
and~$\cC_3$ (purple) for~$p = 4$. The Morse set of the equilibrium (black 
dot) lies within distance~$0.045$ of the origin and is too small to be visible.}
\label{fig:vdp}
\end{figure}

\begin{figure}[tb]
\centering
\includegraphics[width=0.49\textwidth]{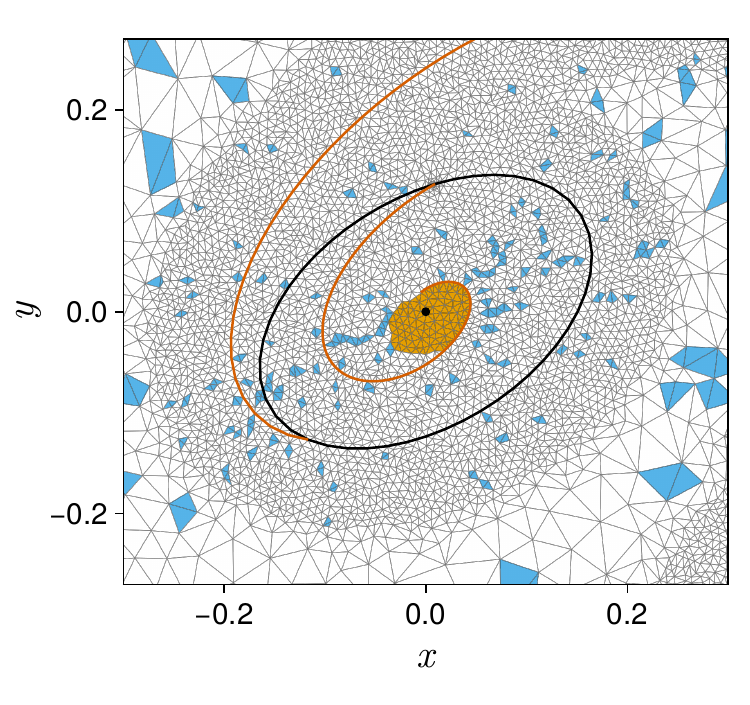}
\hfill
\includegraphics[width=0.49\textwidth]{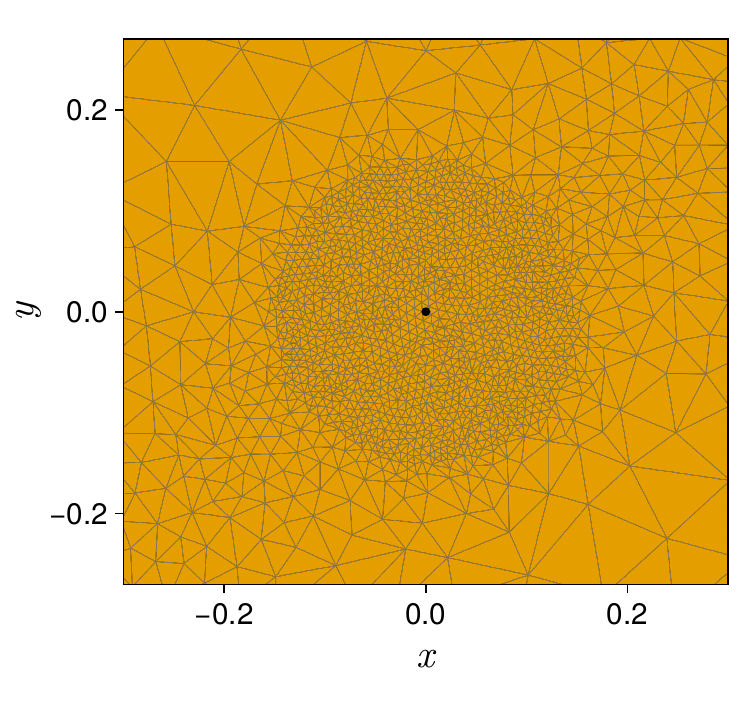}
\caption{Multivectors of the multivector field~$\cV_\varphi^s$ near the
equilibrium of~\eqref{eq:vdp} (black dot). The left panel shows the 
triangulation of Figure~\ref{fig:vdp}(b). The multivector of the equilibrium 
(orange) consists of~$159$ triangles and their faces, and multivectors with
two triangles are shown in light blue. All other multivectors contain a single
triangle. The black curve is the firewall~$\Gamma_{-0.46}$, and the
vermillion curves are the dam which spirals into the equilibrium and the
dam between~$\Gamma_{-0.46}$ and~$\Gamma_{-0.4}$. The panel on the right depicts
the same window for a triangulation of~$\X$ with~14{,}233 triangles without 
firewalls and dams. Here the multivector field~$\cV_\varphi^s$ consists of a 
single multivector, which contains all cells of~$\X$.}
\label{fig:vdpmesh}
\end{figure}

\medskip\noindent
{\bf Dams.}
Unfortunately, however, firewalls alone do not suffice. In the annulus between 
two nested firewalls which are crossed by the vector field~$f$ in the same 
direction, the combinatorial flow can circulate. Its transitions follow~$f$ 
around the annulus, and in each step they can spread sideways by about one 
triangle, while~$f$ drifts across the annulus only slowly. Every such annulus 
then becomes a Morse set with trivial Conley index. For the four firewalls
above, this leads to three such Morse sets, see Figure~\ref{fig:vdp}(a).
We therefore add a {\em dam\/} to every annulus, i.e., an arc of an orbit
of~$f_\beta$ with $0 < \beta / \alpha < 1$ which connects the two firewalls 
bounding the annulus, where~$\alpha$ is the angle of the firewall closer to 
the limit cycle. The direction of the dam lies between the direction of the
firewalls and the one of~$f$. Hence~$f$ crosses the dam at the constant
angle~$|\beta|$, against the sense of rotation, and the dam is a firewall
as well. Since the annulus cut along the dam is simply connected, the
circulation is blocked. A last dam inside~$\Gamma_{-0.46}$ removes the
remaining circulation around the multivector of the equilibrium. It is
the orbit of~$f_{-0.23}$ which is traced backward from~$\Gamma_{-0.46}$,
and which spirals into the origin, since the origin is still an unstable
focus of~$f_{-0.23}$. We stop it at distance~$0.02$ from the origin. In
all cases, we use~$\beta$ equal to half the angle of the adjacent
firewall closer to the limit cycle, i.e., we have $\beta = -0.23$, 
$-0.2$, $-0.01$, and~$0.01$. See also Figure~\ref{fig:vdp}(b).

\medskip\noindent
{\bf Triangulation and Morse sets.}
The firewalls and dams are polygons with vertex spacing~$0.02$, refined
to spacing down to~$0.005$ on the dams with $|\beta| = 0.01$, where the
small crossing angle has to be resolved at the sharp bends of the orbits.
At~$50$ sample points per edge and at all vertices, the vector field
crosses every polygon in the correct direction, and on the boundary
of~$\X$ the angle between~$f$ and the polygon is at least~$0.10$ radians.
Together with these polygons as constraints, $\X$ is decomposed into a
Delaunay triangulation with~244{,}351 triangles, which was generated with
{\tt DelaunayTriangulation.jl\/}. Since Theorem~\ref{thm:mvfperiodic}
requires a strongly accumulating multivector field, we use the finest
one~$\cV_\varphi^s$ of Theorem~\ref{thm:strongflowmvf}(a), which is
computed by the function {\tt create\_strong\_mvf} of
{\tt ConleyDynamics.jl\/} from the dynamical transitions of the flow and
of the reversed flow. The iteration of Theorem~\ref{thm:strongflowmvf}
becomes stationary after a single step, and~$\cV_\varphi^s$ consists
of~243{,}041 multivectors, compared to~243{,}150 for the flow-induced
multivector field~$\cV_\varphi$. Apart 
from the multivector of the equilibrium, which consists of~$159$ triangles
and their faces, every multivector contains at most two triangles, see 
Figure~\ref{fig:vdpmesh}(a). The finest Morse decomposition consists of 
exactly two Morse sets. The Morse set of the equilibrium is its 
multivector, and its Conley index is the one of a repelling equilibrium, 
i.e., its homology has dimensions $0, 0, 1$ in dimensions~$0$ through~$2$. 
The second Morse set~$\cU$ is the annulus between~$\Gamma_{-0.02}$ 
and~$\Gamma_{0.02}$, with~$54748$ triangles. It contains the limit cycle 
and lies within distance~$0.09$ of it, and its Conley index has dimensions 
$1, 1, 0$, i.e., the Conley index of an attracting periodic orbit. The 
connection goes from the equilibrium to the limit cycle. On a refined 
triangulation with~584{,}458 triangles we obtain the same two Morse sets, 
now with~$433$ triangles in the Morse set of the equilibrium. The
dynamical transitions of the edges are determined from~$10$ sample points
in the interior of every edge. A stricter test, which uses~$100$ sample
points on every edge including its vertices, leads to exactly the same
multivector field. The complete computation, including all of the above
checks and the verification below, takes about four minutes on a
laptop.

\medskip\noindent
{\bf A periodic orbit.}
Finally, we verify the hypotheses of Theorem~\ref{thm:mvfperiodic} 
for the Morse set~$\cU$ of the limit cycle. Since the whole boundary
of~$\X$ consists of entrance points, the family~$\cX^+$ of entrance
cells covers the boundary, and it is closed, as required in
Theorem~\ref{thm:mvfperiodic}. The Lefschetz homology of~$\cU$
over~$\Q$ has the anticipated dimensions~$1, 1, 0$, and its 
mouth~$\mathrm{mo}\,\cU$ is empty. Thus, our hypothesis~(L) holds with 
$r = 0$. Note that the Conley index alone does not imply the existence
of a periodic orbit, since it is also the Conley index of, for example,
an attracting circle of equilibria.

It remains to find subcollections $\cC_0, \ldots, \cC_{p-1}$ of the
collection~$\cC$ of multivectors in~$\cU$ which satisfy~(C1)
through~(C4). In the dissertation~\cite{thorpe:26a}, this was
accomplished by selecting $p \ge 3$ seed multivectors in~$\cC$, and by
distributing the remaining multivectors among them using simultaneous
breadth-first searches in~$G_\cC$. If some edges of~$G_\cC$ point
backward along the periodic orbit, however, such searches can lead to
interleaved subcollections, for which~(C3) and~(C4) fail. In the present
example, this is the case for about~$7\%$ of the edges. We therefore use
the geometry. The subcollection~$\cC_i$ consists of all multivectors
in~$\cU$ whose vertex barycenter lies in the $i$-th of~$p$ angular 
sectors around the origin, numbered clockwise, i.e., in the direction
of the flow. Assumptions~(C2) through~(C4) can then be checked by finite
graph computations. Note that for $p \ge 4$ the second condition
in~(C3) follows from the first one, so that it only has to be checked
separately for $p = 3$. Assumptions~(C1) through~(C4) are satisfied 
for $p = 3$, $4$, $6$, and~$8$, and the partition for $p = 4$ is shown in 
Figure~\ref{fig:vdp}(b). Since whole multivectors are assigned to the
subcollections, the common boundary of~$\cU_0$ and~$\cU_1$ is a ragged
curve across the annulus, which corresponds to the thick radial segments
in Figure~\ref{fig:bricks}.

Finally, hypothesis~(D) can be verified for every multivector $V \in \cC$
by a Lyapunov-type function, as suggested after
Theorem~\ref{thm:mvfperiodic}. Since the multivectors are small, the
vector field varies little on each set~$B_V$. If a unit vector~$v$ satisfies 
$v \cdot f(y) > 0$ for all $y \in B_V$, then the dot product~$v \cdot y$ is
strictly increasing along solutions in~$B_V$, and no solution stays
in~$B_V$ for all times. Choosing for~$v$ the normalized mean direction
of~$f$ at sample points on the cells of~$V$, we obtain
$v \cdot f(y) \ge 0.9995\, |f(y)|$ at all sample points, for
every $V \in \cC$. Thus, up to the sampling, all hypotheses of
Theorem~\ref{thm:mvfperiodic} are satisfied, and the
annulus~$|\mathrm{cl}\,\cU|$ contains a periodic orbit
of~\eqref{eq:vdp}. Note that the region~$\X$ contains the equilibrium,
i.e., this is a global computation.
\subsection{A knotted periodic orbit in three dimensions}
\label{subsec:knot}
Our third example combines the two previous ones. It is a global
computation in three dimensions, for a flow with an attracting periodic
orbit and several equilibria of different Morse indices. Since the
periodic orbit is a trefoil knot, the example also shows that the knot
type of the orbit plays no role. In three dimensions, the rotated vector
fields of Section~\ref{subsec:vdp} are not available. Instead, the
barriers in the triangulation are level sets of a Lyapunov function.

\medskip\noindent
{\bf A flow with a prescribed periodic orbit.}
Let $F = F_1 + i F_2 \colon \R^3 \to \C$ be a polynomial whose zero
set $K = F^{-1}(0)$ is a closed curve, and assume that the
gradients~$\nabla F_1$ and~$\nabla F_2$ are linearly independent at
every point of~$K$. For $\nu > 0$ we consider the vector field
\begin{equation} \label{eq:knotvf}
   f \; = \; \frac{\nabla F_1 \times \nabla F_2}{1 + |F|^2}
     - \nu \nabla \Phi
   \qquad\mbox{ with }\qquad
   \Phi \; = \; \frac{|F|^2}{2} \; .
\end{equation}
The first term is tangent to the level sets of both~$F_1$ and~$F_2$,
i.e., it is a Nambu flow~\cite{nambu:73a} with the two conserved
quantities~$F_1$ and~$F_2$, up to a rescaling of time. The second term
is a gradient term which makes the curve~$K$ attracting, in the spirit
of the dissipative Nambu systems in~\cite{axenides:floratos:10a}. Since
$\nabla \Phi = F_1 \nabla F_1 + F_2 \nabla F_2$ is orthogonal to the first
term, every solution satisfies
\begin{displaymath}
   \frac{d}{dt} \Phi \; = \; -\nu \, |\nabla \Phi|^2 \; \le \; 0 \; ,
\end{displaymath}
and~$\Phi$ is a Lyapunov function. On the curve~$K$ the gradient term
vanishes, and~$f$ reduces to the nonzero vector
$\nabla F_1 \times \nabla F_2$. Thus, the set~$K$ is a periodic orbit,
whose position, length, and period do not depend on~$\nu$. Moreover,
since the two terms in~\eqref{eq:knotvf} are orthogonal, a point
outside of~$K$ is an equilibrium if and only if it is a critical point
of~$\Phi$. Finally, at every regular point of a level set
$\{ |F| = c \}$ with $c > 0$, the vector field~$f$ crosses the level
set strictly in the direction of decreasing~$|F|$, since
$f \cdot \nabla \Phi = -\nu |\nabla \Phi|^2 < 0$.

For a trefoil knot, let $u = x + iy$, $s = |u|^2 - R^2$, and
$w = s + iLz$, and consider the polynomial $F = w^2 - u^3$, as in the
construction of knotted optical vortices in~\cite{dennis:etal:10a}.
Since~$F = 0$ for~$u = t^2$ and~$w = t^3$ with $t \in \C$, the zero
set~$K$ is the $(2,3)$-torus knot, i.e., a trefoil. We use the parameter 
values $R = 1$, $L = 2$, and $\nu = 5$. Then the periodic orbit~$K$ has
length~$18.79$ and period $T \approx 0.792$, and its speed varies
between~$7.29$ and~$138.5$. Since~$F$ is invariant under the rotation
by~$120^\circ$ around the $z$-axis, so is the vector field~$f$. A Newton
search from a grid of initial points finds seven equilibria, all of
which lie in the plane $z = 0$. The origin is an equilibrium of Morse
index two, a weakly rotating saddle-focus with eigenvalues~$-40$
and~$20 \pm 8i$. Three equilibria of index one lie at distance~$0.693$
from the origin, and three equilibria of index two at
distance~$1.443$. The three equilibria of each
of the last two types are mapped onto each other by the rotation, and
their values of~$|F|$ are~$0.603$ and~$1.833$, respectively, while the
equality~$|F| = 1$ holds at the origin. As region of interest we choose the 
cube $\X = [-2.5,2.5]^3$. At~$6 \cdot 201^2$ sample points on its boundary,
the cosine of the angle between~$f$ and the outward normal is at
most~$-0.035$, i.e., the vector field points strictly into~$\X$, and we
are again in the attractor case $\X^- = \emptyset$ of hypothesis~(H2).

\begin{figure}[tb]
\centering
\includegraphics[width=0.49\textwidth]{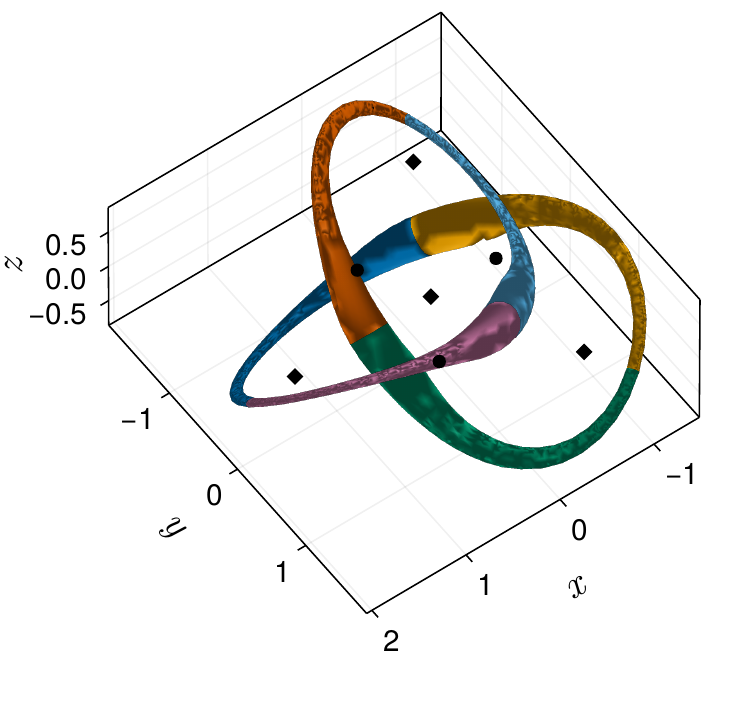}
\hfill
\includegraphics[width=0.49\textwidth]{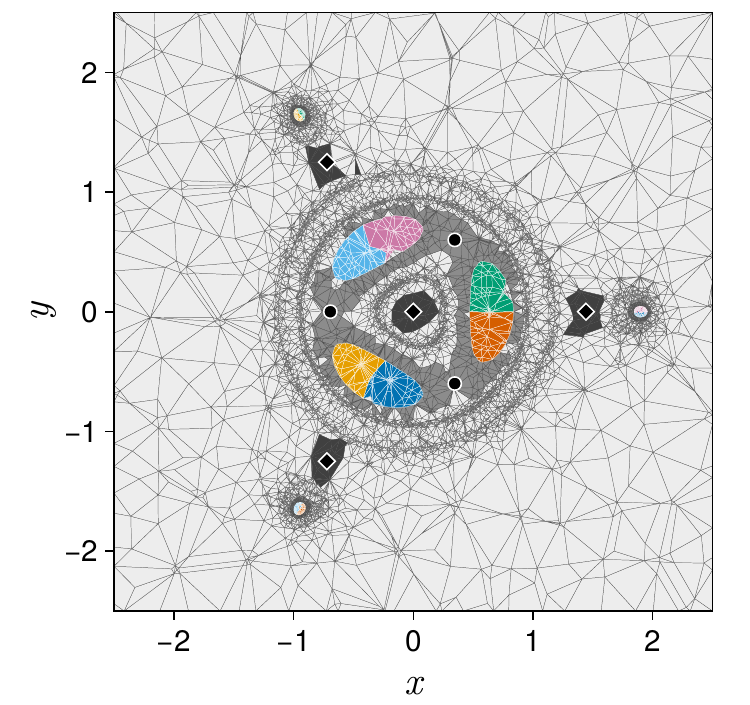}
\caption{The flow~\eqref{eq:knotvf} for the trefoil knot $F = w^2 - u^3$
with $R = 1$, $L = 2$, and $\nu = 5$, on a mesh with~$1{,}061{,}495$
tetrahedra. (a)~The Morse set~$\cU$ of the periodic orbit, a knotted
solid torus, colored by the subcollections~$\cC_0$ (blue), $\cC_1$
(orange), $\cC_2$ (green), $\cC_3$ (vermillion), $\cC_4$ (sky blue),
and~$\cC_5$ (purple) for $p = 6$. The black disks are the three
equilibria of Morse index one, and the diamonds are the four equilibria
of Morse index two. (b)~The section of the mesh by the plane $z = 0$,
which contains all seven equilibria and in which the knot appears six
times. Tetrahedra in~$\cU$ are colored as in~(a), the Morse set of the
three equilibria of index one is medium gray, the four Morse sets of
the equilibria of index two are dark gray, and all other tetrahedra are
light gray. The colored regions are the sections of~$\cU$, which fills
almost all of the tube $\{ |F| = 0.5 \}$ around the knot.}
\label{fig:knot}
\end{figure}

\medskip\noindent
{\bf Level sets as barriers.}
As in Section~\ref{subsec:vdp}, we incorporate numerical knowledge about
the flow into the triangulation. A closed surface which is a subcomplex
of the triangulation, and across which all dynamical transitions of its
cells point to the same side, acts as a firewall for the merging of
locally closed hulls in Theorem~\ref{thm:dyntrans}. The level sets
of~$|F|$ provide such surfaces, since the flow crosses them in only one
direction. In particular, they do not contain edges at which entrance
and exit parts meet, see also Section~\ref{sec:outlook}. We use three of
them. The tube~$\{ |F| = 0.5 \}$ around the knot is triangulated
with~$150$ cross sections and~$16$ points on each of them, i.e.,
with~$4{,}800$ triangles. The level set $\{ |F| = 0.85 \}$ separates
the three equilibria of index one, at which $|F| = 0.603$, from the
origin, at which $|F| = 1$, and it is triangulated with~$71{,}104$
triangles. The level set $\{ |F| = 1.5 \}$, a closed surface of genus
three whose three holes contain the outer equilibria of index two, is
triangulated with~$38{,}316$ triangles. At sample points on all triangles,
the cosine of the angle between the vector field~$f$ and the normal which
points toward larger values of~$|F|$ is at most~$-0.081$ for the tube,
at most~$-0.011$ for the level set $\{ |F| = 0.85 \}$, and at
most~$-0.051$ for the level set $\{ |F| = 1.5 \}$. With these three
surfaces as constraints, TetGen generates a mesh of~$\X$
with~$1{,}061{,}495$ tetrahedra, using the maximal tetrahedron
volume~$0.02$ and the radius-edge ratio bound~$2$. No other
refinement is used, in particular not near the equilibria.

\medskip\noindent
{\bf Morse decomposition.}
Since Theorem~\ref{thm:mvfperiodic} requires a strongly accumulating
multivector field, we use the finest strongly accumulating multivector
field~$\cV_\varphi^s$ of Theorem~\ref{thm:strongflowmvf}(a). It is
computed by the function {\tt create\_strong\_mvf} of
{\tt ConleyDynamics.jl\/}, from the immediate futures and pasts which
are approximated with six sample points in the interior of every edge
and a grid of the same spacing on every triangle. The iteration of
Theorem~\ref{thm:strongflowmvf} becomes stationary after $K = 2$ steps,
and the resulting multivector field consists of~$960{,}153$
multivectors, compared to~$968{,}868$ for the flow-induced multivector
field~$\cV_\varphi$. The largest multivector contains~$154$
tetrahedra, and no multivector contains tetrahedra on both sides of
one of the three barriers. The finest Morse decomposition consists of
six Morse sets, see Figure~\ref{fig:knot}. The Morse set~$\cU$ of the
periodic orbit consists of~$119{,}927$ tetrahedra, it contains all~$400$
test points on~$K$, and its Conley index is the one of an attracting
periodic orbit, i.e., its homology has dimensions $1, 1, 0, 0$ in
dimensions~$0$ through~$3$. Each of the four equilibria of index two
lies in a Morse set of its own. Each of these Morse sets is a single
multivector with between~$73$ and~$154$ tetrahedra, and its Conley index
is the one of a hyperbolic equilibrium of index two. Finally, the three
equilibria of index one form a single Morse set with~$233{,}131$
tetrahedra. It is a thick shell around the tube between the tube and
the level set $\{ |F| = 0.85 \}$, and its Conley index has dimensions
$0, 3, 0, 0$, which is correct for the three equilibria as a whole. As in Section~\ref{subsec:ch3d}, this cluster is
not a defect of the method. The three equilibria have the same value
of~$\Phi$, and the slow motion between them is not resolved by the
coarse mesh between the barriers. There are no further Morse sets.
Without the level set $\{ |F| = 0.85 \}$, the origin joins this
cluster, which then has the Conley index with dimensions $0, 2, 0, 0$,
and only five Morse sets remain. Since the strongly accumulating
multivector field~$\cV_\varphi^s$ is coarser than the flow-induced
multivector field~$\cV_\varphi$, it needs more
guidance by barriers in regions where the flow is slow. The computation
of the mesh takes~$41$ seconds, the dynamical transitions~$135$ seconds,
the multivector field~$\cV_\varphi^s$ another~$8$ seconds, and the
Morse sets and Conley indices~$11$ seconds on a laptop.

\medskip\noindent
{\bf A periodic orbit.}
We now verify the hypotheses of Theorem~\ref{thm:mvfperiodic} for the
Morse set~$\cU$ of the periodic orbit. As in Section~\ref{subsec:vdp},
let~$\cC$ denote the collection of multivectors in~$\cU$. It consists
of~$112{,}697$ multivectors with at most~$18$ tetrahedra each. The
family~$\cX^+$ again covers the whole boundary of~$\X$ and is closed. 
The Lefschetz homology of~$\cU$ over~$\Q$ has the
dimensions~$1, 1, 0, 0$, and the mouth~$\mathrm{mo}\,\cU$ is empty.
Thus, hypothesis~(L) is satisfied with $r = 0$. For the subcollections,
the angular sectors of Section~\ref{subsec:vdp} cannot be used, since
the knot winds twice around the $z$-axis. Instead, we divide~$K$
into~$p$ arcs of equal length, numbered in the direction of the flow,
and the subcollection~$\cC_i$ consists of all multivectors in~$\cU$ for
which the point of~$K$ closest to the barycenter of their vertices lies
in the $i$-th arc. These barycenters have distance at most~$0.223$
from~$K$. About~$1.7\%$ of the edges of~$G_\cC$ point backward along the
orbit. Assumptions~(C1) through~(C3) are satisfied for the subdivision
values $p = 3$, $4$, $6$, and~$8$.

For the multivector field~$\cV_\varphi^s$ itself, however,
assumption~(C4) fails for every choice of~$p$, because of a single cycle
of~$17$ multivectors in~$G_\cC$ with~$32$ tetrahedra. It lies near one
of the three points of~$K$ at which the speed of the orbit attains its
minimum~$7.29$, and at which the linearization of~$f$ in the plane normal
to~$K$ has the eigenvalues $-36 \pm 14i$, i.e., nearby solutions also
rotate around~$K$. The tetrahedra of the cycle, with diameters of
about~$0.2$, form a ring around~$K$ at distance between~$0.11$
and~$0.16$, whose width in the direction of~$K$ is only~$0.075$. The
faces between consecutive tetrahedra of the ring are therefore almost
parallel to~$K$, and since the angular component of~$f$ has the same
sign everywhere on the ring, the flow crosses each of them in the
angular direction only. Thus, the ring closes into a cycle, although
actual solutions advance by about~$3.5$ along~$K$ during one revolution.
This artifact of the triangulation also occurs for the flow-induced
multivector field~$\cV_\varphi$ on the same mesh, and it cannot be removed by a finer
sampling, since additional sample points only enlarge the immediate
futures.

Since Theorem~\ref{thm:mvfperiodic} applies to every strongly
accumulating multivector field, there is a simple remedy. As described
in Remark~\ref{rem:strongcoarser}, we let~$\cA$ consist of the union of
the~$17$ multivectors of the cycle, and we use the multivector
field~$\cV_{\varphi,\cA}^s$ of Theorem~\ref{thm:strongflowmvf}(b). It
differs from~$\cV_\varphi^s$ only in that the cycle has become a single
connected multivector, so that~$\cC$ now consists of~$112{,}681$
multivectors, and all six Morse sets and their Conley indices remain the
same. Now assumptions~(C1) through~(C4) are satisfied for $p = 4$, $6$,
and~$8$, see Figure~\ref{fig:knot} for $p = 6$, while for $p = 3$
assumption~(C4) fails for three start multivectors. Moreover, for the
direction~$v$ which maximizes the minimum of $v \cdot f(y) / |f(y)|$
over the sample points, this minimum equals~$0.56$ on the merged
multivector, since the flow there is still dominated by its component
along~$K$. In this sense, the example illustrates the flexibility of the
theory: The finest strongly accumulating multivector field is a canonical
starting point, and it can be coarsened in a controlled way whenever the
triangulation produces combinatorial artifacts, without any need to
change the mesh.

For hypothesis~(D), the Lyapunov-type test of Section~\ref{subsec:vdp}
with the normalized mean direction~$v$ of~$f$ on~$V$ fails for one
multivector $V \in \cC$. With the optimized
direction~$v$ described above, the test succeeds for every multivector
in~$\cC$, with $v \cdot f(y) \ge 0.529 \, |f(y)|$ at all sample
points. Thus, up to the sampling, all hypotheses of
Theorem~\ref{thm:mvfperiodic} are satisfied, and the knotted solid
torus~$|\mathrm{cl}\,\cU|$ contains a periodic orbit of the flow. The
verification of~(L), (C1) through~(C4), and~(D) takes about one minute,
and the test with the optimized directions another two.

\begin{figure}[tb]
\centering
\includegraphics[width=0.49\textwidth]{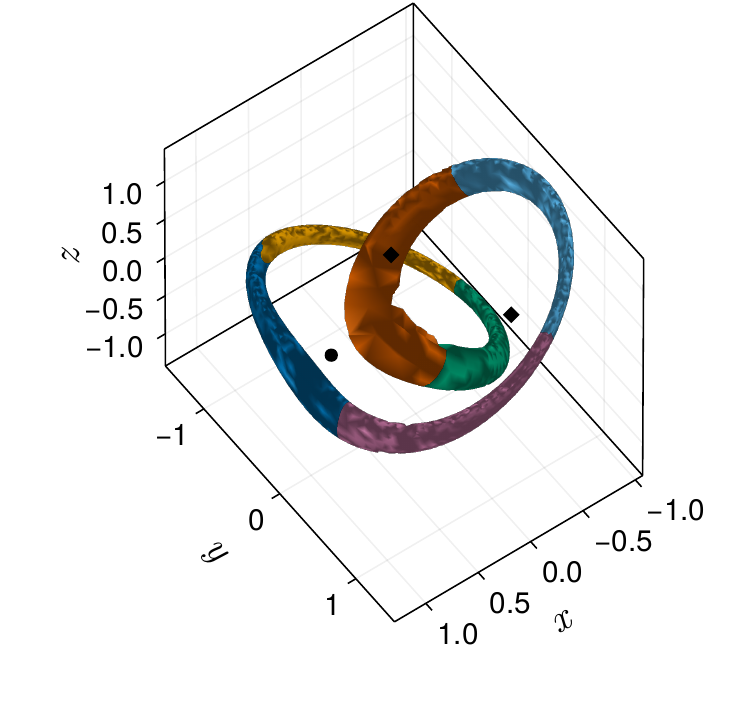}
\hfill
\includegraphics[width=0.49\textwidth]{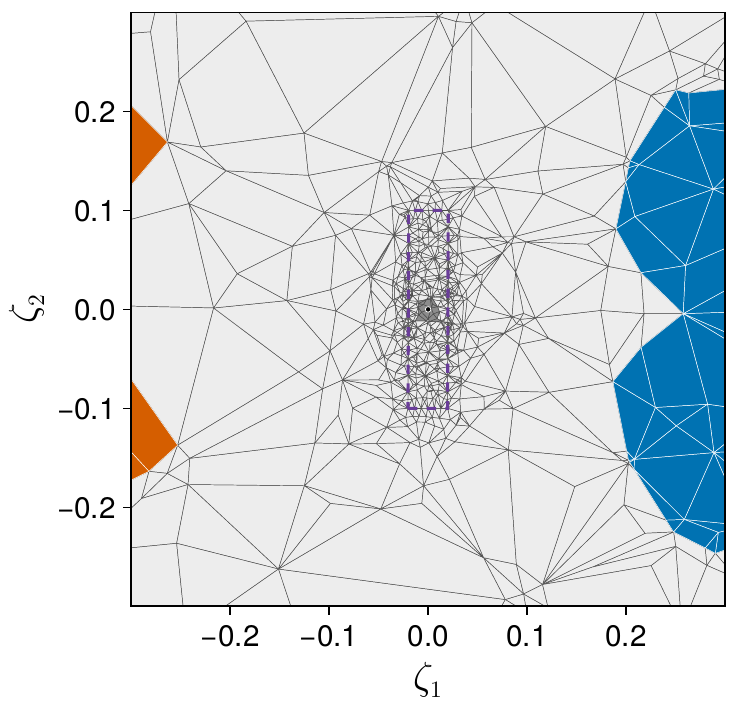}
\caption{The flow~\eqref{eq:knotvf} for $F = w^2 - (u + \beta u^2)$ with
$\beta = -0.6$, $R = 0.8$, $L = 1$, and $\nu = 10$, on a mesh
with~$457{,}502$ tetrahedra. (a)~The Morse set~$\cU$ of the periodic
orbit, which winds twice around the $z$-axis, colored by the
subcollections~$\cC_0$ through~$\cC_5$ for $p = 6$, with the same colors
as in Figure~\ref{fig:knot}(a). The black disk is the saddle~$q$, and
the diamonds are the equilibria~$A$ and~$B$ of index two. Their Morse
sets are too small to be visible. (b)~A close-up of the section of the
mesh by the plane through~$q$ which contains the first two axes of its
isolating block, in orthonormal coordinates~$\zeta_1$ and~$\zeta_2$
centered at~$q$. The dashed violet parallelogram is the section of the block,
and the medium gray tetrahedra around~$q$ (black disk) form its Morse
set. Tetrahedra of~$\cU$ are colored as in~(a), and all other
tetrahedra are light gray.}
\label{fig:knotvar}
\end{figure}

\medskip\noindent
{\bf Strongly hyperbolic equilibria.}
In the above computation, the three equilibria of index one remain in a
single Morse set. In order to demonstrate that our method can also isolate
every equilibrium in a small Morse set, we finally consider a second generating
polynomial, namely $F = w^2 - (u + \beta u^2)$ with $\beta = -0.6$,
$R = 0.8$, and $L = 1$, as well as $\nu = 10$. The parameter~$\beta$ was
chosen such that all equilibria are strongly hyperbolic, i.e., such
that the real parts of the eigenvalues at every equilibrium differ in
modulus by a factor of at most~$5.6$. The zero set~$K$ is a single
closed curve, an unknot which winds twice around the $z$-axis, see
Figure~\ref{fig:knotvar}(a). It has length~$12.18$ and
period $T \approx 1.92$. There are three equilibria, namely the
saddle $q = (0.806, 0, 0)$ of index one with eigenvalues~$-8.33$,
$-4.84$, and~$26.80$, and the two equilibria
$A = (-0.336, -0.788, -0.485)$ and $B = (-0.336, 0.788, 0.485)$ of index
two with eigenvalues~$-42.25$, $9.14$, and~$43.14$. On the boundary of
the cube $\X = [-2.5,2.5]^3$, the cosine of the angle between~$f$ and the
outward normal is at most~$-0.020$ at all sample points.

Since all equilibria are strongly hyperbolic, they admit isolating
blocks which are adapted to their eigenvectors. Let~$Q$ be the matrix
whose first column is a unit eigenvector for the one-dimensional
unstable or stable direction of an equilibrium~$x_0$, and whose other
two columns span the complementary invariant plane. Then we use the
cylinder of all points of the form~$x_0 + Q \xi$ with $|\xi_1| \le a$
and $\xi_2^2 + \xi_3^2 \le b^2$, with $b = 0.1$, as well as $a = 0.02$
at~$q$ and~$a = 0.04$ at~$A$ and~$B$. At sample points on their
boundaries, the cosine of the angle between~$f$ and the normal has
modulus at least~$0.316$, and its sign is constant on every triangle.
Together with the tube $\{ |F| = 0.3 \}$, which is closer to~$K$ than
the saddle with $|F| = 0.416$, and the level set $\{ |F| = 1.5 \}$, these
surfaces are used as constraints. Inside the blocks the maximal
tetrahedron volume is $3 \cdot 10^{-7}$, which leads to a mesh
with~$457{,}502$ tetrahedra. The cosines for the tube and the level set
are at most~$-0.361$ and~$-0.882$, respectively.

With the same sampling as above, the multivector field~$\cV_\varphi^s$
consists of~$416{,}852$ multivectors, and in this example no cycle has to
be merged. Its finest Morse decomposition consists of exactly four Morse
sets. The Morse set~$\cU$ of the periodic orbit has~$25{,}464$
tetrahedra and the Conley index of an attracting periodic orbit. The
Morse sets~$M_q$, $M_A$, and~$M_B$ of the equilibria are single
multivectors with~$50$, $51$, and~$55$ tetrahedra, with the
Conley indices of hyperbolic equilibria of index one, two, and two,
respectively. Each of them lies inside its block, within distance
about~$0.03$ of its equilibrium, see Figure~\ref{fig:knotvar}(b). Morse
decompositions of the same type are obtained for the maximal volumes~$0.014$
and~$0.03$, for the level set $\{ |F| = 2 \}$ instead of
$\{ |F| = 1.5 \}$, and for the tube $\{ |F| = 0.25 \}$. The hypotheses
of Theorem~\ref{thm:mvfperiodic} can be verified for~$\cU$ as above.
The Lefschetz homology of~$\cU$ over~$\Q$ has dimensions $1, 1, 0, 0$,
its mouth is empty, and assumptions~(C1) through~(C4) hold for $p = 4$,
$6$, and~$8$, but not for the choice~$p = 3$. In this example, the
simple Lyapunov-type test with the mean direction fails for~$40$ of
the~$20{,}720$ multivectors in~$\cC$. With the optimized direction, it
succeeds for all of them, with $v \cdot f(y) \ge 0.225 \, |f(y)|$ at
all sample points. The computation of
the mesh, the multivector field, and the Morse decomposition takes about
one and a half minutes, and the verification about one minute.

Finally, {\tt ConleyDynamics.jl\/} can also compute a connection matrix
of this Morse decomposition~\cite{mrozek:wanner:25a}. Over the
field~$\Z_2$, its nonzero entries are consistent with connecting orbits
from both~$A$ and~$B$ to the saddle~$q$, and such orbits can indeed be
found by numerical integration.
\section{Combinatorial topological dynamics}
\label{sec:background}
In this section, we recall basic definitions and results of the
theory of combinatorial multivector fields on Lefschetz complexes as
developed in~\cite{kaczynski:etal:16a, lipinski:etal:23a, mrozek:17a,
mrozek:wanner:25a}, as well as cellular decompositions which link
Lefschetz complexes to the phase spaces of classical dynamics.
\subsection{Lefschetz complexes and their homology}
\label{subsec:lefschetz}
Simplicial complexes, cubical complexes, and more general polygonal
decompositions of phase space can all be treated within the common
framework of a {\it Lefschetz complex\/}, which was introduced
in~\cite{lefschetz:42a} under the name {\it complex\/}.
\begin{definition}[Lefschetz complex]
\label{def:lefschetz}
Let~$F$ denote an arbitrary field. Then a pair~$(X,\kappa)$ is
called a {\em Lefschetz complex\/} over~$F$ if~$X$ is a finite set
which is the union of a collection of pairwise disjoint sets
$(X_k)_{k \in \N_0}$, together with a map $\kappa : X \times X \to F$
such that
\begin{equation} \label{def:lefschetz1}
  \kappa(x,y) \neq 0
  \quad\mbox{ implies }\quad
  x\in X_k \;\;\mbox{ and }\;\; y \in X_{k-1} \; ,
\end{equation}
and such that
\begin{equation} \label{def:lefschetz2}
  \sum_{z \in X} \kappa(x,z) \kappa(z,y) = 0
  \quad\mbox{ for all }\quad
  x,y \in X \; .
\end{equation}
The elements $x\in X$ are referred to as {\em cells\/}, the scalar
value~$\kappa(x,y)$ is called the {\em incidence coefficient\/} of
the cells~$x$ and~$y$, and the map~$\kappa$ is the {\em incidence
coefficient map\/}. In addition, one defines the {\em dimension\/}
of a cell $x\in X_k$ as~$k$, and denotes it by~$k = \dim x$. Whenever
the incidence coefficient map is clear from context, we just
refer to~$X$ as Lefschetz complex.
\end{definition}
For example, a {\em simplicial complex\/} is a Lefschetz complex, if one
denotes the collection of all $k$-dimensional simplices by~$X_k$, and
defines~$\kappa$ via the oriented boundary of a simplex,
see~\cite{munkres:84a}. Similarly, both {\em cubical complexes\/} and
{\em regular CW complexes\/} can be interpreted as Lefschetz complexes,
see~\cite{dlotko:etal:11a, kaczynski:etal:04a} and~\cite{massey:91a},
respectively.

\medskip\noindent
{\bf Combinatorial and topological properties of Lefschetz complexes.}
Let~$X$ denote an arbitrary Lefschetz complex. Then a {\em facet\/}
of a cell $x \in X$ is any cell~$y$ which satisfies the inequality
$\kappa(x,y) \neq 0$. One can define a partial order on the cells
of~$X$ by letting $x \le y$ if and only if for some integer
$n \in \N$ there exist cells $x = x_1, \ldots, x_n = y$ such
that~$x_k$ is a facet of~$x_{k+1}$ for all $k = 1, \ldots, n-1$.
This partial order on~$X$ is called the {\em face relation\/},
and one calls~$x$ a {\em face\/} of~$y$ whenever~$x \le y$.

Using the face relation one can also introduce a topology on a
Lefschetz complex, called the Alexandrov topology~\cite{alexandrov:37a}.
For this, a subset $C \subset X$ of a Lefschetz complex is called
{\em closed\/}, if for every $x \in C$ all the faces of the
cell~$x$ are also contained in the subset~$C$, and it is called
{\em open\/} if its complement is closed. This turns~$X$ into a
finite~$T_0$ topological space, and the {\em closure\/}~$\mathrm{cl}\, C$ of
a subset $C \subset X$ is the collection of all faces of all cells
in~$C$.

In addition to these standard topological notions, the less familiar
concept of {\em local closedness\/}, which was originally introduced
in~\cite{kuratowski:sierpinski:21a}, turns out to be essential for our
upcoming considerations. A subset $S \subset X$ is called {\em locally
closed\/}, if its {\em mouth\/} $\mathrm{mo}\, S = \mathrm{cl}\, S
\setminus S$ is closed. This property can be established in several
different ways, as the following result shows.
\begin{proposition}[Characterizations of local closedness]
\label{prop:locallyclosed}
Assume that~$S$ is a subset of a topological space~$X$. Then the
following conditions are equivalent:
\begin{itemize}
\item[(a)] $S$ is locally closed, i.e., the mouth of~$S$ is closed
           in~$X$, where $\mathrm{mo}\, S = \mathrm{cl}\, S
           \setminus S$.
\item[(b)] $S$ is an intersection of an open set in~$X$ and a
           closed set in~$X$.
\end{itemize}
In addition, if~$X$ is a Lefschetz complex one also has the following
equivalent reformulation:
\begin{itemize}
\item[(c)] $S$ is a convex set with respect to the face relation
           on~$X$, i.e., whenever we have three cells with
           $S \ni x \le y \le z \in S$, then one has to have
           $y \in S$ as well.
\end{itemize}
\end{proposition}
For a detailed proof, we refer the reader to~\cite[Proposition and
Definition~3.2.1]{mrozek:wanner:25a}, as well
as~\cite[Proposition~3.10]{lipinski:etal:23a}. Note
that in view of this result, every open and every closed set is
automatically locally closed, but the reverse implications are
generally false. The importance of local closedness is underlined
by the following result, see~\cite[Theorem~3.1]{mrozek:batko:09a}.
\begin{proposition}[Local closedness and Lefschetz subcomplexes]
\label{prop:lefschetzsub}
Let~$(X,\kappa)$ be a given Lefschetz complex over a field~$F$.
If the subset $S \subset X$ is locally closed, then~$S$ is again
a Lefschetz complex, with respect to the restriction of~$\kappa$
to $S \times S$.
\end{proposition}

\medskip\noindent
{\bf Homology of Lefschetz complexes.}
We use {\em Lefschetz homology\/}, which generalizes both simplicial
homology~\cite{munkres:84a} and cubical
homology~\cite{kaczynski:etal:04a}. For more details, we refer the
reader to~\cite{lefschetz:42a, mrozek:wanner:25a}. The {\em $k$-th
chain group\/}~$C_k(X)$ of a Lefschetz complex~$X$ is the vector space
over~$F$ of all formal linear combinations of $k$-dimensional cells, where
$C_k(X) = \{ 0 \}$ whenever $X_k = \emptyset$. The {\em boundary
map\/} $\partial_k : C_k(X) \to C_{k-1}(X)$ is the linear extension of
\begin{displaymath}
   \partial_k x = \sum_{y \in X} \kappa(x,y) y
   \quad\mbox{ for all }\quad
   x \in X_k \; .
\end{displaymath}
Condition~(\ref{def:lefschetz2}) is equivalent to $\partial_{k} \circ
\partial_{k+1} = 0$ for all $k \in \Z$, and therefore the chain groups
and the boundary maps form a chain complex. Its homology
\begin{displaymath}
  H_k(X) \; = \;
  \mathrm{ker}\;\partial_k / \mathrm{im}\;\partial_{k+1}
\end{displaymath}
is called the {\em Lefschetz homology\/} of~$X$. 

If $X_0 \subset X$ is closed, then the boundary maps induce boundary
maps on the relative chain groups $C_k(X,X_0) = C_k(X) / C_k(X_0)$, and
the homology of the resulting chain complex is the {\em relative
homology\/}~$H_*(X,X_0)$. It was shown
in~\cite[Theorem~3.5]{mrozek:batko:09a} that
$H_*(X,X_0) \cong H_*(X \setminus X_0)$, where the open set
$X \setminus X_0$ is a Lefschetz complex by
Proposition~\ref{prop:lefschetzsub}. Applying this to the closed sets
$\mathrm{mo}\, S \subset \mathrm{cl}\, S$, and using
$\mathrm{cl}\, S \setminus \mathrm{mo}\, S = S$, one obtains the
following.
\begin{corollary}[Lefschetz homology of a locally closed set]
\label{cor:relhom}
Let~$X$ denote a Lefschetz complex over the field~$F$, and suppose
that $S \subset X$ is locally closed in the Alexandrov topology of~$X$.
Then the Lefschetz homology~$H(S)$ is isomorphic to the relative
homology~$H(\mathrm{cl}\, S, \mathrm{mo}\, S)$ of the
pair~$(\mathrm{cl}\, S, \mathrm{mo}\, S)$ of closed subsets
of~$X$.
\end{corollary}
\subsection{Multivector fields and combinatorial dynamics}
\label{subsec:cmvf}
In the combinatorial setting, the phase space is represented by a
Lefschetz complex, and the rules for changes of state are encoded via
a {\em combinatorial multivector field\/}. These were introduced
in~\cite{lipinski:etal:23a, mrozek:17a} as extensions of Forman vector
fields~\cite{forman:98a, forman:98b}, and they provide considerably more
flexibility for encoding dynamical behavior.
\begin{definition}[Combinatorial multivector field]
\label{def:mvf}
Let~$X$ denote a Lefschetz complex over a field~$F$. Then a
{\em multivector field\/} $\mathcal{V}$ on~$X$ is a partition
of~$X$ into locally closed sets. Moreover, if~$x \in X$ is
any cell of the Lefschetz complex, then~$[x]_{\cV}$
denotes the unique multivector in~${\cV}$ which contains~$x$.
\end{definition}

\medskip\noindent
{\bf Multivector properties.}
The multivectors in the above definition can be thought of as the minimal
building blocks of the dynamics. Within a multivector, no further information
on the dynamics can be given. The system can change states, however, by
passing between the multivectors. The resulting {\em combinatorial dynamical
system\/} is defined through the iteration of a multivalued map.
This {\em flow map\/} is given by
\begin{equation} \label{def:piv}
   \Pi_{\cV}(x) = \mathrm{cl}\, x \cup [x]_{\cV}
   \quad\text{ for all }\quad
   x \in X \; .
\end{equation}
Thus, from a cell~$x$ it is always possible to flow toward any of its
faces, which mimics the fact that classical solutions cannot jump, and
to move freely within the multivector of~$x$, which is the finest
resolution of the dynamics in the region covered by its cells.
In particular, the only way to leave a multivector~$V$ is through its
mouth~$\mathrm{mo}\, V = \mathrm{cl}\, V \setminus V$, which therefore
acts as its {\em exit set\/}.

In view of the local closedness of a multivector, its mouth is always a
closed set. Thus, for every multivector $V \in \mathcal{V}$ the relative
homology $H_*(\mathrm{cl}\, V, \mathrm{mo}\, V)$ is well-defined, and,
as guaranteed by Corollary~\ref{cor:relhom}, is isomorphic to the
Lefschetz homology~$H_*(V)$. A multivector~$V$ is called
{\em critical\/} if $H_*(V) \neq 0$, and {\em regular\/} otherwise.
This classification mimics classical Conley theory, if one thinks of
every multivector as a small isolating block whose mouth takes the
role of the exit set. In the classical setting, a nontrivial Conley
index of an isolating block implies that its invariant part is
nonempty, while trivial flow through the block is only possible for
trivial Conley index.

\medskip\noindent
{\bf Solutions.}
If~$I \subset \R$ is an interval, then we define $I_\Z = I \cap \Z$ as
the corresponding $\Z$-interval. A {\em path\/} is a function $\rho :
[0,n]_\Z \to X$ such that $\rho(k) \in \Pi_{\mathcal{V}}(\rho(k-1))$ for
all $k = 1,\ldots,n$. Furthermore, a {\em solution\/} is a map $\gamma :
\Z \to X$ which satisfies $\gamma(k+1) \in \Pi_{\cV}(\gamma(k))$ for all
$k \in \Z$. We say that this solution {\em passes through the cell\/}
$x \in X$ if in addition one has $\gamma(0) = x$. Since every constant
map is a solution, we need the following more restrictive notion.
\begin{definition}[Essential solutions]
\label{def:essentialsol}
Let~$\cV$ denote a multivector field on a Lefschetz complex~$X$. Furthermore,
let $\gamma : \Z \to X$ denote a solution as defined above. Then~$\gamma$
is called an {\em essential solution\/}, if in addition the following holds.
If the cell~$\gamma(k)$ is contained in a regular multivector $V \in \mathcal{V}$
for some $k \in \Z$, then there exist integers $\ell_1 < k < \ell_2$ such that
$\gamma(\ell_i) \not\in V$ for $i = 1,2$. In other words, an essential solution
has to leave every regular multivector in both forward and backward time.
\end{definition}
Thus, an essential solution may stay in a critical multivector for all
time, while the flow is expected to go right through a regular
multivector. Note, however, that an essential solution could reenter the
same regular multivector again later.
\subsection{Conley index and Morse decompositions}
\label{subsec:conleymorse}
We now briefly recall the theory of {\em isolated invariant sets\/}
for multivector fields, in the sense of classical Conley
theory~\cite{conley:78a}.

\medskip\noindent
{\bf Isolating blocks and isolated invariant sets.}
Let~$\cV$ denote a multivector field on a Lefschetz
complex~$X$. Then a subset $A\subset X$ is called {\em invariant\/},
if for every cell $x\in A$ there exists an essential solution~$\rho$
through~$x$ which stays in~$A$. In other words, if we define the
{\em invariant part\/} of a set~$B \subset X$ as
\begin{equation} \label{def:invpart}
    \mathrm{Inv}_\cV(B) =
    \left\{ x \in B \,\mid\,
        \mbox{There exists an essential solution through~$x$ which lies in~$B$}
    \right\} ,
\end{equation}
then the set~$A$ is invariant if and only if one has~$A = \mathrm{Inv}_\cV(A)$.
For any set~$B$, its invariant part~$\mathrm{Inv}_\cV(B)$ is a
(possibly empty) invariant set.
\begin{definition}[Isolating blocks and isolated invariant sets]
\label{def:isoinvset}
Let~$\cV$ denote a multivector field on a Lefschetz complex~$X$. Then a
subset $N \subset X$ is called an {\em isolating block\/}, if for every
path~$\rho : [0,2]_\Z \to X$ with $\rho(0) \in N$ and $\rho(2) \in N$
one has $\rho(1) \in N$.

In addition, an invariant set~$S$ is called an {\em isolated invariant set\/},
if there exists an isolating block~$N$ such that~$S = \mathrm{Inv}_\cV(N)$,
i.e., such that~$S$ is the largest invariant subset of~$N$.
\end{definition}
Isolated invariant sets were originally introduced for Forman vector
fields in~\cite{kaczynski:etal:16a}, and later extended to multivector
fields on finite topological spaces in~\cite{lipinski:etal:23a}. The
above reformulation is due to~\cite{dey:etal:p25b}. In the following
characterization from~\cite{dey:etal:p25b, kaczynski:etal:16a,
lipinski:etal:23a}, we say that a subset of a Lefschetz complex~$X$ is
{\em $\cV$-compatible\/}, if it is a union of multivectors.
\begin{proposition}[Characterization of isolation]
\label{prop:isochar}
Let~$\cV$ denote a multivector field on a Lefschetz complex~$X$. Then the
following statements hold.
\begin{itemize}
\item[(a)] A subset $N \subset X$ is an isolating block, if and only if it
           is locally closed and $\cV$-compatible.
\item[(b)] A subset $S \subset X$ is an isolated invariant set, if and only
           if it is invariant, locally closed, and $\cV$-compatible.
\end{itemize}
\end{proposition}
In particular, an isolated invariant set~$S$ is its own smallest isolating
block, and its local closedness allows us to define its {\em Conley
index\/} as follows.
\begin{definition}[Conley index]
\label{def:conleyindex}
Let~$\cV$ denote a multivector field on a Lefschetz complex~$X$, and let
$S \subset X$ be an isolated invariant set. Then the {\em Conley
index~$CH_*(S)$ of~$S$\/} is defined as the relative (or Lefschetz) homology
\begin{displaymath}
  CH_*(S) = H_*( \mathrm{cl}\, S, \mathrm{mo}\, S) \cong H_*(S) \; .
\end{displaymath}
\end{definition}
Since an isolating block~$N$ is always locally closed, we
can and will extend the above definition also to~$N$. It was shown
in~\cite[Propositions~4.17 \& 4.19]{dey:etal:p25b} that if~$N$ is an
isolating block for the isolated invariant set~$S$, then the Conley
indices of~$N$ and~$S$ are isomorphic.

\medskip\noindent
{\bf Attractors, repellers, and Morse decompositions.}
The global dynamics of a combinatorial multivector field can be 
described in terms of Morse decompositions, which in turn are
based on the notions of attractor and repeller.
\begin{definition}[Attractor and repeller]
\label{def:ar}
Let~$\cV$ denote a multivector field on a Lefschetz complex~$X$.
Then an invariant set $S\subset X$ is called an {\em attractor\/},
if we have $\Pi_\cV(S) = S$, where the flow map~$\Pi_\cV$ was defined
in~(\ref{def:piv}). The invariant set~$S$ is called a {\em repeller\/},
if $\Pi^{-1}_{\mathcal{V}}(S) = S$.
\end{definition}
To describe the global dynamics of a multivector field, we
need the {\em ultimate backward\/} and {\em ultimate forward image\/}
of an essential solution~$\gamma : \Z \to X$, which are defined as
\begin{equation} \label{def:uim}
    \mathrm{uim}^- \gamma =
      \bigcap_{t \in \Z^-} \gamma\left( (-\infty,t] \cap \Z \right)
    \quad\mbox{ and }\quad
    \mathrm{uim}^+ \gamma =
      \bigcap_{t \in \Z^+} \gamma\left( [t,\infty) \cap \Z \right)
      \; ,
\end{equation}
respectively. In view of the finiteness of a Lefschetz complex, both
of these sets are nonempty. We use the following notion, which was
introduced in~\cite{mrozek:wanner:25a}.
\begin{definition}[Block decomposition]
\label{def:blockdecomp}
Let~$\cV$ denote a multivector field on a Lefschetz complex~$X$, and
let~$S \subset X$ be an isolated invariant set, which could be the
invariant part~$\mathrm{Inv}_\cV(X)$ of~$X$. Then the family $\cB = \left\{ B_p \, : \, p \in \P \right\}$
is called a {\em block decomposition\/} of~$S$, if~$(\P,\leq)$ is a
finite poset, the sets~$B_p$ are pairwise disjoint isolating blocks
in~$S$, and the following holds:
\begin{itemize}
\item[(B1)] If~$\gamma : \Z \to S$ is an arbitrary essential solution
            in~$S$, then there exist indices $p,q \in \P$ such that
            both $\mathrm{uim}^- \gamma \subset B_p$ and
            $\mathrm{uim}^+ \gamma \subset B_q$ are satisfied.
\item[(B2)] If~$\rho : [0,n]_\Z \to S$ is a path in~$S$ such that
            $\rho(0) \in B_p$ and $\rho(n) \in B_q$, then one has $p \ge q$.
            Moreover, if the equality $p = q$ holds, then
            $\mathrm{im}\,\rho \subset B_p$.
\end{itemize}
The elements of~$\cB$ are called {\em blocks\/}. If in addition
every~$B_p$ is an isolated invariant set, then~$\cB$ is called a
{\em Morse decomposition\/} of~$S$, and the blocks are called
{\em Morse sets\/}. In this case we usually write~$\cM = \left\{ M_p
\, : \, p \in \P \right\}$.
\end{definition}
The above formulation is taken from~\cite[Definition~4.8]{dey:etal:p25b},
which is equivalent to the original definition
in~\cite[Definition~7.2.5]{mrozek:wanner:25a}. If~$\cB$ is a block
decomposition, then the invariant parts $M_p = \mathrm{Inv}_\cV(B_p)$
form a Morse decomposition of~$S$. Moreover, there always exists a
finest block decomposition of a multivector field, and it can be found
by determining the strongly connected components of the digraph
associated with the flow map~$\Pi_\cV : X \multimap X$,
see~\cite{lipinski:etal:23a}.
\begin{definition}[Morse intervals]
\label{def:morseinterval}
Let~$\cV$ denote a multivector field on a Lefschetz complex~$X$,
let $S \subset X$ be an isolated invariant set, and let~$\cM$ be
a Morse decomposition of~$S$. In addition, let $I \subset \P$
denote a convex subset of the poset~$\P$, i.e., whenever one has
$p,q,r \in \P$ with $p \le q \le r$ and $p,r \in I$, then we
also have $q \in I$. Then the {\em Morse interval\/}~$M_I$ is
the set of all cells $x \in X$ through which there exists an essential
solution $\gamma : \Z \to S$ such that $\mathrm{uim}^- \gamma \subset M_q$
and $\mathrm{uim}^+ \gamma \subset M_p$ for $p,q \in I$. The Morse
interval~$M_I$ is again an isolated invariant set,
see~\cite{mrozek:wanner:25a}.
\end{definition}
If the convex set~$I$ is a {\em down set\/}, i.e., if with every
$p \in I$ it also contains all elements $q \in \P$ with $q \le p$, then
the Morse interval~$M_I$ is an attractor of~$\cV$ restricted to~$S$,
i.e., it satisfies $\Pi_\cV(M_I) \cap S = M_I$. If $S = X$, this is an
attractor in the sense of Definition~\ref{def:ar}. Morse decompositions
also give rise to connection matrices, for which we refer the reader
to~\cite{mrozek:wanner:25a}.
\subsection{Cellular complexes}
\label{subsec:cellcomplex}
In order to relate combinatorial dynamics to classical flows, one has to
bridge the gap between Lefschetz complexes and the usually Hausdorff phase
spaces of classical dynamics. For this, we use the notion of {\em cellular
space\/} from~\cite{mrozek:etal:22a}, which we briefly recall in the
following.

Let~$\X$ be a metrizable topological space. Then a {\em
$d$-dimensional cell\/} is a subset $\sigma\subset \X$ which is
homeomorphic to the closed unit ball in~$\R^d$, and we denote its
dimension $d = \dim\sigma$. The associated {\em open cell\/}
$\stackrel{\circ}{\sigma}$ and the {\em cellular boundary\/}
$\partial\sigma$ of the cell~$\sigma$ are defined as the image of the
open unit ball and of the unit sphere in~$\R^d$, respectively, with
respect to the same homeomorphism. These notions are independent of
the choice of homeomorphism.
Note, however, that the cellular boundary~$\partial\sigma$ need not
coincide with the topological boundary of~$\sigma$ in~$\X$, and that the
open cell $\stackrel{\circ}{\sigma}$ need not be the topological interior
of~$\sigma$.

A finite family~$\cX$ of cells in~$\X$ is called a {\em cellular
decomposition\/} of~$\X$ if the following two conditions are satisfied:
\begin{itemize}[widest=(CD1),leftmargin=*,align=left]
\item[(CD1)] If $\stackrel{\circ}{\sigma} \cap\, \tau \neq \emptyset$, then
             $\sigma \subset \tau$, for all cells $\sigma, \tau \in \cX$.
\item[(CD2)] We have the representation
             $\X = \bigcup_{\sigma \in \cX} \stackrel{\circ}{\sigma}$.
\end{itemize}
Given two cells $\tau, \sigma \in \cX$ with $\tau \subset \sigma$, we
say that~$\tau$ is a {\em face\/} of~$\sigma$, and that~$\sigma$ is a
{\em coface\/} of~$\tau$. The face or coface is called {\em proper\/}
if one has $\sigma \neq \tau$. A cell is called {\em top-dimensional},
or a {\em toplex\/}, if it is not a proper face of any other cell, and
we denote the family of all toplexes by~$\cX^{\rm top}$. The {\em
star\/} of a cell~$\sigma \in \cX$ is the family of all cofaces
of~$\sigma$, denoted $\mathrm{Star}\,\sigma$.

A metrizable topological space~$\X$ which admits a cellular decomposition
is called a {\em cellular space\/}. Every cellular space is compact, and
it was shown in~\cite{mrozek:etal:22a} that the cellular spaces are
precisely the finite regular CW complexes. In particular, every cellular
decomposition~$\cX$ is a Lefschetz complex over any field~$F$, whose
incidence coefficients are given by the degrees of the attaching maps,
see~\cite{massey:91a}. These incidence coefficients are~$\pm 1$ for
every cell and its codimension one faces, and every proper face of
a cell can be reached through a sequence of faces of codimension
one. Consequently, the face relation of
Section~\ref{subsec:lefschetz} coincides with the inclusion of cells, and
the Alexandrov topology, the closure, the star, and all related notions
have the same meaning, regardless of whether~$\cX$ is viewed as a
cellular decomposition or as a Lefschetz complex.

In the sequel we assume that~$\X$ is a fixed cellular space with
cellular decomposition~$\cX$. The following results are all proven
in~\cite{mrozek:etal:22a}.
\begin{proposition}[Open cells form a partition, {\cite{mrozek:etal:22a}}]
\label{prop:opencellspartition}
The collection of open cells $\{ \stackrel{\circ}{\sigma} \, \mid \sigma
\in \cX \}$ forms a partition of~$\X$. In particular, for any two
cells $\sigma, \tau \in \cX$ one has
$\stackrel{\circ}{\sigma} \cap \stackrel{\circ}{\tau} \;\neq \emptyset$
if and only if $\sigma = \tau$.
\end{proposition}
It follows that for each point $x \in \X$ there is a unique cell
$\sigma \in \cX$ such that~$x \in \;\stackrel{\circ}{\sigma}$. This
defines the {\em point-to-cell map\/}~$\Sigma : \X \to \cX$ by
$\Sigma(x) = \sigma$.

For a subfamily $\cA \subset \cX$ we define its {\em support\/} by
$|\cA| = \bigcup_{\sigma \in \cA} \stackrel{\circ}{\sigma}$. A subset
$A \subset \X$ is called {\em representable\/} if there exists a
collection $\cA \subset \cX$ with $A = |\cA|$. By
Proposition~\ref{prop:opencellspartition}, if such a family exists it
is unique. The cells~$\sigma$, $\stackrel{\circ}{\sigma}$,
and~$\partial\sigma$ are representable for each $\sigma \in \cX$.
\begin{proposition}[Properties of representable sets and support,
{\cite{mrozek:etal:22a}}]
\label{prop:support-repbl}
A subset $A \subset \X$ is representable if and only if for every
$\sigma \in \cX$ the condition
$\stackrel{\circ}{\sigma} \cap \, A \neq \emptyset$ implies
$\stackrel{\circ}{\sigma} \;\subset A$. Moreover, for any two families
$\cA, \cB \subset \cX$ one has
\begin{displaymath}
   |\cA \cup \cB| = |\cA| \cup |\cB|, \quad
   |\cA \cap \cB| = |\cA| \cap |\cB|, \quad
   |\cA \setminus \cB| = |\cA| \setminus |\cB|,
\end{displaymath}
so that union, intersection, and difference of representable sets are
again representable.
\end{proposition}
The next two results show that the Alexandrov topology of~$\cX$ and the
inherent metric topology of~$\X$ are compatible in a strong sense.
\begin{proposition}[Openness of the star and closure identity,
{\cite{mrozek:etal:22a}}]
\label{prop:staropen}
For every $\sigma \in \cX$, the support~$|\mathrm{Star}\,\sigma|$ is
open in~$\X$. Moreover, $|\mathrm{cl}\,\sigma| = \sigma$ for every
$\sigma \in \cX$, where~$\mathrm{cl}\,\sigma$ denotes the closure
of~$\sigma$ in the Alexandrov topology of~$\cX$.
\end{proposition}
For a toplex~$\sigma$ one has $\mathrm{Star}\,\sigma = \{\sigma\}$, and
therefore the open cell~$\stackrel{\circ}{\sigma}$ is open in~$\X$.
\begin{proposition}[Topological properties of the point-to-cell map,
{\cite{mrozek:etal:22a}}]
\label{prop:ptocellmap}
The point-to-cell map~$\Sigma : \X \to \cX$ is a continuous, open
surjection. Moreover, $\Sigma^{-1}(\cA) = |\cA|$ and
$\Sigma(|\cA|) = \cA$ for every $\cA \subset \cX$. In particular,
a representable set~$|\cA|$ is open (respectively closed) in~$\X$
if and only if~$\cA$ is open (respectively closed) in the
Alexandrov topology of~$\cX$.
\end{proposition}
Since $f^{-1}(\mathrm{cl}\,B) = \mathrm{cl}\,f^{-1}(B)$ holds for every
continuous open map $f : X \to Y$ between topological spaces and every
$B \subset Y$, Proposition~\ref{prop:ptocellmap} implies
\begin{equation} \label{eq:supportclosure}
   \mathrm{cl}\,|\cA| \; = \; |\mathrm{cl}\,\cA|
   \qquad\mbox{ for every }\qquad
   \cA \subset \cX \; ,
\end{equation}
where on the left the closure is in~$\X$, and on the right in
the Alexandrov topology of~$\cX$. The final two results relate the
topology of~$\X$ to the combinatorial structure of~$\cX$.
\begin{proposition}[Representable closed sets are compact ANRs,
{\cite{mrozek:etal:22a}}]
\label{prop:anr}
If $\cA \subset \cX$ is closed, then~$|\cA|$ is a compact ANR.
\end{proposition}
\begin{proposition}[Homology isomorphism via the point-to-cell map,
{\cite{mrozek:etal:22a}}]
\label{prop:homoisom}
Let $\cB \subset \cA$ be closed subfamilies of~$\cX$. Then the
restriction~$\Sigma_{|\cA|} : (|\cA|, |\cB|) \to (\cA, \cB)$ of the
point-to-cell map is a well-defined continuous map of pairs. Moreover,
the induced map in singular homology
\begin{displaymath}
   H_*\!\left(\Sigma_{|\cA|}\right) : H_*(|\cA|, |\cB|)
   \;\longrightarrow\;
   H_*^{\rm sing}(\cA, \cB)
\end{displaymath}
is an isomorphism, where~$H_*^{\rm sing}$ denotes singular homology of
the finite spaces~$(\cA, \cB)$.
\end{proposition}
While~\cite{mrozek:etal:22a} considers singular homology with rational
coefficients, the proof of Proposition~\ref{prop:homoisom} only uses the
acyclicity of open balls, deformation retractions, and the Mayer-Vietoris
sequence, and it therefore remains valid over an arbitrary field~$F$. We
also need the singular homology of representable sets in terms of
Lefschetz homology. For closed $\cB \subset \cA \subset \cX$, the
sets~$|\cA|$ and~$|\cB|$ are subcomplexes of the regular CW
complex~$\X$, whose cellular chain complexes over~$F$ are the
Lefschetz chain complexes of~$\cA$ and~$\cB$. Since cellular and
singular homology agree for arbitrary coefficients,
see~\cite[Chapters~IX and~X]{massey:91a}, the five lemma yields
\begin{equation} \label{eq:lefsing}
   H_*(|\cA|, |\cB|) \; \cong \; H_*(\cA, \cB)
   \qquad\mbox{ for all closed }\qquad
   \cB \subset \cA \subset \cX \; ,
\end{equation}
with singular homology on the left and Lefschetz homology on the right,
which is the meaning of~$H_*$ for families of cells throughout.

\section{Construction of combinatorial multivector fields}
\label{sec:construction}
In this section we show how a classical flow on a region of phase space,
together with an arbitrary finite cellular decomposition of this region,
gives rise to combinatorial multivector fields from which rigorous
conclusions can be drawn about the flow. The strongly accumulating
multivector fields of Section~\ref{subsec:strongisoblocks} will be the
building blocks for the detection of periodic orbits in
Section~\ref{sec:periodic}.
\subsection{Dynamical transitions and minimal multivector fields}
\label{subsec:dyntrans}
Multivector fields turn out to be extremely flexible for encoding
dynamical behavior. This is partly due to the fact that they can be
constructed in a canonical way from a collection of {\em dynamical
transitions\/}, i.e., from a collection of subsets of the Lefschetz
complex within which the dynamics has to be able to move freely.
In order to make this precise, we need a few preparations. Throughout
this subsection, let~$X$ denote a Lefschetz complex, which we consider
as a finite topological space with respect to the Alexandrov topology
induced by the face relation~$\le$, see Section~\ref{subsec:lefschetz}.

\medskip\noindent
{\bf Locally closed hulls and connectedness.}
Recall that the closure~$\mathrm{cl}\, A$ of a subset $A \subset X$
consists of all faces of cells in~$A$. Dually, we define the {\em open
hull\/} of~$A$ as
\begin{displaymath}
   \mathrm{opn}\, A \; = \; \left\{ y \in X \; \mid \;
     x \le y \;\mbox{ for some }\; x \in A \right\} ,
\end{displaymath}
i.e., $\mathrm{opn}\, A$ is the collection of all cofaces of cells in~$A$.
Since the open sets in the Alexandrov topology are precisely the sets
which contain all cofaces of their elements, the set~$\mathrm{opn}\, A$
is the smallest open subset of~$X$ which contains~$A$. We further need
the following well-known characterization of connectedness in finite
topological spaces. A subset $A \subset X$ is connected with respect to 
the subspace topology if and only if for any two cells $x, y \in A$ 
there exists a {\em fence\/} in~$A$ from~$x$ to~$y$, i.e., a finite 
sequence $x = x_0, x_1, \ldots, x_n = y$ of cells in~$A$ such that any 
two consecutive cells~$x_{k-1}$ and~$x_k$ are comparable with respect
to the face relation. In particular, any set consisting of two comparable 
cells is connected. For a proof of this result, we refer the reader
for example to~\cite[Proposition~1.2.4]{barmak:11a}. Crucial for our
main construction in this section is the following notion.

\begin{definition}[Locally closed hull]
\label{def:lchull}
The {\em locally closed hull\/} of a subset $A \subset X$ is defined as
\begin{displaymath}
   \mathrm{lch}\, A \; = \; \mathrm{opn}\, A \,\cap\, \mathrm{cl}\, A
   \; = \; \left\{ y \in X \; \mid \;
     x \le y \le z \;\mbox{ for some }\; x, z \in A \right\} .
\end{displaymath}
\end{definition}

The second representation in the above definition follows immediately
from the definitions of the open hull and the closure. The locally
closed hull has the following properties.

\begin{lemma}[Properties of the locally closed hull]
\label{lem:lchull}
Let~$X$ denote a Lefschetz complex, and let $A \subset X$
be arbitrary. Then the following hold:
\begin{itemize}
\item[(a)] The set~$\mathrm{lch}\, A$ is locally closed and
           contains~$A$.
\item[(b)] If $S \subset X$ is locally closed and satisfies
           $A \subset S$, then $\mathrm{lch}\, A \subset S$. In other
           words, $\mathrm{lch}\, A$ is the smallest locally closed
           subset of~$X$ which contains~$A$.
\item[(c)] If~$A$ is connected, then so is~$\mathrm{lch}\, A$.
\end{itemize}
\end{lemma}

\begin{proof}
Assertion~(a) follows from Proposition~\ref{prop:locallyclosed}(b),
since~$\mathrm{lch}\, A$ is the intersection of an open and a closed
set, and the inclusion $A \subset \mathrm{lch}\, A$ is clear. For~(b),
let $y \in \mathrm{lch}\, A$ and choose two points $x, z \in A$ with 
$x \le y \le z$. Since $x, z \in S$ and~$S$ is convex with respect to
the face relation by Proposition~\ref{prop:locallyclosed}(c), we obtain 
$y \in S$. Finally, for~(c) note that every cell $y \in \mathrm{lch}\, A$ 
is comparable to some cell $x \in A$, i.e., there is a fence of length one
in~$\mathrm{lch}\, A$ from~$y$ to an element of~$A$. Since any two cells
in~$A$ can be joined by a fence in $A \subset \mathrm{lch}\, A$, the
fence characterization of connectedness implies that~$\mathrm{lch}\, A$
is connected.
\end{proof}

In addition, we need to know that the connected components of a locally 
closed set are again locally closed.

\begin{lemma}[Components of locally closed sets]
\label{lem:lccomponents}
Let $S \subset X$ be locally closed and let~$C$ be a connected component
of~$S$. Then~$C$ is locally closed. Consequently, if~$\cV$ is a
multivector field on~$X$, then the collection of all connected components
of all multivectors in~$\cV$ is again a multivector field on~$X$.
\end{lemma}

\begin{proof}
According to Proposition~\ref{prop:locallyclosed}(c) we have to show that~$C$
is convex. Thus, let $x, z \in C$ and $y \in X$ with $x \le y \le z$. Since~$S$
is convex, we have $y \in S$. Moreover, the set $\{x,y\} \subset S$ consists
of two comparable cells and is therefore connected. Thus, the set
$C \cup \{y\} \subset S$ is connected, and the maximality of the
component~$C$ yields $y \in C$. The second statement follows, since
the components of the multivectors in~$\cV$ are pairwise disjoint,
cover~$X$, and are locally closed.
\end{proof}

\medskip\noindent
{\bf The refinement order and minimal multivector fields.}
If~$\cP$ and~$\cQ$ are two partitions of~$X$, we say that~$\cP$ is
{\em finer\/} than~$\cQ$, or that~$\cQ$ is {\em coarser\/} than~$\cP$,
and write $\cP \sqsubseteq \cQ$, if every set in~$\cP$ is contained in
some set of~$\cQ$. This defines a partial order on the collection of all
partitions of~$X$, called the {\em refinement order\/}. Since multivector
fields are partitions, it applies in particular to multivector fields,
and minimality of a multivector field will always be understood with
respect to this order. Finally, if~$\cS$ is an arbitrary collection
of subsets of~$X$, then we let~$\gpart{\cS}$ denote the partition
of~$X$ into the equivalence classes of the smallest equivalence relation
on~$X$ which relates any two cells that lie in a common set $S \in \cS$.
Clearly, every set $S \in \cS$ is contained in a single element
of~$\gpart{\cS}$, and if~$\cQ$ is any partition of~$X$ with this
property, then $\gpart{\cS} \sqsubseteq \cQ$. 

We can now state and prove the main result of this subsection. It shows
that for any collection of prescribed dynamical transitions there exists
a unique finest multivector field which allows for these transitions.

\begin{theorem}[Minimal multivector fields via dynamical transitions]
\label{thm:dyntrans}
Let~$X$ be a Lefschetz complex and let~$\cD$ denote an arbitrary collection
of subsets of~$X$. Then there exists a uniquely determined multivector
field~$\cV_\cD$ on~$X$ which satisfies the following two conditions:
\begin{itemize}
\item[(a)] For every $D \in \cD$ there is a $V \in \cV_\cD$ with
           $D \subset V$.
\item[(b)] If~$\cW$ is any multivector field on~$X$ which satisfies~(a),
           then $\cV_\cD \sqsubseteq \cW$.
\end{itemize}
In other words, $\cV_\cD$ is the minimal multivector field which
satisfies~(a). If in addition every dynamical transition set 
$D \in \cD$ is connected, then all multivectors of~$\cV_\cD$
are connected.
\end{theorem}

Note that the sets in~$\cD$ do not have to be disjoint, and their
union does not have to exhaust~$X$. One should think of the sets
in~$\cD$ as all allowable dynamical transitions that can occur between
cells in~$X$, in addition to the always-allowed flow toward the boundary
of a cell which is encoded in the flow map~$\Pi_\cV$ defined
in~(\ref{def:piv}).

\begin{proof}
We construct~$\cV_\cD$ iteratively. Let $\cP_0 = \gpart{\cD}$, and
for $k \ge 0$ define
\begin{displaymath}
   \cP_{k+1} \; = \; \gpart{ \left\{ \mathrm{lch}\, P \,\mid\,
     P \in \cP_k \right\} } .
\end{displaymath}
Since $P \subset \mathrm{lch}\, P$ by Lemma~\ref{lem:lchull}(a), every
set in~$\cP_k$ is contained in a set of~$\cP_{k+1}$, i.e., we have
the relation~$\cP_k \sqsubseteq \cP_{k+1}$. In particular, either
$\cP_{k+1} = \cP_k$, or~$\cP_{k+1}$ has strictly fewer elements
than~$\cP_k$. Since~$X$ is finite, there exists an index~$K$ such
that $\cP_K = \cP_{K+1}$. We define $\cV_\cD = \cP_K$.

We first show that~$\cV_\cD$ is a multivector field. Let $P \in \cP_K$.
Then $\mathrm{lch}\, P$ is contained in a single element of $\cP_{K+1} =
\cP_K$, and since this element contains $P \subset \mathrm{lch}\, P$
and~$\cP_K$ is a partition, it has to be~$P$ itself. This shows
$\mathrm{lch}\, P \subset P$, and therefore $P = \mathrm{lch}\, P$ is
locally closed by Lemma~\ref{lem:lchull}(a). Thus~$\cV_\cD$ is a partition
of~$X$ into locally closed sets, i.e., a multivector field. Moreover,
every $D \in \cD$ is contained in an element of~$\cP_0$, and
$\cP_0 \sqsubseteq \cP_K$ shows that~$\cV_\cD$ also satisfies~(a).

To verify~(b), let~$\cW$ be a multivector field which satisfies~(a). We
show by induction that one has~$\cP_k \sqsubseteq \cW$ for all $k \ge 0$.
For $k = 0$ this follows from the fact that every $D \in \cD$ lies in a
single element of~$\cW$, together with the minimality property of~$\gpart{\cD}$.
Suppose now that we have $\cP_k \sqsubseteq \cW$, and let $P \in \cP_k$. Then
there exists a multivector $W \in \cW$ with $P \subset W$, and since~$W$ is
locally closed, Lemma~\ref{lem:lchull}(b) implies $\mathrm{lch}\, P \subset
W$. Thus, for every $P \in \cP_k$ the set~$\mathrm{lch}\, P$ lies in a single
element of~$\cW$, and the minimality property of~$\gpart{\cdot}$
yields $\cP_{k+1} \sqsubseteq \cW$. This completes the induction, and in
particular we obtain $\cV_\cD = \cP_K \sqsubseteq \cW$. Uniqueness
of~$\cV_\cD$ is now immediate. If~$\cV$ and~$\cV'$ both satisfy~(a)
and~(b), then $\cV \sqsubseteq \cV'$ and $\cV' \sqsubseteq \cV$, and the
antisymmetry of the refinement order gives $\cV = \cV'$.

Finally, assume that every $D \in \cD$ is connected, and let~$\cV^c$
denote the collection of all connected components of all multivectors
in~$\cV_\cD$. By Lemma~\ref{lem:lccomponents}, the collection~$\cV^c$ is
a multivector field, and clearly $\cV^c \sqsubseteq \cV_\cD$. Moreover,
every $D \in \cD$ is a connected subset of some multivector $V \in \cV_\cD$,
and therefore it is contained in a single connected component of~$V$.
Hence~$\cV^c$ satisfies~(a), and~(b) implies $\cV_\cD \sqsubseteq \cV^c$.
Together we obtain $\cV_\cD = \cV^c$, i.e., all multivectors of~$\cV_\cD$
are connected.
\end{proof}

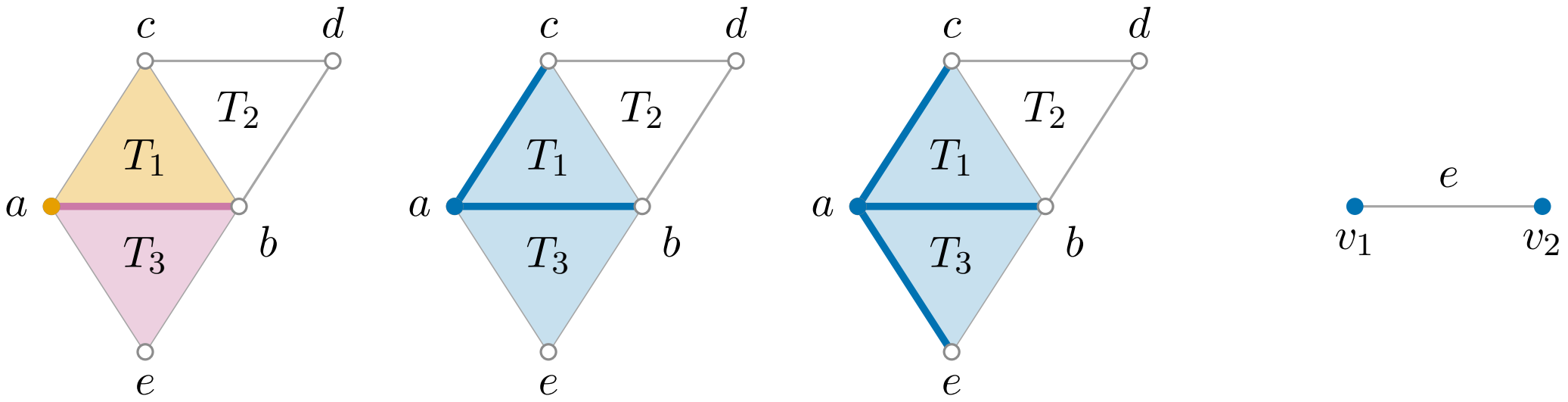
\begin{figure}[tb]
\centering
\tikzsetnextfilename{lchull}%
\tikzset{
  lchcell/.style={line width=0.6pt, black!35},
  lchvert/.style={fill=white, draw=black!45, line width=0.6pt},
}
\newcommand{\lchbase}{%
  \coordinate (a) at (0,0);    \coordinate (b) at (2,0);
  \coordinate (c) at (1,1.55); \coordinate (d) at (3,1.55);
  \coordinate (e) at (1,-1.55);
  \draw[lchcell] (a) -- (b) -- (c) -- cycle (b) -- (d) -- (c)
                 (a) -- (e) -- (b);
}
\newcommand{\lchverts}{%
  \foreach \p in {a,b,c,d,e} \filldraw[lchvert] (\p) circle (2.3pt);
}
\newcommand{\lchlabels}{%
  \node[left=2pt]  at (a) {$a$};  \node[below right=1pt] at (b) {$b$};
  \node[above=2pt] at (c) {$c$};  \node[above=2pt] at (d) {$d$};
  \node[below=2pt] at (e) {$e$};
  \node at (1,0.52) {$T_1$}; \node at (2,1.03) {$T_2$};
  \node at (1,-0.52) {$T_3$};
}
\begin{tikzpicture}[scale=0.82]
  \begin{scope}
    \lchbase
    \fill[oiorange!35] (a) -- (b) -- (c) -- cycle;
    \fill[oipurple!35] (a) -- (b) -- (e) -- cycle;
    \draw[oipurple, line width=1.8pt] (a) -- (b);
    \lchverts
    \fill[oiorange] (a) circle (2.6pt);
    \lchlabels
    \node at (1.5,-2.5) {(a) $D_1$ and $D_2$};
  \end{scope}
  \begin{scope}[xshift=4.3cm]
    \lchbase
    \fill[oiblue!22] (a) -- (b) -- (c) -- cycle (a) -- (b) -- (e) -- cycle;
    \draw[oiblue, line width=1.8pt] (a) -- (b) (a) -- (c);
    \lchverts
    \fill[oiblue] (a) circle (2.6pt);
    \lchlabels
    \node at (1.5,-2.5) {(b) A set in $\cP_1$};
  \end{scope}
  \begin{scope}[xshift=8.6cm]
    \lchbase
    \fill[oiblue!22] (a) -- (b) -- (c) -- cycle (a) -- (b) -- (e) -- cycle;
    \draw[oiblue, line width=1.8pt] (a) -- (b) (a) -- (c) (a) -- (e);
    \lchverts
    \fill[oiblue] (a) circle (2.6pt);
    \lchlabels
    \node at (1.5,-2.5) {(c) A multivector in $\cV_\cD$};
  \end{scope}
  \begin{scope}[xshift=13.9cm]
    \coordinate (v1) at (0,0); \coordinate (v2) at (2,0);
    \draw[black!35, line width=0.6pt] (v1) -- (v2);
    \fill[oiblue] (v1) circle (2.6pt) (v2) circle (2.6pt);
    \node[below=2pt] at (v1) {$v_1$}; \node[below=2pt] at (v2) {$v_2$};
    \node[above=1pt] at (1,0) {$e$};
    \node at (1,-2.5) {(d) $\cD = \{\{v_1,v_2\}\}$};
  \end{scope}
\end{tikzpicture}
\caption{The construction in the proof of Theorem~\ref{thm:dyntrans} for
the simplicial complex which consists of the triangles~$T_1$, $T_2$,
and~$T_3$ and all of their faces. (a)~The two dynamical transitions
$D_1 = \{a, T_1\}$ in orange and $D_2 = \{ab, T_3\}$ in purple are two
of the sets of $\cP_0 = \gpart{\cD}$. (b)~The locally closed hull
$\mathrm{lch}\, D_1 = \{a, ab, ac, T_1\}$ contains the edge~$ab$, and
therefore the two sets are merged in~$\cP_1$. (c)~Taking the locally closed
hull once more adds the edge~$ae$. This leads to the multivector
$\{a, ab, ac, ae, T_1, T_3\}$ of~$\cV_\cD$, while all other cells form
singletons. (d)~The example after the proof, in which~$\cV_\cD$ contains
the disconnected multivector $\{v_1, v_2\}$.}
\label{fig:lchull}
\end{figure}

We would like to point out that without the connectedness assumption
on the sets in~$\cD$, the minimal multivector field~$\cV_\cD$ can in fact
contain disconnected multivectors. For example, consider the Lefschetz
complex $X = \{ v_1, v_2, e \}$ consisting of an edge~$e$ and its two
vertices~$v_1$ and~$v_2$, together with $\cD = \{ \{v_1, v_2\} \}$.
Then $\mathrm{lch}\, \{v_1,v_2\} = \{v_1,v_2\}$ and
$\cV_\cD = \{ \{v_1,v_2\}, \{e\} \}$. In this situation, the only
multivector field with connected multivectors which satisfies~(a) is the
trivial multivector field~$\{ X \}$. In our applications, however, the
dynamical transitions will always be given by connected sets.
The construction in the proof of Theorem~\ref{thm:dyntrans}, as well as
this example, are illustrated in Figure~\ref{fig:lchull}.

The characterization of~$\cV_\cD$ in Theorem~\ref{thm:dyntrans} immediately
implies that the minimal multivector field depends monotonically on the
prescribed transitions. In fact, if~$\cD$ and~$\cD'$ are two collections of
subsets of~$X$ such that every set $D \in \cD$ is contained in some set
$D' \in \cD'$, then~$\cV_{\cD'}$ satisfies condition~(a) of
Theorem~\ref{thm:dyntrans} for the collection~$\cD$, and therefore~(b)
yields the relation $\cV_\cD \sqsubseteq \cV_{\cD'}$. This observation will 
allow us later on to replace the exact dynamical transitions of a flow by 
computable over-approximations.

The proof of Theorem~\ref{thm:dyntrans} is constructive, and the iterative
merging of locally closed hulls described there has been implemented in
the Julia package {\tt ConleyDynamics.jl\/}~\cite{wanner:25a} as the
function {\tt create\_mvf\_hull}. 
\subsection{Accumulating multivector fields}
\label{subsec:admissibility}
We now turn to the dynamical transitions which a classical flow induces
on an {\em arbitrary\/} cellular decomposition of a region in phase
space. In contrast to~\cite{mrozek:etal:22a}, no transversality
assumptions in the interior of the region are needed.

\medskip\noindent
{\bf Standing hypotheses.}
From now on, we assume that the following two crucial hypotheses are
satisfied.
\begin{itemize}[widest=(H2),leftmargin=*,align=left]
\item[(H1)] The region of interest $\X \subset \R^d$ is compact,
and~$\cX$ is a finite cellular decomposition of~$\X$ as in
Section~\ref{subsec:cellcomplex}, for example a triangulation. We assume
that~$\cX$ is {\em homogeneous\/}, i.e., every cell of~$\cX$ is a face of
a $d$-dimensional cell, and that~$\varphi$ is a flow on~$\R^d$ (or on an
open subset of~$\R^d$ containing~$\X$).
\item[(H2)] Every point~$x$ of the topological boundary~$\mathrm{bd}\,\X$
of~$\X$ in~$\R^d$ is of one of the following three types, where in each
case~$\varepsilon > 0$ denotes a suitable constant which depends on~$x$:
\begin{itemize}[widest=(c),leftmargin=*,align=left]
\item[(a)] The point~$x$ is a {\em strong exit point\/}, i.e., we have both
           $\varphi((0,\varepsilon),x) \cap \X = \emptyset$ and the inclusion
           $\varphi((-\varepsilon,0),x) \subset \mathrm{int}\,\X$.
\item[(b)] The point~$x$ is a {\em strong entrance point\/}, i.e., we have both
           $\varphi((0,\varepsilon),x) \subset \mathrm{int}\,\X$ and the equality
           $\varphi((-\varepsilon,0),x) \cap \X = \emptyset$.
\item[(c)] The point~$x$ is an {\em external tangency point\/}, i.e., we have both
           $\varphi((0,\varepsilon),x) \cap \X = \emptyset$ and
           $\varphi((-\varepsilon,0),x) \cap \X = \emptyset$.
\end{itemize}
Let~$\X^-$ denote the set of all points of type~(a) or~(c), and let~$\X^+$
denote the set of all points of type~(b) or~(c). Then both sets are
representable, i.e., we have $\X^- = |\cX^-|$ and $\X^+ = |\cX^+|$ for
subfamilies $\cX^-, \cX^+ \subset \cX$, and the family~$\cX^-$ is closed.
\end{itemize}
Note that the three types in~(H2) are mutually exclusive. The cells
in~$\cX^-$ are called {\em exit cells\/}, the cells in~$\cX^+$ are called
{\em entrance cells\/}, and we refer to the ones in
$\cX_\partial = \cX^- \cup \cX^+$ as {\em boundary cells\/}. Then the
topological boundary $\mathrm{bd}\,\X = \X^- \cup \X^+ = |\cX_\partial|$ is 
representable as well. Moreover, Proposition~\ref{prop:support-repbl}
shows that all points in the open cell of a boundary cell are of the same
type. In particular, the cells in $\cX^- \cap \cX^+$ consist of external
tangency points.

\begin{figure}[tb]
\centering
\newcommand{\htwohexagon}{(1.7320508,1) -- (0,2) -- (-1.7320508,1)
   -- (-1.7320508,-1) -- (0,-2) -- (1.7320508,-1) -- cycle}
\newcommand{\htwolattice}[1]{%
  \begin{scope}
    \clip \htwohexagon;
    \foreach \k in {-2,...,2}
      \draw[#1] ({0.8660254*\k},-2.2) -- ({0.8660254*\k},2.2);
    \foreach \m in {-4,...,4} {
      \draw[#1] (-2,{\m-1.1547005}) -- (2,{\m+1.1547005});
      \draw[#1] (-2,{\m+1.1547005}) -- (2,{\m-1.1547005});}
  \end{scope}}
\newcommand{\htwopanel}[1]{%
\begin{tikzpicture}[scale=0.95]
  \ifnum#1=0
    \fill[black!5] \htwohexagon;
    \htwolattice{black!30, line width=0.5pt}
    \foreach \y in {-2,-1.25,-0.75,-0.25,0.25,0.75,1.25,2} {
      \draw[oigreen!75, line width=1.0pt] (-2.45,\y) -- (2.45,\y);
      \draw[oigreen!75, line width=1.0pt, -{Stealth[length=5pt,width=4.5pt]}]
        (2.25,\y) -- (2.45,\y);}
  \else
    \fill[oisky!30] \htwohexagon;
    \htwolattice{black!55, line width=0.6pt}
    \draw[white, line width=2.2pt] (0,2) -- (1.7320508,1) -- (1.7320508,-1)
      -- (0,-2);
    \draw[black!45, line width=0.8pt, dashed] (0,2) -- (1.7320508,1)
      -- (1.7320508,-1) -- (0,-2);
  \fi
  \draw[oivermillion, line width=1.8pt] (0,2) -- (-1.7320508,1)
    -- (-1.7320508,-1) -- (0,-2);
  \foreach \p in {(-0.8660254,1.5),(-1.7320508,1),(-1.7320508,0),
                  (-1.7320508,-1),(-0.8660254,-1.5)}
    \fill[oivermillion] \p circle (2.4pt);
  \ifnum#1=0
    \draw[oiblue, line width=1.8pt] (0,2) -- (1.7320508,1)
      -- (1.7320508,-1) -- (0,-2);
    \foreach \p in {(0.8660254,1.5),(1.7320508,1),(1.7320508,0),
                    (1.7320508,-1),(0.8660254,-1.5)}
      \fill[oiblue] \p circle (2.4pt);
    \fill[black] (0,2) circle (2.6pt) (0,-2) circle (2.6pt);
    \node at (0,-2.6) {(a) The region $\X$};
  \else
    \foreach \p in {(0.8660254,1.5),(1.7320508,1),(1.7320508,0),
                    (1.7320508,-1),(0.8660254,-1.5),(0,2),(0,-2)}
      \filldraw[fill=white, draw=black!60, line width=0.8pt] \p circle (2.4pt);
    \node at (0,-2.6) {(b) The complex $\cX^\circ$};
  \fi
\end{tikzpicture}}
\tikzsetnextfilename{htwo_a}%
\htwopanel{0}
\hspace*{0.08\textwidth}
\tikzsetnextfilename{htwo_b}%
\htwopanel{1}
\caption{Hypothesis~(H2) for a horizontal flow on a hexagonal region~$\X$
with a regular triangulation. (a)~The flow lines are shown in green. The
boundary points on the right are strong exit points of type~(a), the ones
on the left are strong entrance points of type~(b), and the top and bottom
vertices are external tangency points of type~(c). The exit cells are shown
in blue, the entrance cells in vermillion, and the two cells
in $\cX^- \cap \cX^+$ in black. Both families~$\cX^-$ and~$\cX^+$ are
closed. (b)~The Lefschetz complex $\cX^\circ = \cX \setminus \cX^-$ is
obtained by removing all exit cells, which are shown dashed and as open
circles.}
\label{fig:htwo}
\end{figure}
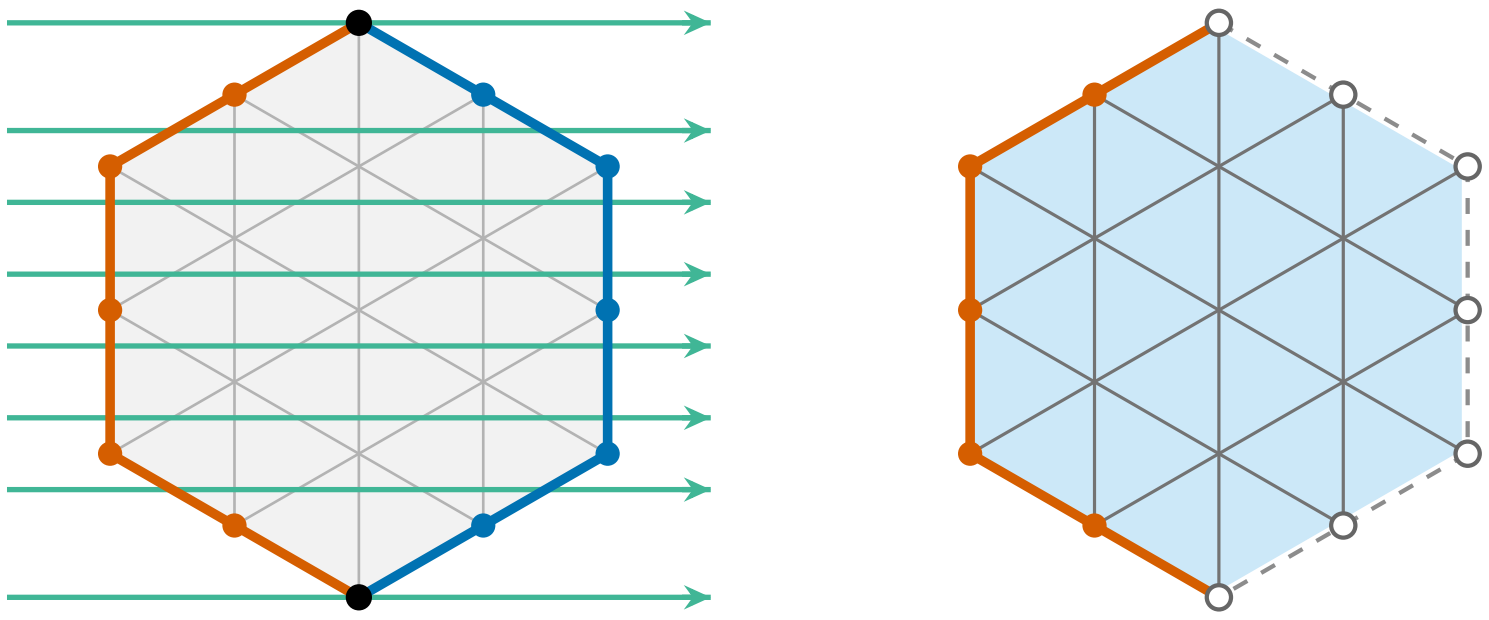

Hypothesis~(H2) implies that the strong exit set of~$\X$, in the sense
of Section~\ref{subsec:isoblock} below, is given by
$\X^- = |\cX^-|$, which is closed by Proposition~\ref{prop:ptocellmap}, and
that all other boundary points are strong entrance points. According
to~\cite[Proposition~3.6]{mrozek:etal:22a}, the region~$\X$ is therefore an
isolating block for~$\varphi$, see also Section~\ref{subsec:isoblock}. Note that~(H2) allows for external
tangencies of the flow with the boundary of~$\X$, while internal
tangencies are excluded. If the flow has a global compact attractor, then~(H2) holds with
$\cX^- = \emptyset$ for every compact region~$\X$ across whose boundary
the flow points strictly inward, such as an absorbing ball or a sublevel
set of a Lyapunov function.
A simple example with all three types of boundary points is shown in
Figure~\ref{fig:htwo}.

Since the flow leaves~$\X$ immediately through the exit cells, these cells
cannot carry any dynamical transitions within~$\X$. We therefore remove them
from the cellular decomposition and consider
\begin{displaymath}
   \cX^\circ \; = \; \cX \setminus \cX^-
   \qquad\mbox{ with support }\qquad
   |\cX^\circ| \; = \; \X \setminus \X^- \; .
\end{displaymath}
Since~$\cX^-$ is closed, the family~$\cX^\circ$ is open in~$\cX$, and in
particular locally closed. Thus, it is a Lefschetz complex by
Proposition~\ref{prop:lefschetzsub}. Moreover, a subset of~$\cX^\circ$ is
locally closed in~$\cX^\circ$ if and only if it is locally closed in~$\cX$,
since both properties are equivalent to convexity with respect to the face
relation in view of Proposition~\ref{prop:locallyclosed}(c), and since the
open set~$\cX^\circ$ is itself convex. All multivector fields constructed
below will be multivector fields on~$\cX^\circ$, and their combinatorial
dynamics is defined as in Section~\ref{subsec:cmvf} with respect to the
Lefschetz complex~$\cX^\circ$. Closures and mouths of subsets
of~$\cX^\circ$, however, will always be taken in~$\cX$, so that the mouth of
a subset of~$\cX^\circ$ may contain exit cells. Since~$\cX^\circ$ is open,
the closure of a set $\cA \subset \cX^\circ$ in~$\cX^\circ$ is given by
$\mathrm{cl}\,\cA \cap \cX^\circ$, and the two conventions differ only by
exit cells. In particular, for a locally closed set $\cA \subset \cX^\circ$,
Corollary~\ref{cor:relhom} shows that $H_*(\mathrm{cl}\,\cA, \mathrm{mo}\,\cA)
\cong H_*(\cA)$ regardless of the convention. Finally, note
that~\cite[Theorem~3.5]{mrozek:batko:09a} and~\eqref{eq:lefsing}
imply
$H_*(\cX^\circ) \cong H_*(\cX,\cX^-) \cong H_*(\X,\X^-)$, i.e., the Lefschetz
homology of~$\cX^\circ$ is the Conley index of the isolating block~$\X$.

\medskip\noindent
{\bf Future intercepts and the immediate future.}
The following notions were first introduced in~\cite{thorpe:26a}, and
they describe in a set-valued way where solutions of the flow~$\varphi$
can go in short forward time.

\begin{definition}[Future intercept and immediate future]
\label{def:fti}
Assume that both~(H1) and~(H2) are satisfied. Then we introduce the
following notions.
\begin{itemize}
\item[(a)] For $x \in \X \setminus \X^-$, the {\em future intercept\/}
           of~$x$ is the family of all cells whose open cells are
           visited by the solution through~$x$ at arbitrarily small
           positive times, i.e.,
           \begin{displaymath}
              \mathrm{fti}(x) \; = \; \left\{ \tau \in \cX \; \mid \;
                \varphi((0,\varepsilon),x) \;\cap \stackrel{\circ}{\tau}
                \; \neq \emptyset \;\mbox{ for all }\; \varepsilon > 0
                \right\} .
           \end{displaymath}
\item[(b)] For $x \in \X \setminus \X^-$, the {\em immediate future\/}
           of~$x$ is the family
           \begin{displaymath}
              \mathrm{ift}(x) \; = \; \mathrm{opn}\,\mathrm{fti}(x)
              \; = \; \bigcup_{\tau \in \mathrm{fti}(x)}
                \mathrm{Star}\,\tau \; .
           \end{displaymath}
\item[(c)] For a cell $\sigma \in \cX^\circ$, the {\em immediate future\/}
           of~$\sigma$ is defined as
           \begin{displaymath}
              \mathrm{Ift}(\sigma) \; = \;
              \bigcup_{x \in \stackrel{\circ}{\sigma}} \mathrm{ift}(x) \; .
           \end{displaymath}
\end{itemize}
\end{definition}

Note that~$\mathrm{Ift}(\sigma)$ is well-defined, since for $\sigma \in
\cX^\circ$ one has $\stackrel{\circ}{\sigma} \;\subset \X \setminus \X^-$
in view of Proposition~\ref{prop:opencellspartition}. Analogous notions
of past intercept and immediate past can be defined using backward
solutions, and they will be used in Section~\ref{subsec:strongisoblocks}.
The following lemma collects the basic properties of the above concepts.
In particular, it shows that the short-time forward orbit of every point
remains in an open neighborhood which is determined by its immediate future.

\begin{lemma}[Short-time behavior of solutions]
\label{lem:fti}
Assume that~(H1) and~(H2) are satisfied, and let $x \in \X \setminus \X^-$.
Then the future intercept~$\mathrm{fti}(x)$ is nonempty and
$\mathrm{fti}(x) \subset \mathrm{Star}\,\Sigma(x) \cap \cX^\circ$.
Furthermore, the immediate future~$\mathrm{ift}(x)$ is an open subfamily
of~$\cX$ which is contained in the intersection 
$\mathrm{Star}\,\Sigma(x) \cap \cX^\circ$,
its support~$|\mathrm{ift}(x)|$ is an open subset of~$\X$, and one has
\begin{equation} \label{eq:ift-flow}
   \varphi\!\left( (0, \varepsilon_x),\, x \right) \;\subset\;
   |\mathrm{fti}(x)| \;\subset\; |\mathrm{ift}(x)| 
   \quad\mbox{ for some }\quad
   \varepsilon_x > 0 \; .
\end{equation}
Moreover, the constant~$\varepsilon_x$ can be chosen such that
one also has $\varphi((0,\varepsilon_x),x) \subset \mathrm{int}\,\X$.
\end{lemma}

\begin{proof}
We first show that there exists an $\varepsilon_1 > 0$ with
$\varphi((0,\varepsilon_1),x) \subset \mathrm{int}\,\X$. This is clear
if~$x$ lies in the interior of~$\X$. Otherwise, we have 
$x \in \mathrm{bd}\,\X$, and $x \notin \X^-$ shows that~$x$ is a strong
entrance point, i.e., of type~(b) in~(H2). The claim then follows
from~(H2).

Since~$\cX$ is finite, we can now choose an $\varepsilon_x \in (0,\varepsilon_1]$ 
such that $\varphi((0,\varepsilon_x),x) \,\cap \stackrel{\circ}{\tau}\; = \emptyset$ 
for all cells~$\tau \in \cX \setminus \mathrm{fti}(x)$. For every 
$t \in (0,\varepsilon_x)$ we have $\varphi(t,x) \in \X$, and therefore
the cell~$\Sigma(\varphi(t,x))$ is defined, and its open cell 
contains~$\varphi(t,x)$. In view of the choice of~$\varepsilon_x$ this 
implies the inclusion $\Sigma(\varphi(t,x)) \in \mathrm{fti}(x)$.
This in turn yields both $\mathrm{fti}(x) \neq \emptyset$ and the first
inclusion in~\eqref{eq:ift-flow}, and $\varepsilon_x \le \varepsilon_1$
implies $\varphi((0,\varepsilon_x),x) \subset \mathrm{int}\,\X$. The 
second inclusion follows from $\tau \in \mathrm{Star}\,\tau$.

The set $U = |\mathrm{Star}\,\Sigma(x)|$ is open in~$\X$ by
Proposition~\ref{prop:staropen}, and it contains~$x$. By continuity,
there exists a $\delta > 0$ with $\varphi((0,\delta),x) \subset U$. If
$\tau \in \mathrm{fti}(x)$, then the open cell~$\stackrel{\circ}{\tau}$
intersects the orbit segment $\varphi((0,\delta),x) \subset U$, and
Proposition~\ref{prop:opencellspartition} gives
$\tau \in \mathrm{Star}\,\Sigma(x)$. Also, $\stackrel{\circ}{\tau}$
intersects~$\mathrm{int}\,\X$, while $|\cX^-| = \X^- \subset \mathrm{bd}\,\X$,
and therefore $\tau \notin \cX^-$. This proves $\mathrm{fti}(x) \subset
\mathrm{Star}\,\Sigma(x) \cap \cX^\circ$.

Finally, the family $\mathrm{ift}(x) = \mathrm{opn}\,\mathrm{fti}(x)$ is
open by definition. Since both $\mathrm{Star}\,\Sigma(x)$ and~$\cX^\circ$
are open and contain~$\mathrm{fti}(x)$, they also contain its open hull.
The openness of~$|\mathrm{ift}(x)|$ in~$\X$ is a consequence of
Proposition~\ref{prop:ptocellmap}.
\end{proof}

The immediate future of a cell has the following properties. In
particular, they show that non-transversality of the flow with respect
to a cell is directly reflected in the immediate future of the cell.

\begin{lemma}[Properties of the immediate future of a cell]
\label{lem:Ift}
Assume that~(H1) and~(H2) are satisfied, and let $\sigma \in \cX^\circ$.
Then the following hold.
\begin{itemize}
\item[(a)] The family~$\mathrm{Ift}(\sigma)$ is a nonempty open
           subfamily of~$\cX$ which satisfies $\mathrm{Ift}(\sigma)
           \subset \mathrm{Star}\,\sigma \cap \cX^\circ$. In particular,
           the set $\{\sigma\} \cup \mathrm{Ift}(\sigma)$ is connected.
\item[(b)] The family~$\mathrm{Ift}(\sigma)$ contains a toplex.
\item[(c)] If~$\sigma$ is a toplex, then $\mathrm{Ift}(\sigma) = \{\sigma\}$.
\item[(d)] We have $\sigma \in \mathrm{Ift}(\sigma)$ if and only if there
           exists a point $x \in \,\stackrel{\circ}{\sigma}$ with
           $\varphi((0,\varepsilon),x) \, \cap \stackrel{\circ}{\sigma} \;
           \neq \emptyset$ for all $\varepsilon > 0$. In particular,
           if the flow is {\em transverse to~$\sigma$\/} in the sense that
           every solution starting in~$\stackrel{\circ}{\sigma}$ leaves
           $\stackrel{\circ}{\sigma}$ immediately, then
           $\sigma \notin \mathrm{Ift}(\sigma)$.
\end{itemize}
\end{lemma}

\begin{proof}
Assertion~(a) follows immediately from Lemma~\ref{lem:fti}, since
$\Sigma(x) = \sigma$ for all $x \in \,\stackrel{\circ}{\sigma}$, and since
unions of open families are open. The connectedness follows from the
fact that every cell in $\mathrm{Ift}(\sigma) \subset \mathrm{Star}\,\sigma$
is comparable to~$\sigma$. For~(b), let $\rho \in \mathrm{Ift}(\sigma)$.
By homogeneity, $\rho$ is a face of a toplex~$\omega$, and
since~$\mathrm{Ift}(\sigma)$ is open, we have $\omega \in \mathrm{Ift}(\sigma)$.
If~$\sigma$ is a toplex, then $\mathrm{Star}\,\sigma = \{\sigma\}$, and~(c)
follows from~(a). Finally, let $x \in \,\stackrel{\circ}{\sigma}$. Then we have
$\sigma \in \mathrm{ift}(x)$ if and only if $\tau \le \sigma$ for some
$\tau \in \mathrm{fti}(x)$. Since $\mathrm{fti}(x) \subset \mathrm{Star}\,\sigma$
by Lemma~\ref{lem:fti}, every such~$\tau$ also satisfies $\sigma \le \tau$,
and therefore $\tau = \sigma$. Thus, $\sigma \in \mathrm{ift}(x)$ is equivalent
to $\sigma \in \mathrm{fti}(x)$, which proves~(d).
\end{proof}

\begin{figure}[tb]
\centering
\tikzsetnextfilename{ift}%
\tikzset{
  iftflow/.style={oigreen!75, line width=1.0pt},
  iftarrow/.style={oigreen!75, line width=1.0pt, -{Stealth[length=5pt,width=4.5pt]}},
  iftedge/.style={black!40, line width=0.6pt},
}
\begin{tikzpicture}[scale=1.3]
  \begin{scope}
    \coordinate (s0) at (0,-1); \coordinate (s1) at (0,1);
    \coordinate (l) at (-1.5,0); \coordinate (r) at (1.5,0);
    \fill[oiorange!35] (s0) -- (s1) -- (r) -- cycle;
    \draw[iftedge] (s0) -- (l) -- (s1) -- (r) -- cycle;
    \begin{scope}
      \clip (-1.75,-1.2) rectangle (1.75,1.2);
      \foreach \c in {-0.9,-0.45,0,0.45,0.9} {
        \draw[iftflow] (-1.75,{\c-0.525}) -- (1.75,{\c+0.525});
        \draw[iftarrow] (1.1,{\c+0.33}) -- (1.2,{\c+0.36});}
    \end{scope}
    \draw[black, line width=1.8pt] (s0) -- (s1);
    \fill[black] (s0) circle (1.8pt) (s1) circle (1.8pt);
    \node[left=1pt] at (0,0.62) {$\sigma$};
    \node at (-0.75,-0.05) {$\omega_1$}; \node at (0.75,-0.05) {$\omega_2$};
    \node at (0,-1.65) {(a) $\mathrm{Ift}(\sigma) = \{\omega_2\}$};
  \end{scope}
  \begin{scope}[xshift=4.2cm]
    \coordinate (s0) at (0,-1); \coordinate (s1) at (0,1);
    \coordinate (l) at (-1.5,0); \coordinate (r) at (1.5,0);
    \fill[oiorange!35] (s0) -- (l) -- (s1) -- (r) -- cycle;
    \draw[iftedge] (s0) -- (l) -- (s1) -- (r) -- cycle;
    \begin{scope}
      \clip (-1.75,-1.2) rectangle (1.75,1.2);
      \foreach \c in {-1.25,-0.6,0,0.6,1.25} {
        \draw[iftflow] plot[variable=\y, domain=-1.2:1.2, samples=40, smooth]
          ({\y*\y/2+\c}, {\y});
        \draw[iftarrow] ({0.405+\c},0.9) -- ({0.5+\c},1.0);}
    \end{scope}
    \draw[black, line width=1.8pt] (s0) -- (s1);
    \fill[black] (s0) circle (1.8pt) (s1) circle (1.8pt);
    \fill[oigreen!75] (0,0) circle (1.8pt);
    \node[left=1pt] at (0,0.62) {$\sigma$};
    \node at (-0.93,0) {$\omega_1$}; \node at (0.93,0) {$\omega_2$};
    \node at (0,-1.65) {(b) $\mathrm{Ift}(\sigma) = \{\omega_1,\omega_2\}$};
  \end{scope}
  \begin{scope}[xshift=8.4cm]
    \fill[oiorange!35] (0,0) -- (60:1.2) -- (0:1.2) -- (-60:1.2) -- cycle;
    \foreach \a in {0,60,...,300} \draw[iftedge] (0,0) -- (\a:1.2);
    \draw[iftedge] (0:1.2) \foreach \a in {60,120,...,360} { -- (\a:1.2) };
    \begin{scope}
      \clip (-1.6,-1.2) rectangle (1.6,1.2);
      \foreach \c in {-0.8,-0.4,0,0.4,0.8} {
        \draw[iftflow] (-1.6,\c) -- (1.6,\c);
        \draw[iftarrow] (1.35,\c) -- (1.5,\c);}
    \end{scope}
    \draw[oiorange, line width=1.8pt] (0,0) -- (0:1.2);
    \fill[black] (0,0) circle (2.2pt);
    \node[above left=0pt] at (0,0) {$v$};
    \node[above=0pt] at (0.75,0) {$\tau$};
    \node at (0,-1.65) {(c) $\mathrm{Ift}(v) = \mathrm{Star}\,\tau$};
  \end{scope}
\end{tikzpicture}
\caption{The immediate future of a cell for planar flows, whose flow lines
are shown in green. (a)~The flow crosses the edge~$\sigma$ transversally
from~$\omega_1$ into~$\omega_2$, and therefore
$\mathrm{Ift}(\sigma) = \{\omega_2\}$. (b)~The flow $\dot{x} = y$,
$\dot{y} = 1$ crosses~$\sigma$ into~$\omega_1$ below the green tangency
point, and into~$\omega_2$ above it, while the solution through the
tangency point immediately enters~$\omega_2$. Thus, one has
$\mathrm{Ift}(\sigma) = \{\omega_1, \omega_2\}$ and
$\sigma \notin \mathrm{Ift}(\sigma)$. (c)~For a horizontal flow, the
solution through the vertex~$v$ moves along the edge~$\tau$. This
implies $\mathrm{fti}(v) = \{\tau\}$, and $\mathrm{Ift}(v) =
\mathrm{ift}(v) = \mathrm{Star}\,\tau$ consists of~$\tau$ and the two
shaded toplexes.}
\label{fig:ift}
\end{figure}
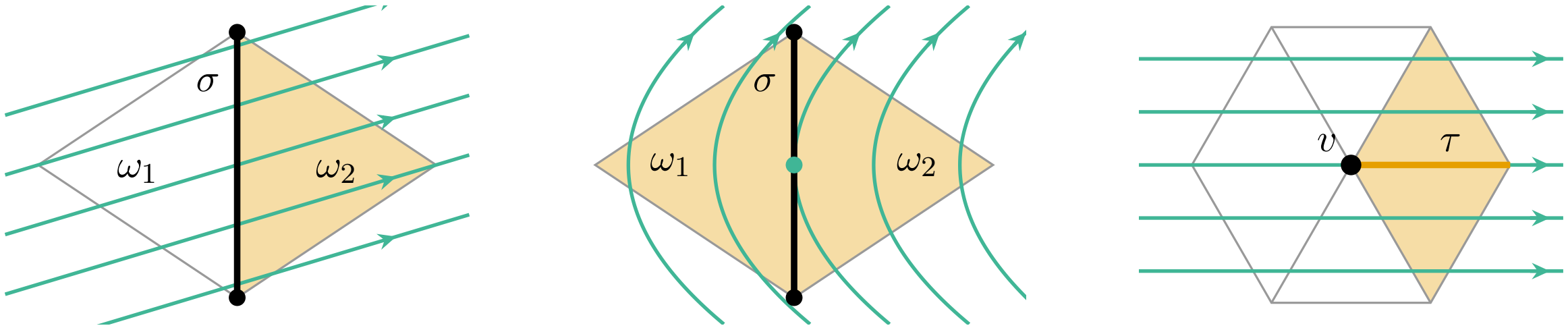

For example, if~$\sigma$ is a codimension-one face of exactly two
toplexes~$\omega_1$ and~$\omega_2$, and if the flow crosses~$\sigma$
from~$\omega_1$ into~$\omega_2$ in the sense that every solution starting
in~$\stackrel{\circ}{\sigma}$ immediately enters~$\stackrel{\circ}{\omega}_2$,
then we have $\mathrm{fti}(x) = \{\omega_2\}$ for all
$x \in \stackrel{\circ}{\sigma}$, and therefore
$\mathrm{Ift}(\sigma) = \mathrm{Star}\,\omega_2 = \{\omega_2\}$.
If, on the other hand, the flow is tangent to~$\stackrel{\circ}{\sigma}$ 
at some point, then the immediate future of~$\sigma$ can be as large as 
$\mathrm{Star}\,\sigma = \{\sigma, \omega_1, \omega_2\}$, but does not have
to be. These situations are illustrated in Figure~\ref{fig:ift}, which also
shows the immediate future of a vertex.

\medskip\noindent
{\bf Accumulating multivector fields.}
We now introduce the central property which links multivector fields to
the flow. It requires that every multivector contains the immediate future
of each of its cells. The following terminology was introduced 
in~\cite{thorpe:26a}.

\begin{definition}[Accumulating sets and multivector fields]
\label{def:accumulating}
Assume that~(H1) and~(H2) are satisfied. A subset $A \subset \cX^\circ$ is
called {\em accumulating\/}, if $\mathrm{Ift}(\sigma) \subset A$ holds for
every $\sigma \in A$. Furthermore, a multivector field~$\cV$ on~$\cX^\circ$ 
is called {\em accumulating\/}, if all of its multivectors are accumulating
sets, i.e., if we have
\begin{equation} \label{eq:mvf-ift}
   \mathrm{Ift}(\sigma) \; \subset \; [\sigma]_\cV
   \qquad\mbox{ for all }\qquad
   \sigma \in \cX^\circ \; .
\end{equation}
\end{definition}

In other words, every cell together with all cells that can be reached
from it in short forward time are contained in a single multivector.
Combining both~\eqref{eq:ift-flow} and~\eqref{eq:mvf-ift} one immediately
sees that for an accumulating multivector field~$\cV$, the short-time
forward orbit of every point $x \in \X \setminus \X^-$ remains in the
open set $|\mathrm{ift}(x)| \subset |[\Sigma(x)]_\cV|$. This observation
will be at the heart of the next subsection. We now show that
accumulating multivector fields always exist, and that there is a
finest one.

\begin{definition}[Flow-induced multivector field]
\label{def:flowmvf}
Assume that~(H1) and~(H2) are satisfied. For every cell $\sigma \in
\cX^\circ$ define the {\em dynamical transition\/}
$D_\sigma = \{\sigma\} \cup \mathrm{Ift}(\sigma) \subset \cX^\circ$,
as well as the collection $\cD_\varphi = \{ D_\sigma \, \mid \, \sigma 
\in \cX^\circ \}$. Then the {\em flow-induced multivector 
field\/}~$\cV_\varphi$ is the minimal multivector field~$\cV_{\cD_\varphi}$ 
on the Lefschetz complex~$\cX^\circ$ which is guaranteed by 
Theorem~\ref{thm:dyntrans}.
\end{definition}

Note that for every toplex $\sigma \in \cX^\circ$ the dynamical transition
$D_\sigma = \{\sigma\}$ is trivial in view of Lemma~\ref{lem:Ift}(c), and
thus it suffices to consider cells~$\sigma$ with
$\dim\sigma < d$ in the above definition.

\begin{theorem}[Accumulating multivector fields]
\label{thm:flowmvf}
Assume that~(H1) and~(H2) are satisfied. Then the following 
three statements hold.
\begin{itemize}
\item[(a)] The flow-induced multivector field~$\cV_\varphi$ is accumulating,
           and all of its multivectors are connected.
\item[(b)] A multivector field~$\cW$ on~$\cX^\circ$ is accumulating if and
           only if $\cV_\varphi \sqsubseteq \cW$. In other words,
           the multivector field~$\cV_\varphi$ is the finest accumulating 
           multivector field, and every coarsening of it is again accumulating.
\item[(c)] If~$\cV$ is an accumulating multivector field on~$\cX^\circ$,
           then every cell of a multivector $V \in \cV$ is a face of a
           toplex in~$V$. In particular, $\mathrm{cl}\, V$ is the union
           of the closures of the toplexes contained in~$V$, and the
           same holds for every $\cV$-compatible set.
\end{itemize}
\end{theorem}

\begin{proof}
A multivector field~$\cW$ on~$\cX^\circ$ is accumulating if and only if
$D_\sigma \subset [\sigma]_\cW$ for all $\sigma \in \cX^\circ$. Since
every set~$D_\sigma$ contains~$\sigma$, this is equivalent to~$\cW$
satisfying Theorem~\ref{thm:dyntrans}(a) for the
collection~$\cD_\varphi$. Thus, $\cV_\varphi$ is accumulating, and
Theorem~\ref{thm:dyntrans}(b) shows that every accumulating multivector
field~$\cW$ satisfies $\cV_\varphi \sqsubseteq \cW$. Conversely, if
$\cV_\varphi \sqsubseteq \cW$, then $D_\sigma \subset [\sigma]_{\cV_\varphi}
\subset [\sigma]_\cW$ for all~$\sigma$, i.e., $\cW$ is accumulating. Since
all sets~$D_\sigma$ are connected by Lemma~\ref{lem:Ift}(a),
Theorem~\ref{thm:dyntrans} further implies that all multivectors
of~$\cV_\varphi$ are connected. This proves~(a) and~(b). Finally,
let~$\cV$ be accumulating and $\sigma \in V \in \cV$. In view of
Lemma~\ref{lem:Ift}(a),(b), the family $\mathrm{Ift}(\sigma) \subset V$
contains a toplex~$\omega$ with $\sigma \le \omega$. This
establishes~(c).
\end{proof}

We close this subsection by relating our construction to the one
of~\cite{mrozek:etal:22a}, and by commenting on its practical
computation.

In~\cite{mrozek:etal:22a}, a semiflow~$\varphi$ on~$\X$ was related to a
combinatorial multivector field on~$\cX$ through a different notion of
immediate future. A toplex~$\sigma$ is the immediate future of a point
$x \in \X$ in this sense, if one has $\varphi((0,\varepsilon),x) \subset
\,\stackrel{\circ}{\sigma}$ for some $\varepsilon > 0$, and the immediate
past of a backward solution is defined analogously. The semiflow is then
called {\em admissible\/} if, roughly speaking, the immediate future of
every point and the immediate past of every backward solution exist, if
they differ for all points which are not contained in the interior of a
toplex, and if the strong exit and entry sets of every toplex are closed,
see~\cite[Definition~5.17]{mrozek:etal:22a}. For an admissible semiflow,
grouping every cell with its immediate future leads to a multivector field
whose multivectors are indexed by the toplexes,
see~\cite[Proposition~5.25]{mrozek:etal:22a}, and the closures of its
isolated invariant sets are isolating blocks of the flow with the same
Conley index~\cite[Theorem~5.28]{mrozek:etal:22a}. In addition, one has
the following result.

\begin{proposition}[The case of admissible flows]
\label{prop:admissiblecase}
Assume that~(H1) and~(H2) are satisfied with $\X^- = \emptyset$, and that
the restriction of~$\varphi$ to~$\X$ is an admissible semiflow with respect
to~$\cX$ in the sense of~\cite[Definition~5.17]{mrozek:etal:22a}. Then the
flow-induced multivector field~$\cV_\varphi$ coincides with the multivector
field associated with~$\varphi$ in~\cite[Proposition~5.25]{mrozek:etal:22a}.
\end{proposition}

\begin{proof}
To avoid confusion with our notation, we denote the immediate future
of~\cite[Definition~5.16]{mrozek:etal:22a} by~$\widehat{\mathrm{ift}}$.
For an admissible semiflow, every point $x \in \X$ has an immediate future
of the form $\widehat{\mathrm{ift}}(x) = \omega \in \cX^{\rm top}$, i.e., we have
$\varphi((0,\varepsilon),x) \subset \;\stackrel{\circ}{\omega}$ for some
$\varepsilon > 0$. This immediately yields $\mathrm{fti}(x) = \{\omega\}$
and $\mathrm{ift}(x) = \mathrm{Star}\,\omega = \{\omega\}$. Furthermore,
for every cell~$\tau$ the immediate future~$\widehat{\mathrm{ift}}(x)$ is
the same toplex~$\widehat{\mathrm{ift}}(\tau)$ for all $x \in \,
\stackrel{\circ}{\tau}$, see~\cite[Proposition~5.20 and Section~5.3]{mrozek:etal:22a}. 
Hence, we have $D_\tau = \{\tau, \widehat{\mathrm{ift}}(\tau)\}$ for all $\tau
\in \cX = \cX^\circ$. Now let $V_\omega = \{ \tau \in \cX \, \mid \,
\widehat{\mathrm{ift}}(\tau) = \omega \}$ for $\omega \in \cX^{\rm top}$.
According to~\cite[Proposition~5.25]{mrozek:etal:22a}, the collection
$\cV = \{ V_\omega \}$ is a multivector field, and it clearly satisfies
$D_\tau \subset V_{\widehat{\mathrm{ift}}(\tau)}$ for all~$\tau$. On the
other hand, if~$\cW$ is any multivector field with $D_\tau \subset
[\tau]_\cW$ for all~$\tau$, then every set $V_\omega = \bigcup_{\tau \in
V_\omega} D_\tau$ is a union of sets which all contain~$\omega$, and is
therefore contained in~$[\omega]_\cW$. This shows $\cV \sqsubseteq \cW$,
and the uniqueness statement in Theorem~\ref{thm:dyntrans} implies
$\cV = \cV_\varphi$.
\end{proof}

\begin{remark}[Computing dynamical transitions]
\label{rem:computetransitions}
{\em In practice, the immediate futures~$\mathrm{Ift}(\sigma)$ can only
be determined approximately. Note, however, that if one replaces every
dynamical transition~$D_\sigma$ by a set $D_\sigma' \subset \cX^\circ$ with
$D_\sigma \subset \mathrm{lch}\,D_\sigma'$, then Lemma~\ref{lem:lchull}(b),
Theorem~\ref{thm:dyntrans}, and Theorem~\ref{thm:flowmvf}(b) show that the
resulting minimal multivector field is still accumulating. This holds in
particular for supersets $D_\sigma' \supset D_\sigma$, see the discussion
after Theorem~\ref{thm:dyntrans}. Thus, all of the results of the following
subsections remain valid if the immediate futures are replaced by
{\em over-approximations\/}. In {\tt ConleyDynamics.jl\/}~\cite{wanner:25a},
approximations of this type are computed by the function
{\tt create\_planar\_mvf} for planar complexes, and by
{\tt create\_spatial\_mvf} for tetrahedral and cubical complexes in three
dimensions, see Section~\ref{sec:useful_example}. Since the current
implementation evaluates the vector field only at finitely many sample
points, it is not rigorous. A rigorous version can be obtained by verifying
the underlying sign conditions using interval arithmetic, and in view of
the above monotonicity, any such verified over-approximation leads to a
rigorous accumulating multivector field.}
\end{remark}

\subsection{Isolating blocks via cellular decompositions}
\label{subsec:isoblock}
In this subsection we show that for every accumulating multivector field~$\cV$
on~$\cX^\circ$, and in particular for the flow-induced multivector
field~$\cV_\varphi$ of Definition~\ref{def:flowmvf}, the cellular structure
of~$\cX$ can be used to construct isolating blocks for the flow directly
from the multivector field. More precisely, we show that {\em every\/}
locally closed and $\cV$-compatible subset of~$\cX^\circ$ gives rise to an
isolating block, whose exit set and Conley index can be determined
combinatorially.  Throughout this subsection, we assume that~(H1)
and~(H2) are satisfied, and topological notions such as interior,
closure, and boundary of subsets of~$\X$ refer to the topology of~$\R^d$.
Since~$\X$ is closed, the closure of a subset of~$\X$ is the same in~$\X$
and in~$\R^d$. In particular, the identity~\eqref{eq:supportclosure} remains
valid in this setting.

\medskip\noindent
{\bf Isolating blocks for flows.}
We begin by recalling the relevant classical notions,
see~\cite{mrozek:etal:22a}. For a compact set $N \subset \R^d$, the
{\em strong exit set\/} and the {\em strong entry set\/} are defined as
\begin{displaymath}
   N^- \;=\; \left\{ x \in \mathrm{bd}\,N \;\mid\;
   \varphi\!\left((0,t),x\right) \cap N = \emptyset
   \;\mbox{ for some }\; t > 0
   \right\}
\end{displaymath}
and
\begin{displaymath}
   N^+ \;=\; \left\{ x \in \mathrm{bd}\,N \;\mid\;
   \varphi\!\left((-t,0),x\right) \cap N = \emptyset
   \;\mbox{ for some }\; t > 0
   \right\} ,
\end{displaymath}
respectively. Moreover, the {\em weak exit set\/} of~$N$ is given by
\begin{displaymath}
   N^{w-} \;=\; \left\{ x \in \mathrm{bd}\,N \;\Big|\;
   \forall\, \varepsilon > 0 \;:\;
   \varphi((0,\varepsilon),x) \cap (\R^d \setminus N) \neq \emptyset \right\} ,
\end{displaymath}
and the weak entry set~$N^{w+}$ is defined analogously using backward
solutions. The set~$N$ is an {\em isolating block\/}, if
$\mathrm{bd}\,N = N^{w-} \cup N^{w+}$ and~$N^{w-}$ is closed, and it is a
{\em strong isolating block\/}, if $\mathrm{bd}\,N = N^- \cup N^+$ and
both~$N^-$ and~$N^+$ are closed, see~\cite[Definition~3.7]{mrozek:etal:22a}.
According to~\cite[Proposition~3.6]{mrozek:etal:22a}, if the strong exit
set~$N^-$ is closed and if $\mathrm{bd}\,N = N^- \cup N^+$, then~$N$ is an
isolating block with exit set $N^{w-} = N^-$. In particular, every strong
isolating block is an isolating block.

With any subset~$N \subset \R^d$ one can associate the {\em exit-time
function\/} $\tau_N : N \to [0,\infty]$ which is defined as $\tau_N(x) = 
\sup\{t \ge 0 \mid \varphi([0,t],x) \subset N\}$. According
to Ważewski's theorem~\cite[Proposition~3.4]{mrozek:etal:22a}, if~$N$ is
an isolating block, then~$\tau_N$ is continuous, one has $x \in N^{w-}$ if
and only if $\tau_N(x) = 0$, one has $\varphi(\tau_N(x),x) \in N^{w-}$
whenever $\tau_N(x) < \infty$, and~$\tau_N$ is bounded if and only if
$\mathrm{Inv}(N,\varphi) = \emptyset$.

\medskip\noindent
{\bf Isolating blocks via multivectors.}
The following lemma is the key to our results. It shows that for an
accumulating multivector field, the combinatorial structure of~$\cV$
determines the short-time behavior of the flow with respect to the
closures of arbitrary $\cV$-compatible sets. Solutions starting in a
cell of a $\cV$-compatible set immediately enter its interior, while
solutions starting anywhere else leave its closure instantaneously.

\begin{lemma}[Dichotomy of short-time behavior]
\label{lem:dichotomy}
Assume that~(H1) and~(H2) are satisfied, let~$\cV$ be an accumulating
multivector field on~$\cX^\circ$, let $\cU \subset \cX^\circ$ be
$\cV$-compatible, and define the set $N = |\mathrm{cl}\,\cU|$. Finally,
let $x \in \X$ be arbitrary. Then there exists an $\varepsilon > 0$
such that the following hold:
\begin{itemize}
\item[(a)] If $\Sigma(x) \in \cU$, then
           $\varphi((0,\varepsilon),x) \subset \mathrm{int}\,N$.
\item[(b)] If $\Sigma(x) \notin \cU$, then
           $\varphi((0,\varepsilon),x) \cap N = \emptyset$.
\end{itemize}
\end{lemma}

\begin{proof}
If $\Sigma(x) \in \cX^-$, then $\Sigma(x) \notin \cU$, and we have
$x \in \X^-$. In this case, (H2) guarantees an~$\varepsilon > 0$ with
$\varphi((0,\varepsilon),x) \cap \X = \emptyset$, which implies~(b)
in view of $N \subset \X$. 

For the remainder of the proof we may therefore
assume $\sigma := \Sigma(x) \in \cX^\circ$, i.e., $x \in \X \setminus \X^-$.
Let $\varepsilon = \varepsilon_x > 0$ be the constant from
Lemma~\ref{lem:fti}. Then we have
\begin{displaymath}
   \varphi((0,\varepsilon),x) \; \subset \;
   \mathrm{int}\,\X \,\cap\, |\mathrm{ift}(x)|
   \qquad\mbox{ and }\qquad
   \mathrm{ift}(x) \; \subset \; \mathrm{Ift}(\sigma) \; \subset \;
   [\sigma]_\cV \; ,
\end{displaymath}
where the second inclusion chain is a consequence of
Definition~\ref{def:fti} and~\eqref{eq:mvf-ift}.

Suppose first that $\sigma \in \cU$ is satisfied. Since~$\cU$ is
$\cV$-compatible, we have $[\sigma]_\cV \subset \cU$, and therefore 
$\mathrm{ift}(x) \subset \cU$. According to Lemma~\ref{lem:fti}, the 
set~$|\mathrm{ift}(x)|$ is open in~$\X$, i.e., there exists an open 
set $O \subset \R^d$ with $|\mathrm{ift}(x)| = O \cap \X$. Then 
$O \cap \mathrm{int}\,\X$ is an open subset of~$\R^d$ which contains 
the orbit segment~$\varphi((0,\varepsilon),x)$ and which satisfies 
$O \cap \mathrm{int}\,\X \subset |\mathrm{ift}(x)| \subset |\cU| 
\subset N$. This implies the inclusion $\varphi((0,\varepsilon),x) 
\subset \mathrm{int}\,N$, and proves~(a).

Suppose now that $\sigma \notin \cU$. Then the $\cV$-compatibility
of~$\cU$ implies $[\sigma]_\cV \cap \cU = \emptyset$, and therefore
$\mathrm{ift}(x) \cap \cU = \emptyset$. We claim that even
$\mathrm{ift}(x) \cap \mathrm{cl}\,\cU = \emptyset$. Indeed, if
$\rho \in \mathrm{ift}(x) \cap \mathrm{cl}\,\cU$, then there exists
a cell $\upsilon \in \cU$ with $\rho \le \upsilon$, and
since~$\mathrm{ift}(x)$ is open, we obtain $\upsilon \in \mathrm{ift}(x) \cap
\cU$, which is impossible. Proposition~\ref{prop:support-repbl} 
now yields $|\mathrm{ift}(x)| \cap N = \emptyset$, and~(b)
follows from~\eqref{eq:ift-flow}.
\end{proof}

We can now state and prove the main result of this subsection.

\begin{theorem}[Isolating blocks via multivectors]
\label{thm:isoblock}
Assume that~(H1) and~(H2) are satisfied, and let~$\cV$ be an accumulating
multivector field on~$\cX^\circ$, such as for example the flow-induced 
multivector field~$\cV_\varphi$. Let $\cU \subset \cX^\circ$ be 
$\cV$-compatible and locally closed, and define the compact set 
$N = |\mathrm{cl}\,\cU| = \mathrm{cl}\,|\cU|$. Then the following 
statements hold.
\begin{itemize}
\item[(a)] The exit set of~$N$ is given by $N^- = |\mathrm{mo}\,\cU|$.
\item[(b)] The set~$N$ is an isolating block for~$\varphi$, i.e., the exit
           set~$N^-$ is closed and $\mathrm{bd}\,N = N^- \cup N^+$.
\item[(c)] The homological Conley index of the isolated invariant set
           $\mathrm{Inv}(N,\varphi)$ is given by
           \begin{displaymath}
              H_*(N,N^-) \; \cong \;
              H_*(\mathrm{cl}\,\cU, \mathrm{mo}\,\cU) \; \cong \;
              H_*(\cU) \; .
           \end{displaymath}
           Specifically, it coincides with the combinatorial Conley
           index $CH_*(\cU) = H_*(\mathrm{cl}\,\cU, \mathrm{mo}\,\cU)$
           of the isolated invariant set~$\mathrm{Inv}_\cV(\cU)$
           of the multivector field~$\cV$.
\end{itemize}
\end{theorem}

\begin{proof}
Throughout the proof, note that $N = |\mathrm{cl}\,\cU| = \mathrm{cl}\,|\cU|$
is compact by Proposition~\ref{prop:anr} and~\eqref{eq:supportclosure},
and that $\Sigma(x) \in \mathrm{cl}\,\cU$
for every $x \in N$ by Proposition~\ref{prop:ptocellmap}. Moreover, since~$\cU$
is locally closed, its mouth $\mathrm{mo}\,\cU = \mathrm{cl}\,\cU \setminus \cU$
is a closed subfamily of~$\cX$.

{\em (a)\/}
Let $x \in |\mathrm{mo}\,\cU|$. Then $x \in N$ and $\Sigma(x) \notin \cU$,
and Lemma~\ref{lem:dichotomy}(b) furnishes an $\varepsilon > 0$ such that
$\varphi((0,\varepsilon),x) \cap N = \emptyset$ holds. Since 
$\varphi(t,x) \to x$ as $t \to 0^+$, this implies $x \in \mathrm{bd}\,N$, 
and therefore $x \in N^-$. Conversely, let $x \in N^-$. Then $x \in N$, and 
hence $\Sigma(x) \in \mathrm{cl}\,\cU$. If in fact we had $\Sigma(x) \in \cU$, 
then Lemma~\ref{lem:dichotomy}(a) would imply $\varphi((0,\varepsilon),x) 
\subset \mathrm{int}\,N$ for some $\varepsilon > 0$, contradicting
$x \in N^-$. Thus, we have $\Sigma(x) \in \mathrm{mo}\,\cU$, which in
turn yields $x \in |\mathrm{mo}\,\cU|$.

{\em (b)\/}
Since $\mathrm{mo}\,\cU$ is closed, its support $N^- = |\mathrm{mo}\,\cU|$
is closed by Proposition~\ref{prop:ptocellmap}. The inclusion $N^- \cup N^+
\subset \mathrm{bd}\,N$ holds by definition, so it remains to show that every
$x \in \mathrm{bd}\,N \setminus N^-$ belongs to~$N^+$. Let~$x$ be such a
point, and suppose to the contrary that $x \notin N^+$, i.e., that
\begin{equation} \label{eq:isoblock-notentry}
   \varphi((-t,0),x) \cap N \neq \emptyset
   \qquad\mbox{ for all }\qquad
   t > 0 \; .
\end{equation}
Since $x \in N \setminus N^-$, part~(a) implies the inclusion
$\sigma := \Sigma(x) \in \cU$. 

We first observe that $x \in \mathrm{int}\,\X$. Indeed, otherwise
one has $x \in \mathrm{bd}\,\X$. Since $\sigma \in \cU \subset \cX^\circ$
is not an exit cell, we have $x \notin \X^-$, i.e., the point~$x$ is a
strong entrance point, and~(H2) furnishes an $\varepsilon_0 > 0$
with $\varphi((-\varepsilon_0,0),x) \cap \X = \emptyset$. In view of
$N \subset \X$ this contradicts~\eqref{eq:isoblock-notentry}.

The set $|\mathrm{Star}\,\sigma|$ is open in~$\X$ in view of
Proposition~\ref{prop:staropen} and contains~$x$. Since
$x \in \mathrm{int}\,\X$, we can now choose an $r > 0$ such
that $B_r(x) \subset \mathrm{int}\,\X$ and
$B_r(x) \subset |\mathrm{Star}\,\sigma|$, where~$B_r(x)$ denotes 
the open ball of radius~$r$ centered at~$x$. Due to the continuity
of the flow, there exist an~$\varepsilon > 0$ and an open 
neighborhood~$W \subset \mathrm{int}\,\X$ of~$x$ such that
\begin{equation} \label{eq:isoblock-flowstar}
   \varphi\!\left( [-\varepsilon, 0],\, W \right) \subset B_r(x) \; .
\end{equation}
In particular, every point~$z$ of the form $z = \varphi(t,y)$
with $t \in [-\varepsilon,0]$ and $y \in W$ lies in~$\X$ and satisfies
the inclusion $\Sigma(z) \in \mathrm{Star}\,\sigma$, i.e., one has
$\sigma \le \Sigma(z)$. Note that this applies in particular to $t = 0$,
so that $W \subset \X$.
We now distinguish two cases.

\medskip\noindent
{\em Case~1:\/}
Suppose that there exists a $\delta \in (0,\varepsilon)$ such that
$\varphi(-\delta,x) \in \mathrm{int}\,N$ holds. Then the continuity 
of $\varphi(-\delta,\cdot)$ yields an open neighborhood $W' \subset W$
of~$x$ with $\varphi(-\delta,W') \subset \mathrm{int}\,N$. Since
$x \in \mathrm{bd}\,N$, we can choose a point $y \in W' \setminus N$.
Define
\begin{displaymath}
   \eta \; = \; \max\left\{ t \in [-\delta, 0] \; \mid \;
     \varphi(t,y) \in N \right\} ,
\end{displaymath}
which exists since the set~$N$ is compact and $\varphi(-\delta,y) \in N$,
and which satisfies $\eta < 0$ in view of $y \notin N$. Then the point
$z = \varphi(\eta,y)$ belongs to~$N$, while $\varphi((0,-\eta),z) =
\varphi((\eta,0),y)$ does not intersect~$N$. In particular, $z$ is
a limit of points outside of~$N$, i.e., $z \in \mathrm{bd}\,N$. This 
further gives $z \in N^-$, and part~(a) implies $\Sigma(z) \in \mathrm{mo}\,\cU$. 
On the other hand, \eqref{eq:isoblock-flowstar} yields $\sigma \le \Sigma(z)$, 
and since $\mathrm{mo}\,\cU$ is closed, we obtain $\sigma \in \mathrm{mo}\,\cU$.
This contradicts $\sigma \in \cU$.

\medskip\noindent
{\em Case~2:\/}
Suppose that $\varphi((-\varepsilon,0),x) \cap \mathrm{int}\,N =
\emptyset$. According to~\eqref{eq:isoblock-notentry} there exists a
$t \in (-\varepsilon,0)$ such that $z = \varphi(t,x) \in N$. Then
$\omega := \Sigma(z) \in \mathrm{cl}\,\cU$, and~\eqref{eq:isoblock-flowstar}
gives $\sigma \le \omega$. If $\omega \in \mathrm{mo}\,\cU$, then the
closedness of the mouth again implies $\sigma \in \mathrm{mo}\,\cU$, which
is impossible. Thus we have to have $\omega \in \cU$, and
Lemma~\ref{lem:dichotomy}(a) furnishes an $\varepsilon_z > 0$ with
$\varphi((0,\varepsilon_z),z) \subset \mathrm{int}\,N$. Choosing any
offset $s \in (0, \min\{\varepsilon_z, -t\})$, we then obtain
$\varphi(t+s,x) \in \mathrm{int}\,N$ with $t + s \in (-\varepsilon,0)$,
which contradicts the assumption of Case~2.

\medskip
Since both cases lead to a contradiction, the inclusion $x \in N^+$
is in fact satisfied, which establishes $\mathrm{bd}\,N = N^- \cup N^+$.
Together with~\cite[Proposition~3.6]{mrozek:etal:22a} this verifies~$N$
as an isolating block.

{\em (c)\/}
Due to~\cite[Propositions~3.5 and~3.6(a)]{mrozek:etal:22a} and~(b),
the Conley index of $\mathrm{Inv}(N,\varphi)$ is given by
$H_*(N,N^{w-}) = H_*(N,N^-)$. Since $\mathrm{mo}\,\cU \subset 
\mathrm{cl}\,\cU$ are closed subfamilies of~$\cX$ with 
supports~$N^-$ and~$N$, respectively, the isomorphism~\eqref{eq:lefsing}
between singular and Lefschetz homology gives $H_*(N,N^-) \cong H_*(\mathrm{cl}\,\cU, \mathrm{mo}\,\cU)$, and
Corollary~\ref{cor:relhom} further gives $H_*(\mathrm{cl}\,\cU,
\mathrm{mo}\,\cU) \cong H_*(\cU)$. Finally, since~$\cU$ is locally closed
and $\cV$-compatible, it is an isolating block for the multivector
field~$\cV$ by Proposition~\ref{prop:isochar}, and its Conley index
$CH_*(\cU) = H_*(\mathrm{cl}\,\cU, \mathrm{mo}\,\cU)$ coincides with
the Conley index of~$\mathrm{Inv}_\cV(\cU)$, as discussed after
Definition~\ref{def:conleyindex}.
\end{proof}

Theorem~\ref{thm:isoblock} immediately implies that all of the isolated
invariant sets which appear in the global description of the dynamics
of~$\cV$ give rise to isolating blocks for the flow. In particular, the
Morse decompositions of the multivector field can be interpreted
directly in terms of the flow~$\varphi$.

\begin{corollary}[Isolating blocks from combinatorial dynamics]
\label{cor:isoblock}
Assume that~(H1) and~(H2) are satisfied, and let~$\cV$ be an accumulating
multivector field on~$\cX^\circ$. Then the following hold.
\begin{itemize}
\item[(a)] If $\cS \subset \cX^\circ$ is an isolated invariant set of~$\cV$,
           then $N_\cS = |\mathrm{cl}\,\cS|$ is an isolating block
           for~$\varphi$ with exit set $|\mathrm{mo}\,\cS|$, whose Conley
           index is~$CH_*(\cS)$. In particular, if $CH_*(\cS) \neq 0$, then
           one automatically has $\mathrm{Inv}(N_\cS,\varphi) \neq \emptyset$.
\item[(b)] If $\cB = \{ B_p \, \mid \, p \in \P \}$ is a block decomposition
           or a Morse decomposition of an isolated invariant set of~$\cV$,
           then for every $p \in \P$ the set $|\mathrm{cl}\,B_p|$ is an
           isolating block for~$\varphi$ with Conley index~$CH_*(B_p)$.
           The same holds for every Morse interval~$M_I$ of a Morse
           decomposition.
\item[(c)] If $\cS \subset \cX^\circ$ is an attractor of~$\cV$, then
           $|\mathrm{mo}\,\cS| \subset \X^-$, i.e., solutions can leave
           the isolating block~$N_\cS$ only through the exit set of the
           region~$\X$. In particular, if $\X^- = \emptyset$, then~$N_\cS$
           is positively invariant under~$\varphi$.
\end{itemize}
\end{corollary}

\begin{proof}
Isolated invariant sets, blocks in a block decomposition, Morse sets, and
Morse intervals are all locally closed and $\cV$-compatible, see
Proposition~\ref{prop:isochar} and Definitions~\ref{def:blockdecomp}
and~\ref{def:morseinterval}. Hence, both~(a) and~(b) follow from
Theorem~\ref{thm:isoblock}, together with the fact that an isolated
invariant set with nontrivial Conley index is nonempty~\cite{conley:78a}.
For~(c), let~$\cS$ be an attractor, i.e., an invariant set with
$\Pi_\cV(\cS) = \cS$, see Definition~\ref{def:ar}. Since~$\Pi_\cV(x)$
contains both the closure of~$x$ in~$\cX^\circ$ and the multivector~$[x]_\cV$,
the set~$\cS$ is closed in~$\cX^\circ$ and $\cV$-compatible. In particular,
it is locally closed, and therefore an isolated invariant set by
Proposition~\ref{prop:isochar}, so that~(a) applies to~$\cS$. Moreover, the
closedness of~$\cS$ in~$\cX^\circ$ means $\mathrm{cl}\,\cS \cap \cX^\circ =
\cS$. This implies $\mathrm{mo}\,\cS \subset \cX^-$, and therefore
$|\mathrm{mo}\,\cS| \subset |\cX^-| = \X^-$. If $\X^- = \emptyset$, then the
exit set of~$N_\cS$ is empty, and~\cite[Proposition~3.6(a)]{mrozek:etal:22a}
shows that also the classical exit set of~$N_\cS$ is empty. Now
Ważewski's theorem~\cite[Proposition~3.4(c)]{mrozek:etal:22a} implies that
the exit-time function of~$N_\cS$ is identically infinite, i.e., $N_\cS$ is
positively invariant.
\end{proof}

\begin{figure}[tb]
\centering
\tikzsetnextfilename{isoblock}%
\newcommand{\isolattice}{%
  \begin{scope}
    \clip (-0.55,-1.25) rectangle (3.15,0.8);
    \foreach \k in {-1,...,4}
      \draw[black!30, line width=0.5pt] ({0.8660254*\k},-1.4) -- ({0.8660254*\k},1.4);
    \foreach \m in {-3,...,4} {
      \draw[black!30, line width=0.5pt] (-1,{\m-0.5773503}) -- (3.5,{\m+2.0207259});
      \draw[black!30, line width=0.5pt] (-1,{\m+0.5773503}) -- (3.5,{\m-2.0207259});}
  \end{scope}}
\newcommand{\isoflow}[1]{%
  \foreach \y in {#1} {
    \draw[oigreen!75, line width=1.0pt] (-0.55,\y) -- (3.15,\y);
    \draw[oigreen!75, line width=1.0pt, -{Stealth[length=5pt,width=4.5pt]}]
      (2.95,\y) -- (3.15,\y);}}
\newcommand{\isopoints}{%
  \coordinate (v0) at (0,0);          \coordinate (t) at (0.8660254,0.5);
  \coordinate (b) at (0.8660254,-0.5); \coordinate (r) at (1.7320508,0);
  \coordinate (t3) at (2.5980762,0.5); \coordinate (b3) at (2.5980762,-0.5);
  \coordinate (c) at (1.7320508,-1);}
\begin{tikzpicture}[scale=1.85]
  \begin{scope}
    \isopoints
    \fill[oisky!35] (v0) -- (t) -- (r) -- (b3) -- (c) -- (b) -- cycle;
    \isolattice
    \isoflow{-0.9,-0.6,-0.3,0,0.3,0.6}
    \draw[oivermillion, line width=1.8pt] (t) -- (v0) -- (b) -- (c);
    \draw[oiblue, line width=1.8pt] (t) -- (r) -- (b3) -- (c);
    \fill[oivermillion] (v0) circle (2.2pt) (b) circle (2.2pt);
    \fill[oiblue] (r) circle (2.2pt) (b3) circle (2.2pt);
    \fill[black] (t) circle (2.4pt) (c) circle (2.4pt);
    \node at (1.3,-1.55) {(a) $\cU$ locally closed};
  \end{scope}
  \begin{scope}[xshift=4.4cm]
    \isopoints
    \fill[oisky!35] (t) -- (r) -- (t3) -- (b3) -- (c) -- (b) -- cycle;
    \isolattice
    \isoflow{-0.9,-0.6,-0.3,0.3,0.6}
    \draw[oivermillion, line width=1.8pt] (t) -- (b) -- (c) (t3) -- (r);
    \draw[oiblue, line width=1.8pt] (t) -- (r) (t3) -- (b3) -- (c);
    \draw[oiorange, line width=1.6pt] (-0.55,0) -- (3.15,0);
    \foreach \x in {0.35,1.2,2.3}
      \draw[oiorange, line width=1.6pt, -{Stealth[length=6pt,width=5.5pt]}]
        (\x,0) -- ({\x+0.12},0);
    \fill[oivermillion] (b) circle (2.2pt);
    \fill[oiblue] (b3) circle (2.2pt);
    \fill[black] (t) circle (2.4pt) (t3) circle (2.4pt) (c) circle (2.4pt);
    \filldraw[fill=white, draw=black, line width=0.9pt] (r) circle (2.4pt);
    \node[below=3pt] at (r) {$r$};
    \node at (1.3,-1.55) {(b) $\cU$ not locally closed};
  \end{scope}
\end{tikzpicture}
\caption{Local closedness in Theorem~\ref{thm:isoblock} for a horizontal
flow on a regular triangulation. The flow-induced multivector field
consists of the multivectors formed by every triangle whose vertical edge
lies on its right, together with its left vertex and its two other edges,
and by every triangle whose vertical edge lies on its left, together with
this edge. In both panels, $\cU$ is the union of four of these multivectors,
and $N = |\mathrm{cl}\,\cU|$ is shaded. The exit set $|\mathrm{mo}\,\cU|$ is
shown in blue, the entry set in vermillion, and the black vertices belong to
both. (a)~For a locally closed set~$\cU$, the exit set is closed, and~$N$ is
an isolating block. (b)~Note that~$\cU$ is not locally closed, since its
mouth is not closed. This is due to the fact that the vertex $r \in \cU$,
which is neither an exit nor an entry point, lies in the closure of an exit
edge. The orange solution through~$r$ touches~$\mathrm{bd}\,N$ from the
inside, i.e., it has an internal tangency at~$r$.}
\label{fig:isoblock}
\end{figure}
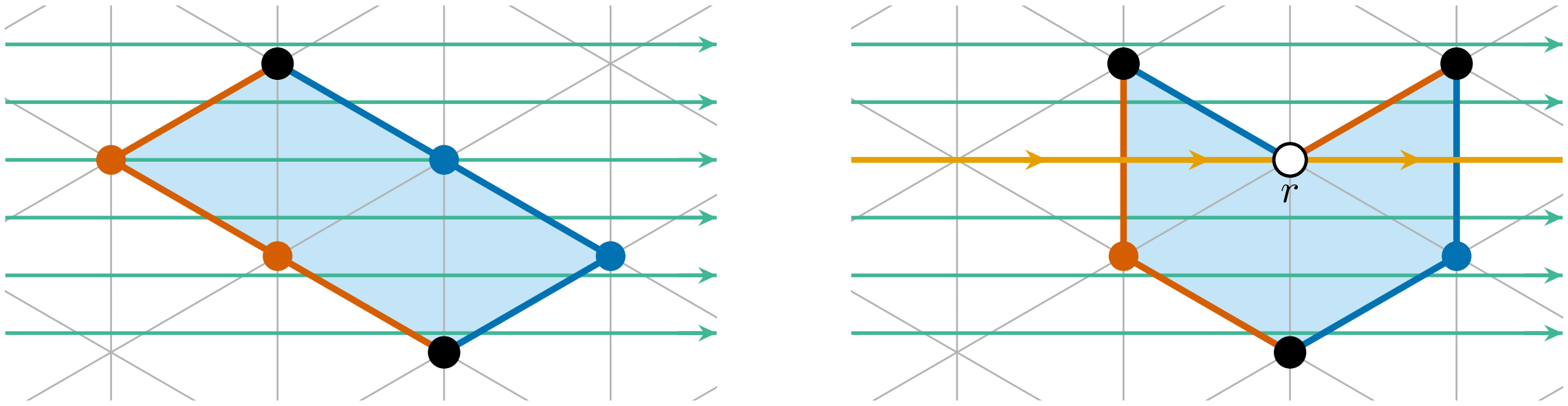

We close this subsection with a few comments on Theorem~\ref{thm:isoblock}.
In view of Proposition~\ref{prop:admissiblecase}, it contains the
corresponding result~\cite[Theorem~5.28]{mrozek:etal:22a} for admissible
flows as a special case. Moreover, the local closedness of~$\cU$ is
essential. If~$\cU$ is $\cV$-compatible, but not locally closed, then its
mouth is not closed, and the proof of part~(b) breaks down. Dynamically,
this can correspond to a solution which touches the boundary of~$N$ from the
inside, i.e., to an internal tangency. Such internal tangencies, which are
also referred to as {\em re-entry\/} in~\cite{boczko:etal:07a}, are the main
obstruction for unions of flow-transverse cells to form isolating blocks.
This is illustrated in Figure~\ref{fig:isoblock}. The two sets~$\cU$
shown there differ in only one multivector, but only the first one is
locally closed, and the second one leads to an internal tangency.
Theorem~\ref{thm:isoblock} shows that for accumulating multivector fields,
local closedness is the only condition which needs to be checked, and
that this condition is purely combinatorial. A result of this type for
accumulating sets was first established in~\cite{thorpe:26a}.

\subsection{Duality and strong isolating blocks}
\label{subsec:strongisoblocks}
\begin{figure}[tb]
\centering
\includegraphics[width=0.33\textwidth]{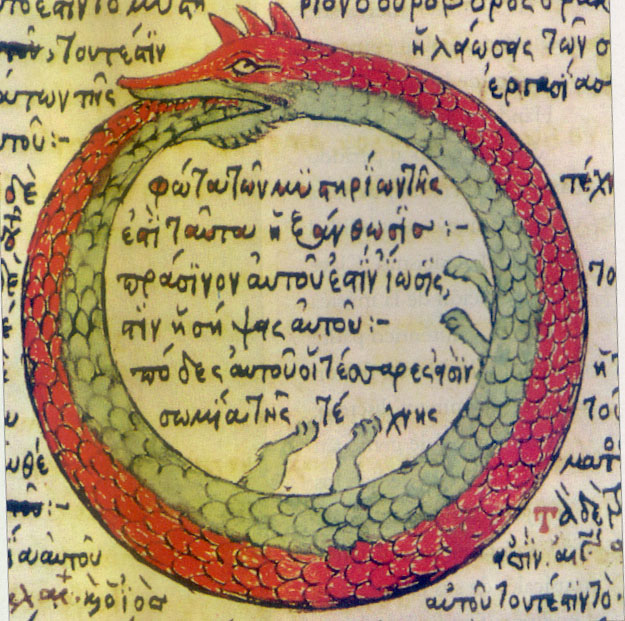}
\hspace*{0.15\textwidth}
\tikzsetnextfilename{ouroboros}%
\resizebox{0.33\textwidth}{!}{%
\begin{tikzpicture}[scale=0.95,
    declare function={rin(\t)  = 1.85 + 0.12*cos(\t+40) + 0.08*sin(2*\t);
                       wid(\t) = 0.72*min(1,(\t+262)/95);
                       rout(\t)= rin(\t) + wid(\t);}]
  \fill[oiorange!22]
    plot[variable=\t, domain=98:-262, samples=200, smooth] ({\t}:{rin(\t)})
    -- plot[variable=\t, domain=-262:123, samples=200, smooth] ({\t}:{rout(\t)})
    -- cycle;
  \foreach \a in {45,135,225,315}
    \draw[oigreen!75, line width=1.0pt, -{Stealth[length=5pt,width=4.5pt]}]
      (\a:3.35) -- (\a:0.3);
  \draw[oivermillion, line width=1.8pt]
    plot[variable=\t, domain=-262:123, samples=200, smooth] ({\t}:{rout(\t)});
  \draw[oiblue, line width=1.8pt]
    plot[variable=\t, domain=98:-262, samples=200, smooth] ({\t}:{rin(\t)});
  \draw[oiblue, line width=1.8pt] (123:{rout(123)}) -- (98:{rin(98)});
  \fill[oiblue] (98:{rin(98)}) circle (3.2pt);
  \fill[black]  (123:{rout(123)}) circle (3.2pt);
\end{tikzpicture}
}
\caption{The Ouroboros example. The left panel shows a medieval
depiction of the Ouroboros, which is a snake eating its own tail, 
taken from a Byzantine Greek alchemical manuscript~\cite{ouroboros:1478a}. 
The right panel shows the set~$N$ of Remark~\ref{rem:ouroboros}, which
resembles it. The lightly shaded set~$N$ wraps around the origin and touches 
itself at the blue vertex. The flow is directed radially inward, as 
indicated by the green arrows. The closed exit set~$N^-$ is shown in
blue, while the entry set~$N^+$ is shown in vermillion. The two sets intersect 
only at the black vertex. The entry set is not closed, since the blue 
vertex is not part of~$N^+$.}
\label{fig:ouroboros}
\end{figure}
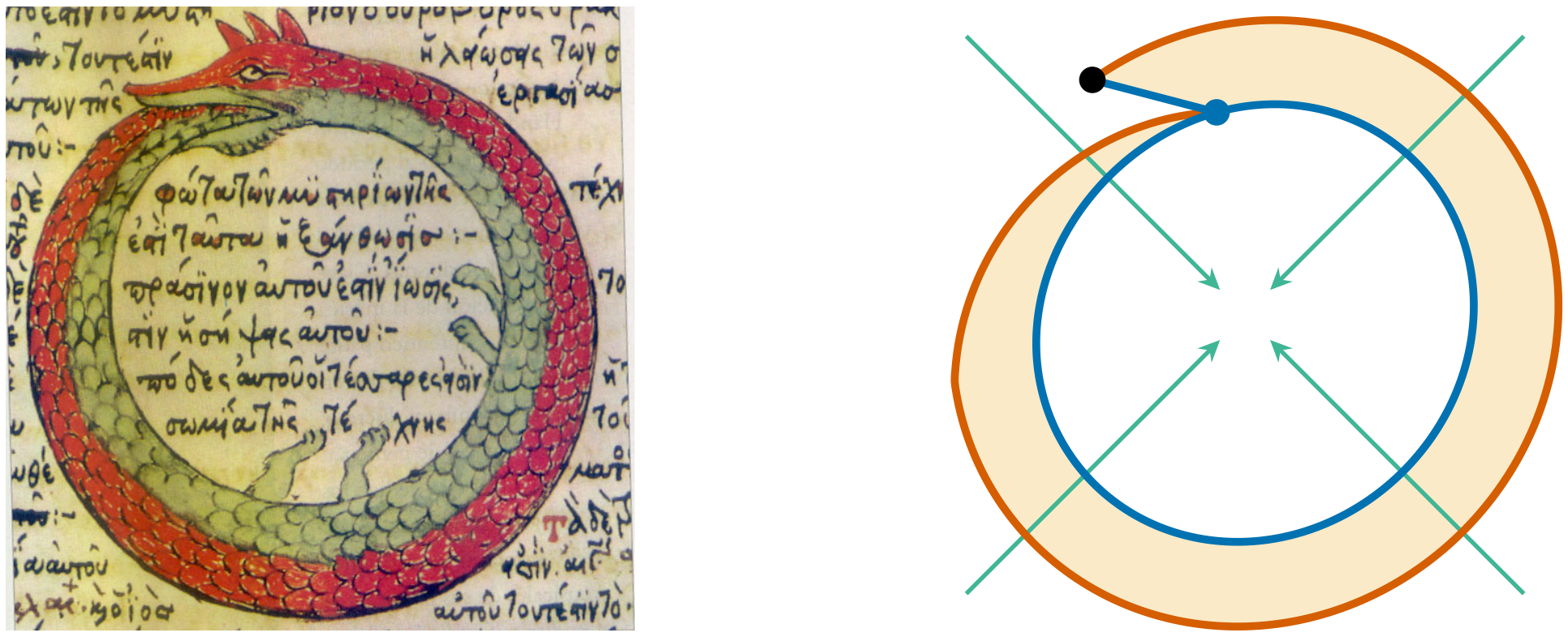

In view of Theorem~\ref{thm:isoblock}, every locally closed and
$\cV$-compatible set gives rise to an isolating block~$N$ whose exit
set~$N^-$ is closed. For the construction of periodic orbits in
Section~\ref{sec:periodic}, however, we need {\em strong isolating
blocks\/} as defined in Section~\ref{subsec:isoblock}, for which in
addition the entry set~$N^+$ has to be closed. The following example
from~\cite{thorpe:26a} shows that the closedness of the entry set in
general does not follow from the results of the last subsection.
\begin{remark}[The Ouroboros example]
\label{rem:ouroboros}
{\em Consider a planar flow which is directed radially inward toward the
origin, and the set~$N$ shown in Figure~\ref{fig:ouroboros}. This set
is a curved strip which winds around the origin once, and whose head
touches its tail at a single point, the blue vertex. The inner boundary
of the strip, together with the segment which forms the end of the head,
constitutes the exit set~$N^-$, which is closed. The outer boundary of the
strip forms the entry set~$N^+$. Every point of~$\mathrm{bd}\,N$ is an
exit or an entry point, and therefore~$N$ is an isolating block. However,
the outer boundary of the tail of the snake ends at the blue vertex, and
this vertex is not an entry point, since its backward orbit immediately
enters the head of the strip. Thus~$N^+$ is not closed, and~$N$ is not a
strong isolating block. As was shown in~\cite{thorpe:26a}, this situation 
can be realized for a suitable vector field on a triangulation in such 
a way that~$N = |\mathrm{cl}\, V|$ for a single multivector~$V$ of an 
accumulating multivector field. Since the self-intersection at the blue 
vertex is due to the global shape of~$V$, it cannot be detected by the 
local conditions~\eqref{eq:mvf-ift} alone.}
\end{remark}

The remedy is to impose the analogue of~\eqref{eq:mvf-ift} for the
reversed flow, and to couple the resulting two multivector fields via their
toplexes. For this, we need one additional assumption on the boundary
of the region~$\X$, namely that the family~$\cX^+$ of all entrance cells
is closed. Under this assumption, the set~$\X$ is a strong isolating block
for~$\varphi$ with exit set $\X^- = |\cX^-|$ and entry set
$\X^+ = |\cX^+|$, and these two sets intersect precisely in the external
tangency points of type~(c) in~(H2). The additional assumption is again
trivially satisfied if the flow has a global compact attractor and~$\X$
is chosen as described after~(H2), since in this case we have
$\cX^- = \emptyset$, and~$\cX^+ = \cX_\partial$ is closed
in view of Proposition~\ref{prop:ptocellmap}.

Now let $\varphi^*(t,x) = \varphi(-t,x)$ denote the {\em reversed flow\/}.
Since a point of~$\mathrm{bd}\,\X$ is of type~(a) for~$\varphi$ if and only
if it is of type~(b) for~$\varphi^*$, while the points of type~(c) are the
same for both flows, hypotheses~(H1) and~(H2) also hold for~$\varphi^*$
whenever the family~$\cX^+$ is closed, with the roles of~$\X^-$ and~$\X^+$,
as well as of exit and entrance cells, interchanged. Consequently, all definitions and results of Sections~\ref{subsec:admissibility}
and~\ref{subsec:isoblock} apply to~$\varphi^*$, if~$\cX^-$ is replaced
by~$\cX^+$. In particular, the future intercept and the immediate future
with respect to~$\varphi^*$ define the {\em past intercept\/}
$\mathrm{pti}(x)$ and the {\em immediate past\/} $\mathrm{ipt}(x)$ of
points $x \in \X \setminus \X^+$, as well as the immediate
past~$\mathrm{Ipt}(\sigma)$ of cells in
\begin{displaymath}
   \cX^\bullet \; = \; \cX \setminus \cX^+ \; .
\end{displaymath}
A multivector field~$\cW$ on~$\cX^\bullet$ which is accumulating 
with respect to~$\varphi^*$, i.e., which satisfies the inclusion 
$\mathrm{Ipt}(\sigma) \subset [\sigma]_\cW$ for all $\sigma \in \cX^\bullet$, 
will be called {\em backward accumulating\/}. Note that since every toplex 
is $d$-dimensional by~(H1), its open cell is an open subset of~$\R^d$ by 
the invariance of domain theorem. Therefore no toplex is a boundary cell, 
and the family~$\cX^{\rm top}$ of toplexes is contained in both~$\cX^\circ$ 
and~$\cX^\bullet$. For every subset $\cA \subset \cX$ we write 
$\cA^{\rm top} = \cA \cap \cX^{\rm top}$. If~$\cV$ is an accumulating
or a backward accumulating multivector field, then every multivector
of~$\cV$ contains a toplex by Theorem~\ref{thm:flowmvf}(c), and
therefore $\cV^{\rm top} = \{ V^{\rm top} \, \mid \, V \in \cV \}$ is a
partition of the collection~$\cX^{\rm top}$ of all toplexes.

\begin{definition}[Strongly accumulating multivector fields]
\label{def:strongaccumulating}
Assume that~(H1) and~(H2) are satisfied, and that the family~$\cX^+$ is
closed. An accumulating multivector
field~$\cV$ on~$\cX^\circ$ is called {\em strongly accumulating\/}, if
there exists a backward accumulating multivector field~$\cV^*$
on~$\cX^\bullet$ such that $\cV^{\rm top} = (\cV^*)^{\rm top}$. In this case,
the multivector field~$\cV^*$ is called a {\em dual multivector field\/} 
of~$\cV$, and for every multivector $V \in \cV$ we denote by $V^* \in \cV^*$ 
the unique multivector which satisfies $(V^*)^{\rm top} = V^{\rm top}$.
\end{definition}

The following result shows that the dual multivector field is uniquely
determined, and that the dual~$V^*$ of a multivector consists precisely
of those cells whose immediate past reaches into~$V$. In~\cite{thorpe:26a}, 
the set on the right-hand side of~\eqref{eq:dualmv} was introduced as 
the {\em dual\/} of~$V$.

\begin{proposition}[Characterization of the dual multivector field]
\label{prop:dualmv}
Assume that~(H1) and~(H2) are satisfied, that the family~$\cX^+$ is
closed, and let~$\cV$ be a strongly
accumulating multivector field with dual multivector field~$\cV^*$. 
Then for every $V \in \cV$ we have
\begin{equation} \label{eq:dualmv}
   V^* \; = \; \left\{ \sigma \in \cX^\bullet \; \mid \;
     \mathrm{Ipt}(\sigma) \cap V \neq \emptyset \right\}
   \qquad\mbox{ and }\qquad
   V \; = \; \left\{ \sigma \in \cX^\circ \; \mid \;
     \mathrm{Ift}(\sigma) \cap V^* \neq \emptyset \right\} .
\end{equation}
In particular, the dual multivector field~$\cV^*$ is uniquely 
determined by~$\cV$. Moreover, we have the identity
$\mathrm{cl}\, V^* = \mathrm{cl}\, V$ for all $V \in \cV$.
\end{proposition}

\begin{proof}
Let $\sigma \in V^*$. Since~$\cV^*$ is backward accumulating, we have
$\mathrm{Ipt}(\sigma) \subset V^*$, and Lemma~\ref{lem:Ift}(b) applied
to~$\varphi^*$ shows that~$\mathrm{Ipt}(\sigma)$ has to contain a 
toplex~$\omega$. But then the inclusion $\omega \in (V^*)^{\rm top} = 
V^{\rm top} \subset V$ is satisfied, and therefore
$\mathrm{Ipt}(\sigma) \cap V \neq \emptyset$.

Conversely, let $\sigma \in \cX^\bullet$ and $\rho \in \mathrm{Ipt}(\sigma) 
\cap V$. Since~$\cV$ is accumulating, Lemma~\ref{lem:Ift} shows that 
$\mathrm{Ift}(\rho) \subset V$ contains a toplex~$\omega$ with 
$\rho \le \omega$. In addition, the immediate past~$\mathrm{Ipt}(\sigma)$ 
is open, and therefore we also have $\omega \in \mathrm{Ipt}(\sigma) \subset
[\sigma]_{\cV^*}$. Thus, the toplex $\omega \in V^{\rm top} = (V^*)^{\rm top}$
lies in the multivector~$[\sigma]_{\cV^*}$, which implies
$[\sigma]_{\cV^*} = V^*$, i.e., $\sigma \in V^*$. This proves the first
identity in~\eqref{eq:dualmv}, and the second one follows by interchanging
the roles of~$\varphi$ and~$\varphi^*$. 

Finally, in order to verify the last equality of the proposition, we
apply Theorem~\ref{thm:flowmvf}(c) to both~$\varphi$ and~$\varphi^*$,
which yields $\mathrm{cl}\, V = \mathrm{cl}\, V^{\rm top} =
\mathrm{cl}\, (V^*)^{\rm top} = \mathrm{cl}\, V^*$.
\end{proof}
\begin{figure}[tb]
\centering
\newcommand{\dualmvpanel}[2]{%
\begin{tikzpicture}[scale=1.2]
  \clip (-2.05,-2.05) rectangle (2.05,2.05);
  \fill[#1!22] (-1,-1) rectangle (1,1);
  \foreach \i in {-2,...,1} {\foreach \j in {-2,...,1} {
    \draw[black!30, line width=0.5pt] (\i,\j) rectangle ++(1,1);
    \pgfmathtruncatemacro{\hs}{(\i+0.5)*(\j+0.5) > 0 ? 1 : 0}
    \ifnum\hs=1
      \draw[black!30, line width=0.5pt] (\i,\j) -- ++(1,1);
    \else
      \draw[black!30, line width=0.5pt] (\i+1,\j) -- ++(-1,1);
    \fi}}
  \foreach \hc in {0.35,1.0,2.0} {
    \foreach \sx/\sy in {1/1,1/-1,-1/1,-1/-1} {
      \pgfmathsetmacro{\ha}{\hc/2.1}
      \pgfmathsetmacro{\hL}{ln(2.1/\ha)}
      \pgfmathsetmacro{\hm}{\hL/2}
      \draw[oigreen!75, line width=1.0pt]
        plot[variable=\t, domain=0:\hL, samples=40, smooth]
          ({\sx*\ha*exp(\t)}, {\sy*2.1*exp(-\t)});
      \draw[oigreen!75, line width=1.0pt, -{Stealth[length=5.5pt,width=5pt]}]
        ({\sx*\ha*exp(\hm-0.05)}, {\sy*2.1*exp(-\hm+0.05)})
        -- ({\sx*\ha*exp(\hm)}, {\sy*2.1*exp(-\hm)});
    }}
  \draw[#1, line width=1.6pt] (-1,0) -- (1,0) (0,-1) -- (0,1)
                               (-1,-1) -- (1,1) (-1,1) -- (1,-1);
  \ifnum#2=0
    \draw[#1, line width=1.6pt] (-1,1) -- (1,1) (-1,-1) -- (1,-1);
    \draw[black, line width=1.0pt, dashed] (-1,-1) -- (-1,1) (1,-1) -- (1,1);
    \fill[#1] (0,1) circle (2.6pt) (0,-1) circle (2.6pt);
    \filldraw[fill=white, draw=black, line width=0.9pt]
      (1,0) circle (2.6pt) (-1,0) circle (2.6pt);
  \else
    \draw[#1, line width=1.6pt] (-1,-1) -- (-1,1) (1,-1) -- (1,1);
    \draw[black, line width=1.0pt, dashed] (-1,1) -- (1,1) (-1,-1) -- (1,-1);
    \fill[#1] (1,0) circle (2.6pt) (-1,0) circle (2.6pt);
    \filldraw[fill=white, draw=black, line width=0.9pt]
      (0,1) circle (2.6pt) (0,-1) circle (2.6pt);
  \fi
  \filldraw[fill=white, draw=black, line width=0.9pt]
    (1,1) circle (2.6pt) (1,-1) circle (2.6pt)
    (-1,1) circle (2.6pt) (-1,-1) circle (2.6pt);
  \fill[#1] (0,0) circle (2.9pt);
  \foreach \p/\q in {1.55/1.85,-1.55/-1.85} {
    \draw[oigreen!75, line width=1.0pt, -{Stealth[length=5.5pt,width=5pt]}]
      (\p,0) -- (\q,0);
    \draw[oigreen!75, line width=1.0pt, -{Stealth[length=5.5pt,width=5pt]}]
      (0,\q) -- (0,\p);}
\end{tikzpicture}}
\tikzsetnextfilename{dualmv_a}%
\dualmvpanel{oiblue}{0}
\hspace*{0.06\textwidth}
\tikzsetnextfilename{dualmv_b}%
\dualmvpanel{oivermillion}{1}
\caption{Illustration of Proposition~\ref{prop:dualmv} for the saddle
$\dot{x} = x$, $\dot{y} = -y$, whose equilibrium lies at the central
vertex of the triangulation. The flow lines are shown in green. The left
panel shows a multivector~$V$ of a strongly accumulating multivector
field in blue, and the right panel shows its dual~$V^*$ in vermillion.
Both contain the eight shaded toplexes, all interior edges, and the
central vertex. In addition, $V$ contains the two horizontal boundary
edges and their midpoints, through which the flow enters, while~$V^*$
contains the vertical boundary edges and their midpoints, through which
the flow exits. The cells of $\mathrm{cl}\,V = \mathrm{cl}\,V^*$ which do
not belong to the respective multivector are shown dashed or as open
circles. They form the mouths~$\mathrm{mo}\,V$ and~$\mathrm{mo}\,V^*$,
whose supports are the exit set and the entry set of the strong isolating
block $|\mathrm{cl}\,V|$. The four corners belong to both mouths.}
\label{fig:dualmv}
\end{figure}
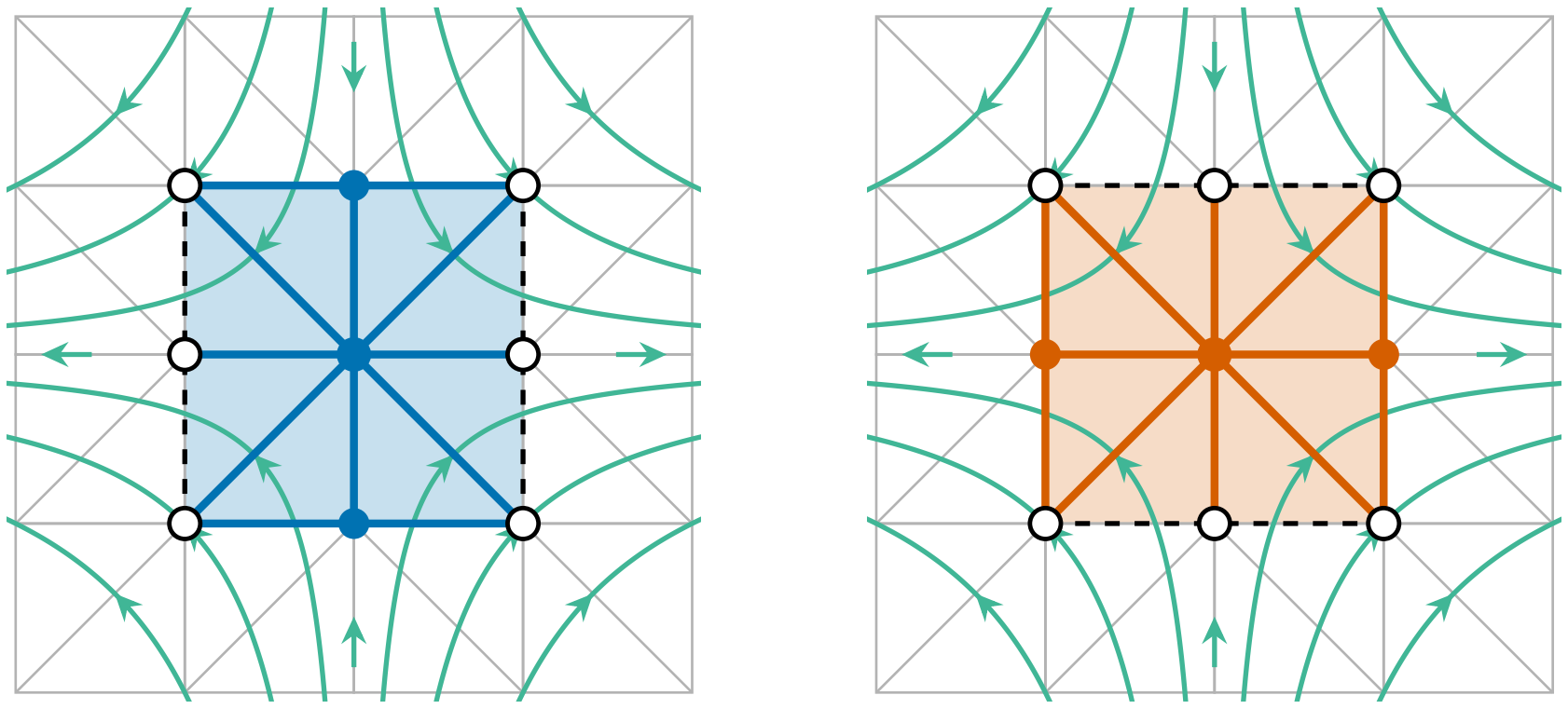
Proposition~\ref{prop:dualmv} is illustrated in Figure~\ref{fig:dualmv}
for a saddle equilibrium which is located at a vertex of a triangulation.
In this example, the multivector~$V$ and its dual~$V^*$ share their
toplexes and their interior cells, but they differ along the boundary
of~$|\mathrm{cl}\,V|$. The multivector~$V$ contains the boundary cells
through which the flow enters, and~$V^*$ contains the boundary cells
through which the flow exits.

We can now formulate the main result of this subsection. It shows that for
strongly accumulating multivector fields, the entry sets of the isolating
blocks from Theorem~\ref{thm:isoblock} can be described combinatorially
through the dual multivector field.

\begin{theorem}[Strong isolating blocks via multivectors]
\label{thm:strongisoblock}
Assume that both~(H1) and~(H2) are satisfied, that the family~$\cX^+$ is
closed, and let~$\cV$ denote a strongly
accumulating multivector field on~$\cX^\circ$ with dual multivector
field~$\cV^*$. Let $\cU \subset \cX^\circ$ be $\cV$-compatible and locally
closed, let $N = |\mathrm{cl}\,\cU|$, and define its {\em dual\/} via
$\cU^* = \bigcup \{ V^* \, \mid \, V \in \cV, \; V \subset \cU \}$.
Then we have the identity $\mathrm{cl}\,\cU^* = \mathrm{cl}\,\cU$. 
If in addition the set~$\cU^*$ is locally closed, then~$N$ is a strong 
isolating block for~$\varphi$ with exit set $N^- = |\mathrm{mo}\,\cU|$ 
and entry set $N^+ = |\mathrm{mo}\,\cU^*|$. In particular, for every
multivector $V \in \cV$ the set $|\mathrm{cl}\,V|$ is a strong 
isolating block.
\end{theorem}

\begin{proof}
The identity $\mathrm{cl}\,\cU^* = \mathrm{cl}\,\cU$ follows from
Proposition~\ref{prop:dualmv}, since the closure of a union is the union
of the closures. Theorem~\ref{thm:isoblock} applied to~$\varphi$ shows that
$N^- = |\mathrm{mo}\,\cU|$ is closed and that $\mathrm{bd}\,N = N^- \cup N^+$.
Now assume that~$\cU^*$ is locally closed. Since~$\cU^*$ is
$\cV^*$-compatible and $N = |\mathrm{cl}\,\cU^*|$, we can apply
Theorem~\ref{thm:isoblock}(a) to the reversed flow~$\varphi^*$, the backward
accumulating multivector field~$\cV^*$, and the set~$\cU^*$. This implies
that the exit set of~$N$ with respect to~$\varphi^*$ is given by
$|\mathrm{mo}\,\cU^*|$. But the exit set of~$N$ with respect to~$\varphi^*$
is precisely the entry set~$N^+$ with respect to~$\varphi$, and therefore
$N^+ = |\mathrm{mo}\,\cU^*|$ is closed. Finally, if $\cU = V$ is a single
multivector, then $\cU^* = V^*$ is a multivector of~$\cV^*$, and hence
locally closed.
\end{proof}

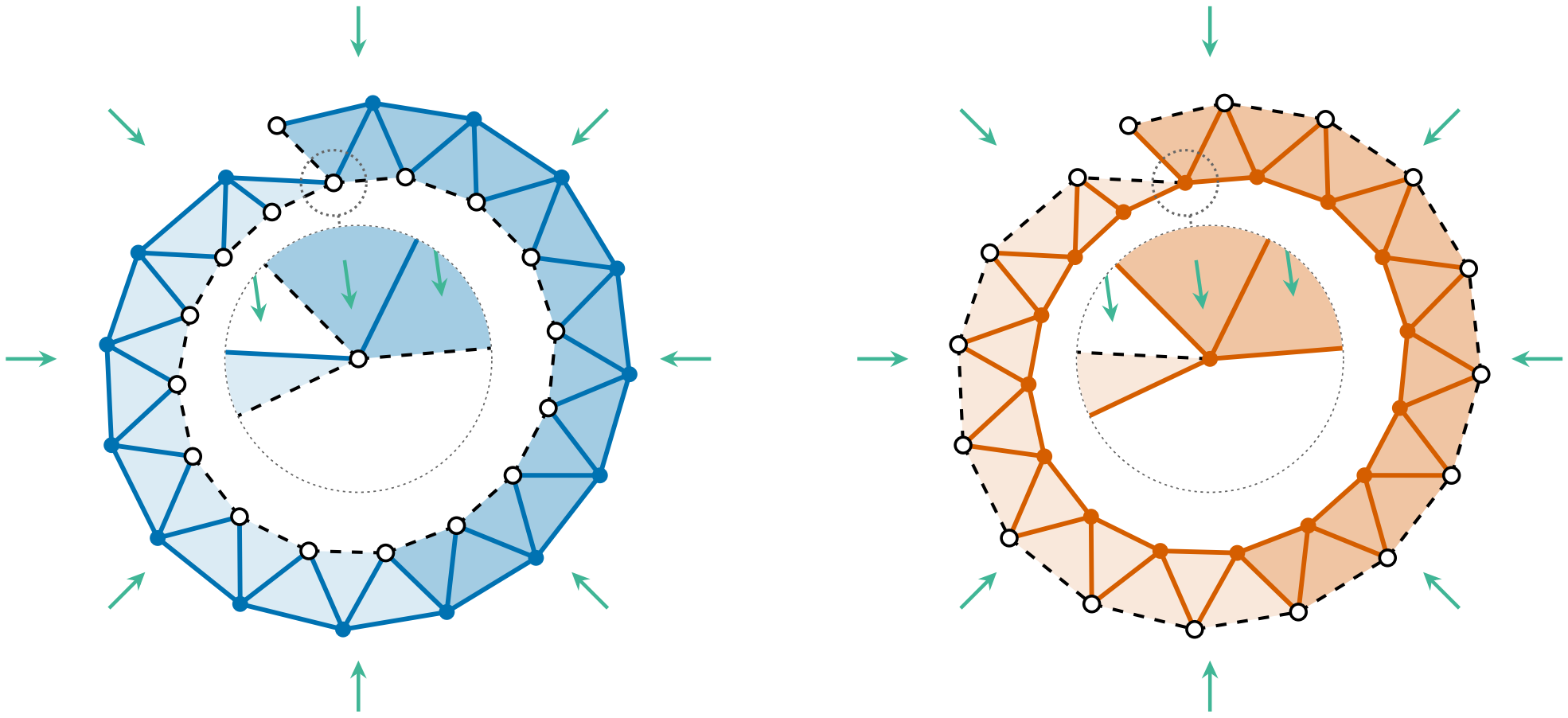
\begin{figure}[tb]
\centering
\newcommand{\ouroboroscells}[3]{%
  \fill[#1!14] (-0.2420,1.7219) -- (-0.8460,1.4363) -- (-1.2954,1.7748) -- cycle;
  \fill[#1!14] (-0.8460,1.4363) -- (-1.3204,0.9950) -- (-1.2954,1.7748) -- cycle;
  \fill[#1!14] (-1.3204,0.9950) -- (-2.1536,1.0388) -- (-1.2954,1.7748) -- cycle;
  \fill[#1!14] (-1.3204,0.9950) -- (-1.6487,0.4264) -- (-2.1536,1.0388) -- cycle;
  \fill[#1!14] (-1.6487,0.4264) -- (-2.4608,0.1397) -- (-2.1536,1.0388) -- cycle;
  \fill[#1!14] (-1.6487,0.4264) -- (-1.7743,-0.2494) -- (-2.4608,0.1397) -- cycle;
  \fill[#1!14] (-1.7743,-0.2494) -- (-2.4154,-0.8435) -- (-2.4608,0.1397) -- cycle;
  \fill[#1!14] (-1.7743,-0.2494) -- (-1.6198,-0.9541) -- (-2.4154,-0.8435) -- cycle;
  \fill[#1!14] (-1.6198,-0.9541) -- (-1.9638,-1.7528) -- (-2.4154,-0.8435) -- cycle;
  \fill[#1!14] (-1.6198,-0.9541) -- (-1.1634,-1.5439) -- (-1.9638,-1.7528) -- cycle;
  \fill[#1!14] (-1.1634,-1.5439) -- (-1.1566,-2.3978) -- (-1.9638,-1.7528) -- cycle;
  \fill[#1!14] (-1.1634,-1.5439) -- (-0.4858,-1.8786) -- (-1.1566,-2.3978) -- cycle;
  \fill[#1!14] (-0.4858,-1.8786) -- (-0.1503,-2.6466) -- (-1.1566,-2.3978) -- cycle;
  \fill[#1!14] (-0.4858,-1.8786) -- (0.2668,-1.8985) -- (-0.1503,-2.6466) -- cycle;
  \fill[#1!14] (0.2668,-1.8985) -- (0.8649,-2.4767) -- (-0.1503,-2.6466) -- cycle;
  \fill[#1!36] (0.2668,-1.8985) -- (0.9608,-1.6312) -- (0.8649,-2.4767) -- cycle;
  \fill[#1!36] (0.9608,-1.6312) -- (1.7375,-1.9467) -- (0.8649,-2.4767) -- cycle;
  \fill[#1!36] (0.9608,-1.6312) -- (1.5118,-1.1392) -- (1.7375,-1.9467) -- cycle;
  \fill[#1!36] (1.5118,-1.1392) -- (2.3632,-1.1399) -- (1.7375,-1.9467) -- cycle;
  \fill[#1!36] (1.5118,-1.1392) -- (1.8584,-0.4806) -- (2.3632,-1.1399) -- cycle;
  \fill[#1!36] (1.8584,-0.4806) -- (2.6528,-0.1506) -- (2.3632,-1.1399) -- cycle;
  \fill[#1!36] (1.8584,-0.4806) -- (1.9333,0.2717) -- (2.6528,-0.1506) -- cycle;
  \fill[#1!36] (1.9333,0.2717) -- (2.5313,0.8840) -- (2.6528,-0.1506) -- cycle;
  \fill[#1!36] (1.9333,0.2717) -- (1.6888,0.9948) -- (2.5313,0.8840) -- cycle;
  \fill[#1!36] (1.6888,0.9948) -- (1.9895,1.7757) -- (2.5313,0.8840) -- cycle;
  \fill[#1!36] (1.6888,0.9948) -- (1.1559,1.5339) -- (1.9895,1.7757) -- cycle;
  \fill[#1!36] (1.1559,1.5339) -- (1.1309,2.3446) -- (1.9895,1.7757) -- cycle;
  \fill[#1!36] (1.1559,1.5339) -- (0.4600,1.7786) -- (1.1309,2.3446) -- cycle;
  \fill[#1!36] (0.4600,1.7786) -- (0.1421,2.5032) -- (1.1309,2.3446) -- cycle;
  \fill[#1!36] (0.4600,1.7786) -- (-0.2420,1.7219) -- (0.1421,2.5032) -- cycle;
  \fill[#1!36] (-0.2420,1.7219) -- (-0.7969,2.2819) -- (0.1421,2.5032) -- cycle;
  \ifnum#2=0
    \draw[black, line width=0.9pt, dashed] (-0.2420,1.7219) -- (-0.8460,1.4363);
    \draw[#1, line width=1.3pt] (-0.2420,1.7219) -- (-1.2954,1.7748);
    \draw[black, line width=0.9pt, dashed] (-0.2420,1.7219) -- (0.4600,1.7786);
    \draw[#1, line width=1.3pt] (-0.2420,1.7219) -- (0.1421,2.5032);
    \draw[black, line width=0.9pt, dashed] (-0.2420,1.7219) -- (-0.7969,2.2819);
    \draw[#1, line width=1.3pt] (-0.8460,1.4363) -- (-1.2954,1.7748);
    \draw[black, line width=0.9pt, dashed] (-0.8460,1.4363) -- (-1.3204,0.9950);
    \draw[#1, line width=1.3pt] (-1.2954,1.7748) -- (-1.3204,0.9950);
    \draw[#1, line width=1.3pt] (-1.2954,1.7748) -- (-2.1536,1.0388);
    \draw[#1, line width=1.3pt] (-1.3204,0.9950) -- (-2.1536,1.0388);
    \draw[black, line width=0.9pt, dashed] (-1.3204,0.9950) -- (-1.6487,0.4264);
    \draw[#1, line width=1.3pt] (-2.1536,1.0388) -- (-1.6487,0.4264);
    \draw[#1, line width=1.3pt] (-2.1536,1.0388) -- (-2.4608,0.1397);
    \draw[#1, line width=1.3pt] (-1.6487,0.4264) -- (-2.4608,0.1397);
    \draw[black, line width=0.9pt, dashed] (-1.6487,0.4264) -- (-1.7743,-0.2494);
    \draw[#1, line width=1.3pt] (-2.4608,0.1397) -- (-1.7743,-0.2494);
    \draw[#1, line width=1.3pt] (-2.4608,0.1397) -- (-2.4154,-0.8435);
    \draw[#1, line width=1.3pt] (-1.7743,-0.2494) -- (-2.4154,-0.8435);
    \draw[black, line width=0.9pt, dashed] (-1.7743,-0.2494) -- (-1.6198,-0.9541);
    \draw[#1, line width=1.3pt] (-2.4154,-0.8435) -- (-1.6198,-0.9541);
    \draw[#1, line width=1.3pt] (-2.4154,-0.8435) -- (-1.9638,-1.7528);
    \draw[#1, line width=1.3pt] (-1.6198,-0.9541) -- (-1.9638,-1.7528);
    \draw[black, line width=0.9pt, dashed] (-1.6198,-0.9541) -- (-1.1634,-1.5439);
    \draw[#1, line width=1.3pt] (-1.9638,-1.7528) -- (-1.1634,-1.5439);
    \draw[#1, line width=1.3pt] (-1.9638,-1.7528) -- (-1.1566,-2.3978);
    \draw[#1, line width=1.3pt] (-1.1634,-1.5439) -- (-1.1566,-2.3978);
    \draw[black, line width=0.9pt, dashed] (-1.1634,-1.5439) -- (-0.4858,-1.8786);
    \draw[#1, line width=1.3pt] (-1.1566,-2.3978) -- (-0.4858,-1.8786);
    \draw[#1, line width=1.3pt] (-1.1566,-2.3978) -- (-0.1503,-2.6466);
    \draw[#1, line width=1.3pt] (-0.4858,-1.8786) -- (-0.1503,-2.6466);
    \draw[black, line width=0.9pt, dashed] (-0.4858,-1.8786) -- (0.2668,-1.8985);
    \draw[#1, line width=1.3pt] (-0.1503,-2.6466) -- (0.2668,-1.8985);
    \draw[#1, line width=1.3pt] (-0.1503,-2.6466) -- (0.8649,-2.4767);
    \draw[#1, line width=1.3pt] (0.2668,-1.8985) -- (0.8649,-2.4767);
    \draw[black, line width=0.9pt, dashed] (0.2668,-1.8985) -- (0.9608,-1.6312);
    \draw[#1, line width=1.3pt] (0.8649,-2.4767) -- (0.9608,-1.6312);
    \draw[#1, line width=1.3pt] (0.8649,-2.4767) -- (1.7375,-1.9467);
    \draw[#1, line width=1.3pt] (0.9608,-1.6312) -- (1.7375,-1.9467);
    \draw[black, line width=0.9pt, dashed] (0.9608,-1.6312) -- (1.5118,-1.1392);
    \draw[#1, line width=1.3pt] (1.7375,-1.9467) -- (1.5118,-1.1392);
    \draw[#1, line width=1.3pt] (1.7375,-1.9467) -- (2.3632,-1.1399);
    \draw[#1, line width=1.3pt] (1.5118,-1.1392) -- (2.3632,-1.1399);
    \draw[black, line width=0.9pt, dashed] (1.5118,-1.1392) -- (1.8584,-0.4806);
    \draw[#1, line width=1.3pt] (2.3632,-1.1399) -- (1.8584,-0.4806);
    \draw[#1, line width=1.3pt] (2.3632,-1.1399) -- (2.6528,-0.1506);
    \draw[#1, line width=1.3pt] (1.8584,-0.4806) -- (2.6528,-0.1506);
    \draw[black, line width=0.9pt, dashed] (1.8584,-0.4806) -- (1.9333,0.2717);
    \draw[#1, line width=1.3pt] (2.6528,-0.1506) -- (1.9333,0.2717);
    \draw[#1, line width=1.3pt] (2.6528,-0.1506) -- (2.5313,0.8840);
    \draw[#1, line width=1.3pt] (1.9333,0.2717) -- (2.5313,0.8840);
    \draw[black, line width=0.9pt, dashed] (1.9333,0.2717) -- (1.6888,0.9948);
    \draw[#1, line width=1.3pt] (2.5313,0.8840) -- (1.6888,0.9948);
    \draw[#1, line width=1.3pt] (2.5313,0.8840) -- (1.9895,1.7757);
    \draw[#1, line width=1.3pt] (1.6888,0.9948) -- (1.9895,1.7757);
    \draw[black, line width=0.9pt, dashed] (1.6888,0.9948) -- (1.1559,1.5339);
    \draw[#1, line width=1.3pt] (1.9895,1.7757) -- (1.1559,1.5339);
    \draw[#1, line width=1.3pt] (1.9895,1.7757) -- (1.1309,2.3446);
    \draw[#1, line width=1.3pt] (1.1559,1.5339) -- (1.1309,2.3446);
    \draw[black, line width=0.9pt, dashed] (1.1559,1.5339) -- (0.4600,1.7786);
    \draw[#1, line width=1.3pt] (1.1309,2.3446) -- (0.4600,1.7786);
    \draw[#1, line width=1.3pt] (1.1309,2.3446) -- (0.1421,2.5032);
    \draw[#1, line width=1.3pt] (0.4600,1.7786) -- (0.1421,2.5032);
    \draw[#1, line width=1.3pt] (0.1421,2.5032) -- (-0.7969,2.2819);
    \filldraw[fill=white, draw=black, line width=0.8pt] (-0.2420,1.7219) circle (#3);
    \filldraw[fill=white, draw=black, line width=0.8pt] (-0.8460,1.4363) circle (#3);
    \fill[#1] (-1.2954,1.7748) circle (#3);
    \filldraw[fill=white, draw=black, line width=0.8pt] (-1.3204,0.9950) circle (#3);
    \fill[#1] (-2.1536,1.0388) circle (#3);
    \filldraw[fill=white, draw=black, line width=0.8pt] (-1.6487,0.4264) circle (#3);
    \fill[#1] (-2.4608,0.1397) circle (#3);
    \filldraw[fill=white, draw=black, line width=0.8pt] (-1.7743,-0.2494) circle (#3);
    \fill[#1] (-2.4154,-0.8435) circle (#3);
    \filldraw[fill=white, draw=black, line width=0.8pt] (-1.6198,-0.9541) circle (#3);
    \fill[#1] (-1.9638,-1.7528) circle (#3);
    \filldraw[fill=white, draw=black, line width=0.8pt] (-1.1634,-1.5439) circle (#3);
    \fill[#1] (-1.1566,-2.3978) circle (#3);
    \filldraw[fill=white, draw=black, line width=0.8pt] (-0.4858,-1.8786) circle (#3);
    \fill[#1] (-0.1503,-2.6466) circle (#3);
    \filldraw[fill=white, draw=black, line width=0.8pt] (0.2668,-1.8985) circle (#3);
    \fill[#1] (0.8649,-2.4767) circle (#3);
    \filldraw[fill=white, draw=black, line width=0.8pt] (0.9608,-1.6312) circle (#3);
    \fill[#1] (1.7375,-1.9467) circle (#3);
    \filldraw[fill=white, draw=black, line width=0.8pt] (1.5118,-1.1392) circle (#3);
    \fill[#1] (2.3632,-1.1399) circle (#3);
    \filldraw[fill=white, draw=black, line width=0.8pt] (1.8584,-0.4806) circle (#3);
    \fill[#1] (2.6528,-0.1506) circle (#3);
    \filldraw[fill=white, draw=black, line width=0.8pt] (1.9333,0.2717) circle (#3);
    \fill[#1] (2.5313,0.8840) circle (#3);
    \filldraw[fill=white, draw=black, line width=0.8pt] (1.6888,0.9948) circle (#3);
    \fill[#1] (1.9895,1.7757) circle (#3);
    \filldraw[fill=white, draw=black, line width=0.8pt] (1.1559,1.5339) circle (#3);
    \fill[#1] (1.1309,2.3446) circle (#3);
    \filldraw[fill=white, draw=black, line width=0.8pt] (0.4600,1.7786) circle (#3);
    \fill[#1] (0.1421,2.5032) circle (#3);
    \filldraw[fill=white, draw=black, line width=0.8pt] (-0.7969,2.2819) circle (#3);
  \fi
  \ifnum#2=1
    \draw[#1, line width=1.3pt] (-0.2420,1.7219) -- (-0.8460,1.4363);
    \draw[black, line width=0.9pt, dashed] (-0.2420,1.7219) -- (-1.2954,1.7748);
    \draw[#1, line width=1.3pt] (-0.2420,1.7219) -- (0.4600,1.7786);
    \draw[#1, line width=1.3pt] (-0.2420,1.7219) -- (0.1421,2.5032);
    \draw[#1, line width=1.3pt] (-0.2420,1.7219) -- (-0.7969,2.2819);
    \draw[#1, line width=1.3pt] (-0.8460,1.4363) -- (-1.2954,1.7748);
    \draw[#1, line width=1.3pt] (-0.8460,1.4363) -- (-1.3204,0.9950);
    \draw[#1, line width=1.3pt] (-1.2954,1.7748) -- (-1.3204,0.9950);
    \draw[black, line width=0.9pt, dashed] (-1.2954,1.7748) -- (-2.1536,1.0388);
    \draw[#1, line width=1.3pt] (-1.3204,0.9950) -- (-2.1536,1.0388);
    \draw[#1, line width=1.3pt] (-1.3204,0.9950) -- (-1.6487,0.4264);
    \draw[#1, line width=1.3pt] (-2.1536,1.0388) -- (-1.6487,0.4264);
    \draw[black, line width=0.9pt, dashed] (-2.1536,1.0388) -- (-2.4608,0.1397);
    \draw[#1, line width=1.3pt] (-1.6487,0.4264) -- (-2.4608,0.1397);
    \draw[#1, line width=1.3pt] (-1.6487,0.4264) -- (-1.7743,-0.2494);
    \draw[#1, line width=1.3pt] (-2.4608,0.1397) -- (-1.7743,-0.2494);
    \draw[black, line width=0.9pt, dashed] (-2.4608,0.1397) -- (-2.4154,-0.8435);
    \draw[#1, line width=1.3pt] (-1.7743,-0.2494) -- (-2.4154,-0.8435);
    \draw[#1, line width=1.3pt] (-1.7743,-0.2494) -- (-1.6198,-0.9541);
    \draw[#1, line width=1.3pt] (-2.4154,-0.8435) -- (-1.6198,-0.9541);
    \draw[black, line width=0.9pt, dashed] (-2.4154,-0.8435) -- (-1.9638,-1.7528);
    \draw[#1, line width=1.3pt] (-1.6198,-0.9541) -- (-1.9638,-1.7528);
    \draw[#1, line width=1.3pt] (-1.6198,-0.9541) -- (-1.1634,-1.5439);
    \draw[#1, line width=1.3pt] (-1.9638,-1.7528) -- (-1.1634,-1.5439);
    \draw[black, line width=0.9pt, dashed] (-1.9638,-1.7528) -- (-1.1566,-2.3978);
    \draw[#1, line width=1.3pt] (-1.1634,-1.5439) -- (-1.1566,-2.3978);
    \draw[#1, line width=1.3pt] (-1.1634,-1.5439) -- (-0.4858,-1.8786);
    \draw[#1, line width=1.3pt] (-1.1566,-2.3978) -- (-0.4858,-1.8786);
    \draw[black, line width=0.9pt, dashed] (-1.1566,-2.3978) -- (-0.1503,-2.6466);
    \draw[#1, line width=1.3pt] (-0.4858,-1.8786) -- (-0.1503,-2.6466);
    \draw[#1, line width=1.3pt] (-0.4858,-1.8786) -- (0.2668,-1.8985);
    \draw[#1, line width=1.3pt] (-0.1503,-2.6466) -- (0.2668,-1.8985);
    \draw[black, line width=0.9pt, dashed] (-0.1503,-2.6466) -- (0.8649,-2.4767);
    \draw[#1, line width=1.3pt] (0.2668,-1.8985) -- (0.8649,-2.4767);
    \draw[#1, line width=1.3pt] (0.2668,-1.8985) -- (0.9608,-1.6312);
    \draw[#1, line width=1.3pt] (0.8649,-2.4767) -- (0.9608,-1.6312);
    \draw[black, line width=0.9pt, dashed] (0.8649,-2.4767) -- (1.7375,-1.9467);
    \draw[#1, line width=1.3pt] (0.9608,-1.6312) -- (1.7375,-1.9467);
    \draw[#1, line width=1.3pt] (0.9608,-1.6312) -- (1.5118,-1.1392);
    \draw[#1, line width=1.3pt] (1.7375,-1.9467) -- (1.5118,-1.1392);
    \draw[black, line width=0.9pt, dashed] (1.7375,-1.9467) -- (2.3632,-1.1399);
    \draw[#1, line width=1.3pt] (1.5118,-1.1392) -- (2.3632,-1.1399);
    \draw[#1, line width=1.3pt] (1.5118,-1.1392) -- (1.8584,-0.4806);
    \draw[#1, line width=1.3pt] (2.3632,-1.1399) -- (1.8584,-0.4806);
    \draw[black, line width=0.9pt, dashed] (2.3632,-1.1399) -- (2.6528,-0.1506);
    \draw[#1, line width=1.3pt] (1.8584,-0.4806) -- (2.6528,-0.1506);
    \draw[#1, line width=1.3pt] (1.8584,-0.4806) -- (1.9333,0.2717);
    \draw[#1, line width=1.3pt] (2.6528,-0.1506) -- (1.9333,0.2717);
    \draw[black, line width=0.9pt, dashed] (2.6528,-0.1506) -- (2.5313,0.8840);
    \draw[#1, line width=1.3pt] (1.9333,0.2717) -- (2.5313,0.8840);
    \draw[#1, line width=1.3pt] (1.9333,0.2717) -- (1.6888,0.9948);
    \draw[#1, line width=1.3pt] (2.5313,0.8840) -- (1.6888,0.9948);
    \draw[black, line width=0.9pt, dashed] (2.5313,0.8840) -- (1.9895,1.7757);
    \draw[#1, line width=1.3pt] (1.6888,0.9948) -- (1.9895,1.7757);
    \draw[#1, line width=1.3pt] (1.6888,0.9948) -- (1.1559,1.5339);
    \draw[#1, line width=1.3pt] (1.9895,1.7757) -- (1.1559,1.5339);
    \draw[black, line width=0.9pt, dashed] (1.9895,1.7757) -- (1.1309,2.3446);
    \draw[#1, line width=1.3pt] (1.1559,1.5339) -- (1.1309,2.3446);
    \draw[#1, line width=1.3pt] (1.1559,1.5339) -- (0.4600,1.7786);
    \draw[#1, line width=1.3pt] (1.1309,2.3446) -- (0.4600,1.7786);
    \draw[black, line width=0.9pt, dashed] (1.1309,2.3446) -- (0.1421,2.5032);
    \draw[#1, line width=1.3pt] (0.4600,1.7786) -- (0.1421,2.5032);
    \draw[black, line width=0.9pt, dashed] (0.1421,2.5032) -- (-0.7969,2.2819);
    \fill[#1] (-0.2420,1.7219) circle (#3);
    \fill[#1] (-0.8460,1.4363) circle (#3);
    \filldraw[fill=white, draw=black, line width=0.8pt] (-1.2954,1.7748) circle (#3);
    \fill[#1] (-1.3204,0.9950) circle (#3);
    \filldraw[fill=white, draw=black, line width=0.8pt] (-2.1536,1.0388) circle (#3);
    \fill[#1] (-1.6487,0.4264) circle (#3);
    \filldraw[fill=white, draw=black, line width=0.8pt] (-2.4608,0.1397) circle (#3);
    \fill[#1] (-1.7743,-0.2494) circle (#3);
    \filldraw[fill=white, draw=black, line width=0.8pt] (-2.4154,-0.8435) circle (#3);
    \fill[#1] (-1.6198,-0.9541) circle (#3);
    \filldraw[fill=white, draw=black, line width=0.8pt] (-1.9638,-1.7528) circle (#3);
    \fill[#1] (-1.1634,-1.5439) circle (#3);
    \filldraw[fill=white, draw=black, line width=0.8pt] (-1.1566,-2.3978) circle (#3);
    \fill[#1] (-0.4858,-1.8786) circle (#3);
    \filldraw[fill=white, draw=black, line width=0.8pt] (-0.1503,-2.6466) circle (#3);
    \fill[#1] (0.2668,-1.8985) circle (#3);
    \filldraw[fill=white, draw=black, line width=0.8pt] (0.8649,-2.4767) circle (#3);
    \fill[#1] (0.9608,-1.6312) circle (#3);
    \filldraw[fill=white, draw=black, line width=0.8pt] (1.7375,-1.9467) circle (#3);
    \fill[#1] (1.5118,-1.1392) circle (#3);
    \filldraw[fill=white, draw=black, line width=0.8pt] (2.3632,-1.1399) circle (#3);
    \fill[#1] (1.8584,-0.4806) circle (#3);
    \filldraw[fill=white, draw=black, line width=0.8pt] (2.6528,-0.1506) circle (#3);
    \fill[#1] (1.9333,0.2717) circle (#3);
    \filldraw[fill=white, draw=black, line width=0.8pt] (2.5313,0.8840) circle (#3);
    \fill[#1] (1.6888,0.9948) circle (#3);
    \filldraw[fill=white, draw=black, line width=0.8pt] (1.9895,1.7757) circle (#3);
    \fill[#1] (1.1559,1.5339) circle (#3);
    \filldraw[fill=white, draw=black, line width=0.8pt] (1.1309,2.3446) circle (#3);
    \fill[#1] (0.4600,1.7786) circle (#3);
    \filldraw[fill=white, draw=black, line width=0.8pt] (0.1421,2.5032) circle (#3);
    \filldraw[fill=white, draw=black, line width=0.8pt] (-0.7969,2.2819) circle (#3);
  \fi
}
\newcommand{\ouroborospanel}[2]{%
\begin{tikzpicture}[scale=1.0]
  \foreach \a in {0,45,...,315}
    \draw[oigreen!75, line width=1.0pt, -{Stealth[length=5pt,width=4.5pt]}]
      (\a:3.45) -- (\a:2.95);
  \ouroboroscells{#1}{#2}{2.2pt}
  \draw[black!60, line width=0.7pt, densely dotted] (-0.2420,1.7219) circle (0.320);
  \draw[black!60, line width=0.7pt, densely dotted] (0,0) circle (1.300);
  \draw[black!60, line width=0.7pt, densely dotted] (98.0000:1.4188) -- (98.0000:1.300);
  \begin{scope}
    \clip (0,0) circle (1.300);
    \fill[white] (0,0) circle (1.300);
    \begin{scope}[scale=4.0625, shift={(0.2420,-1.7219)}]
      \ouroboroscells{#1}{#2}{0.542pt}
      \draw[oigreen!75, line width=1.0pt, -{Stealth[length=5pt,width=4.5pt]}] (-0.0575,1.9901) -- (-0.0408,1.8713);
      \draw[oigreen!75, line width=1.0pt, -{Stealth[length=5pt,width=4.5pt]}] (-0.2754,1.9595) -- (-0.2587,1.8407);
      \draw[oigreen!75, line width=1.0pt, -{Stealth[length=5pt,width=4.5pt]}] (-0.4933,1.9289) -- (-0.4765,1.8101);
    \end{scope}
  \end{scope}
\end{tikzpicture}}
\tikzsetnextfilename{ouroboros_mvf_a}%
\resizebox{0.38\textwidth}{!}{\ouroborospanel{oiblue}{0}}
\hspace*{0.06\textwidth}
\tikzsetnextfilename{ouroboros_mvf_b}%
\resizebox{0.38\textwidth}{!}{\ouroborospanel{oivermillion}{1}}
\caption{A triangulated version of the Ouroboros set
$N = |\mathrm{cl}\,\cU|$ for the radially inward flow, where
$\cU = V_1 \cup V_2$ consists of two multivectors. The lightly shaded
toplexes form~$V_1^{\rm top}$, which contains the tail of the snake,
and the darker toplexes form~$V_2^{\rm top}$, which contains its head.
The left panel shows~$\cU$ in blue and the right panel shows its
dual~$\cU^* = V_1^* \cup V_2^*$ in vermillion. Solid edges and filled vertices belong to the respective set,
while dashed edges and white vertices belong only to its closure, i.e., to
$\mathrm{mo}\,\cU$ and~$\mathrm{mo}\,\cU^*$, respectively. The disk in the
center magnifies the neighborhood of the blue vertex of
Figure~\ref{fig:ouroboros}, which is circled. Its immediate past lies
in~$V_2$, so it belongs to~$V_2^* \subset \cU^*$, while the adjacent edge on
the outer boundary of the tail does not belong to~$\cU^*$. Thus
$\mathrm{mo}\,\cU^*$ is not closed, and~$\cU^*$ is not locally closed.}
\label{fig:ouroborosmvf}
\end{figure}
We would like to point out that the local closedness of~$\cU^*$ in the
above theorem cannot be dropped. In fact, suppose that the Ouroboros set of
Remark~\ref{rem:ouroboros} is realized as $N = |\mathrm{cl}\,\cU|$ for a
strongly accumulating multivector field~$\cV$. Since~$N$ is not a strong
isolating block, Theorem~\ref{thm:strongisoblock} shows that~$\cU$ has
to consist of at least two multivectors, and that its dual~$\cU^*$ is not
locally closed. Typically, this happens at the blue vertex, whose immediate
past lies in the head, so that it belongs to~$\cU^*$, while the adjacent
cells on the outer boundary of the tail do not, see
Figure~\ref{fig:ouroborosmvf}. Nevertheless,
Theorem~\ref{thm:strongisoblock} guarantees that all individual multivectors
of a strongly accumulating multivector field give rise to strong isolating
blocks, and this will be sufficient for the construction of bricks in
Section~\ref{sec:periodic}.

Before addressing the existence of strongly accumulating multivector
fields, we show that they can always be split into their connected
components. For accumulating multivector fields this is immediate, since
every dynamical transition~$D_\sigma$ is connected. In the strong case,
however, the multivectors of~$\cV$ and of its dual~$\cV^*$ have to be
split in a compatible way, and this requires the following local result,
which uses the flow in both time directions. For its formulation, let~$C$
be a connected component of a multivector $V \in \cV$, where~$\cV$ is
accumulating. By Theorem~\ref{thm:flowmvf}(c), every cell of~$C$ is a
face of a toplex in~$V$, and since this toplex is comparable to the cell,
it belongs to~$C$. Thus, every component~$C$ contains a toplex, the
closure $\mathrm{cl}\,C$ consists of all faces of the toplexes
in~$C^{\rm top}$, and Proposition~\ref{prop:ptocellmap} shows that the
set $|\mathrm{cl}\,C|$ is closed and consists of all points $x \in \X$
with $\Sigma(x) \le \omega$ for some $\omega \in C^{\rm top}$. The same
holds for backward accumulating multivector fields.

\begin{lemma}[Local connectedness at dual cells]
\label{lem:dualstar}
Assume that~(H1) and~(H2) are satisfied, that the family~$\cX^+$ is
closed, and let~$\cV$ be a strongly
accumulating multivector field with dual multivector field~$\cV^*$.
Let $V \in \cV$ and let~$c$ be a cell. If $c \in V^*$, then all toplexes
in $V^{\rm top} \cap \mathrm{Star}\,c$ belong to the same connected
component of~$V$. Similarly, if $c \in V$, then all toplexes in
the intersection~$V^{\rm top} \cap \mathrm{Star}\,c$ belong to 
the same connected component of~$V^*$.
\end{lemma}

The proof proceeds by induction over the codimension of~$c$, and its main
steps are illustrated in Figure~\ref{fig:dualstar}. For $c \in V^*
\setminus V$, the backward solution through a point
$p \in \; \stackrel{\circ}{c}$ immediately enters a cell~$\varrho_0$ of
higher dimension, around which the induction hypothesis shows that only a
single component~$C_0$ of~$V$ is present. If~$\omega_1 \in
\mathrm{Star}\,c$ is a toplex in an arbitrary component~$C_1$ of~$V$, then
the backward solution through a nearby point
$q \in \, \stackrel{\circ}{\omega}_1$ follows the one through~$p$. The
dual multivector~$V^*$ guarantees that it stays
in~$|\mathrm{cl}\,C_1|$ until it reaches the vicinity of~$\varrho_0$,
which forces $C_1 = C_0$.

\begin{proof}
Since~(H1) and~(H2) also hold for the reversed flow~$\varphi^*$, with 
the roles of~$\cX^-$ and~$\cX^+$ interchanged, and since~$\cV^*$ is 
accumulating with respect to~$\varphi^*$ with dual~$\cV$, it suffices
to prove the first statement. We proceed by induction over the 
codimension of~$c$. If~$c$ is a toplex, then one has 
$\mathrm{Star}\,c = \{c\}$, and there is nothing to prove.
Thus, let~$c$ be a cell which is not a toplex, and assume that
the statement has been established for all cells of higher dimension.
If $c \in V$, then every toplex in $V^{\rm top} \cap \mathrm{Star}\,c$
is connected to~$c$ by a fence of length one in~$V$, and we are done.
For the remainder of the proof we therefore assume that
$c \in V^* \setminus V$.

We first show that $c \notin \mathrm{Ipt}(c)$. Suppose to the contrary
that $c \in \mathrm{Ipt}(c)$. Since~$\mathrm{Ipt}(c)$ is open and
since~$\cV^*$ is backward accumulating, we obtain $\mathrm{Star}\,c
\subset \mathrm{Ipt}(c) \subset V^*$, and therefore all toplexes
in~$\mathrm{Star}\,c$ belong to $(V^*)^{\rm top} = V^{\rm top}$.
Moreover, Lemma~\ref{lem:Ift}(d) applied to~$\varphi^*$ furnishes a
point $x \in \; \stackrel{\circ}{c}$ with
$\varphi((-\delta,0),x)\, \cap \stackrel{\circ}{c} \; \neq \emptyset$
for all $\delta > 0$. Since $c \in \cX^\bullet$ is not an entrance
cell, we have $x \notin \X^+$, and Lemma~\ref{lem:fti} applied
to~$\varphi^*$ shows that $\varphi((-\varepsilon,0),x) \subset
\mathrm{int}\,\X$ for some value $\varepsilon > 0$. Hence, the open
cell~$\stackrel{\circ}{c}$ intersects~$\mathrm{int}\,\X$, and since
$|\cX_\partial| = \mathrm{bd}\,\X$, the cell~$c$ is not a boundary cell.
Thus we have $c \in \cX^\circ$, and
Lemma~\ref{lem:Ift} implies that~$\mathrm{Ift}(c) \subset [c]_\cV$
contains a toplex in~$\mathrm{Star}\,c$. Since this toplex lies in~$V$,
we obtain $[c]_\cV = V$, contrary to our assumption that we have
$c \notin V$.

Now fix a point $p \in \; \stackrel{\circ}{c}$. Since~$c \in \cX^\bullet$
is not an entrance cell, we have $p \notin \X^+$, and Lemma~\ref{lem:fti}
applied to~$\varphi^*$ shows that there is an $s_0 > 0$ such that
$\Sigma(\varphi(-s,p)) \in \mathrm{pti}(p)$ for all times~$s \in (0,s_0]$.
In particular, the point $a = \varphi(-s_0,p)$ satisfies
$\rho_0 := \Sigma(a) \in \mathrm{pti}(p)$. This in turn implies
$\rho_0 \in \mathrm{Star}\,c$, and $\rho_0 \neq c$ in view of
$c \notin \mathrm{Ipt}(c)$. Furthermore, the open set
$\mathrm{Ipt}(c) \subset V^*$ contains~$\mathrm{Star}\,\rho_0$. Thus,
all toplexes in~$\mathrm{Star}\,\rho_0$ belong to~$V^{\rm top}$, and
since $\dim\rho_0 > \dim c$, the induction hypothesis shows that they all
lie in a single connected component~$C_0$ of~$V$. If~$C$ is any other
component of~$V$, then $a \notin |\mathrm{cl}\,C|$, since otherwise
$\rho_0 \le \omega$ for a toplex $\omega \in C^{\rm top}$, which would
imply $\omega \in \mathrm{Star}\,\rho_0$ and therefore $\omega \in C_0$.
Since there are only finitely many components and their closures have
closed supports, we can choose an open neighborhood~$U_a$ of~$a$
in~$\R^d$ such that $U_a \cap |\mathrm{cl}\,C| = \emptyset$ for all
components $C \neq C_0$ of~$V$. In addition, according to
Proposition~\ref{prop:staropen} there exists an open set
$O \subset \R^d$ with $|\mathrm{Star}\,c| = O \cap \X$. This set
contains the compact orbit segment $\varphi([-s_0,0],p)$, since
$\mathrm{pti}(p) \subset \mathrm{Star}\,c$.

Next, let~$C_1$ be a component of~$V$ which contains a toplex
$\omega_1 \in \mathrm{Star}\,c$, and let $F = |\mathrm{cl}\,C_1|$. We
have to show that $C_1 = C_0$. Since $p \in c \subset \omega_1 =
\mathrm{cl}\,\stackrel{\circ}{\omega}_1$, continuity of the flow allows
us to choose a point $q \in \, \stackrel{\circ}{\omega}_1$ with
$\varphi([-s_0,0],q) \subset O$ and $\varphi(-s_0,q) \in U_a$. Let~$t^*$
denote the supremum of all $t \in [0,s_0]$ with
$\varphi([-t,0],q) \subset F$. Since~$F$ is closed, the point
$z = \varphi(-t^*,q)$ belongs to~$F$, and we have $\varphi(s,z) \in F$
for all $s \in [0,t^*]$. Suppose that $t^* < s_0$. In view of the inclusion
$z \in F \subset \X$, we then have $z \in O \cap \X = |\mathrm{Star}\,c|$,
i.e., the cell $\kappa = \Sigma(z)$ lies in~$\mathrm{Star}\,c$. 
We distinguish two cases.
\begin{figure}[tb]
\centering
\tikzsetnextfilename{dualstar}%
\begin{tikzpicture}[scale=3.4]
  \clip (-0.15,-0.78) rectangle (1.58,0.78);
  \fill[oiblue!22] (-1,-1) rectangle (1,1);
  \foreach \i in {-1,...,1} {\foreach \j in {-2,...,1} {
    \draw[black!30, line width=0.5pt] (\i,\j) rectangle ++(1,1);
    \pgfmathtruncatemacro{\hs}{(\i+0.5)*(\j+0.5) > 0 ? 1 : 0}
    \ifnum\hs=1
      \draw[black!30, line width=0.5pt] (\i,\j) -- ++(1,1);
    \else
      \draw[black!30, line width=0.5pt] (\i+1,\j) -- ++(-1,1);
    \fi}}
  \foreach \hc in {0.4,0.7} {
    \foreach \sy in {1,-1} {
      \draw[oigreen!75, line width=1.0pt]
        plot[variable=\t, domain={\hc/0.8}:1.6, samples=40, smooth]
          (\t, {\sy*\hc/\t});
      \draw[oigreen!75, line width=1.0pt, -{Stealth[length=5pt,width=4.5pt]}]
        (1.38, {\sy*\hc/1.38}) -- (1.42, {\sy*\hc/1.42});}}
  \draw[oiblue, line width=1.5pt] (-1,0) -- (1,0) (0,-1.3) -- (0,1.3)
    (-1,-1) -- (1,1) (-1,1) -- (1,-1) (-1,1) -- (1,1) (-1,-1) -- (1,-1);
  \draw[black, line width=0.9pt, dashed] (1,-1) -- (1,1);
  \fill[oiblue] (0,0) circle (1.0pt);
  \filldraw[fill=white, draw=black, line width=0.7pt]
    (1,1) circle (1.1pt) (1,-1) circle (1.1pt);
  \draw[black, line width=0.7pt, dashed] (0.6065,0) circle (0.25);
  \draw[oiorange, line width=1.6pt, -{Stealth[length=6pt,width=5.5pt]},
        shorten >=1.6pt] (0.6065,0) -- (1,0);
  \draw[oiorange, line width=1.6pt, -{Stealth[length=6pt,width=5.5pt]},
        shorten >=1.2pt]
    plot[variable=\u, domain=0:0.5, samples=20, smooth]
      ({0.94*exp(\u-0.5)}, {0.12*exp(0.5-\u)});
  \fill[black] (0.6065,0) circle (0.7pt) (0.94,0.12) circle (0.7pt);
  \filldraw[fill=oivermillion, draw=black, line width=0.6pt] (1,0) circle (1.0pt);
  \node at (1.18,-0.065) {$c$};
  \node at (0.607,-0.075) {$a$};
  \node at (0.27,-0.062) {$\varrho_0$};
  \node at (0.9,0.2) {$q$};
  \node at (0.641,0.399) {$\omega_1$};
  \node at (0.641,-0.399) {$\omega_2$};
  \node at (0.84,-0.24) {$U_a$};
\end{tikzpicture}
\caption{The proof of Lemma~\ref{lem:dualstar} in the setting of
Figure~\ref{fig:dualmv}, for the vertex $c = \{p\}$ at the point~$(1,0)$,
which belongs to $V^* \setminus V$. The orbit segments
$\varphi([-s_0,0],p)$ and $\varphi([-s_0,0],q)$ are shown in orange, and
like all flow lines they are oriented in forward time. In backward time,
the solution through~$p$ runs along the edge~$\varrho_0$ with
$\mathrm{pti}(p) = \{\varrho_0\}$ to the point $a = \varphi(-s_0,p)$, and
the two toplexes~$\omega_1$ and~$\omega_2$ in~$\mathrm{Star}\,\varrho_0$
lie in a single component of~$V$. In backward time, the solution through
a point~$q$ in the toplex $\omega_1 \in \mathrm{Star}\,c$ close to~$p$
stays in~$|\mathrm{cl}\,C_1|$, where~$C_1$ is the component of~$V$ which
contains~$\omega_1$, and it reaches the neighborhood~$U_a$ of~$a$. This 
shows that~$C_1$ contains the toplexes in~$\mathrm{Star}\,\varrho_0$.}
\label{fig:dualstar}
\end{figure}
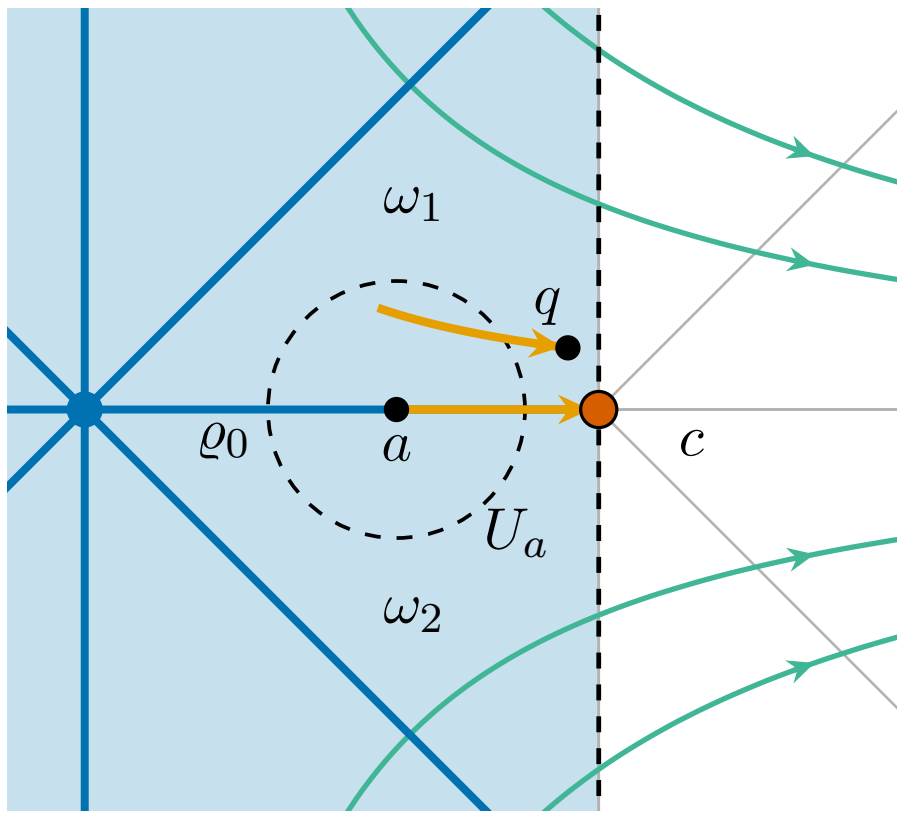

Suppose first that $\kappa = c$. Since $q \in \, \stackrel{\circ}{\omega}_1$
and $\omega_1 \neq c$, we have $t^* > 0$, and the forward orbit of~$z$
satisfies $\varphi((0,t^*],z) \subset F \subset \X$. In view of~(H2),
this shows that~$c$ is not an exit cell, i.e., we have $c \in \cX^\circ$.
By Lemma~\ref{lem:fti}, there exists an $s \in (0,t^*]$ such that the cell
$\kappa' = \Sigma(\varphi(s,z))$ satisfies $\kappa' \in \mathrm{fti}(z)$.
Since $\varphi(s,z) \in F$, there is a toplex $\omega \in C_1^{\rm top}$
with $\kappa' \le \omega$, and in view of the assumed equality
$\Sigma(z) = \kappa = c$ we obtain $\omega \in \mathrm{ift}(z)
\subset \mathrm{Ift}(c) \subset [c]_\cV$. But then $\omega \in V$
implies $c \in V$, which is impossible.

Suppose now that $\kappa \neq c$. Since $z \in F$, there is a toplex
$\omega \in C_1^{\rm top}$ with $c \le \kappa \le \omega$, and the
convexity of~$V^*$ yields $\kappa \in V^*$. In particular, the
cell~$\kappa$ is not an entrance cell, and Lemma~\ref{lem:fti} applied
to~$\varphi^*$ furnishes an $\varepsilon > 0$ such that
$\Sigma(\varphi(-t,z)) \in \mathrm{pti}(z)$ for all $t \in (0,\varepsilon)$.
For each $\rho \in \mathrm{pti}(z)$ we have $\mathrm{Star}\,\rho \subset
\mathrm{Ipt}(\kappa) \subset V^*$, and therefore all toplexes
in~$\mathrm{Star}\,\rho$ belong to $V^{\rm top} \cap
\mathrm{Star}\,\kappa$. Since $\dim\kappa > \dim c$, the induction
hypothesis shows that they lie in the component of~$V$ which
contains~$\omega$, i.e., in~$C_1$. Hence every $\rho \in \mathrm{pti}(z)$
is a face of a toplex in~$C_1$, and we obtain
$\varphi(-t,z) \in F$ for all $t \in (0,\varepsilon)$. This contradicts
the definition of~$t^*$.

Altogether, we have shown that $t^* = s_0$, and therefore
$\varphi(-s_0,q) \in F \cap U_a$. By the choice of~$U_a$, this is only
possible if $C_1 = C_0$, which completes the proof.
\end{proof}

Lemma~\ref{lem:dualstar} now allows us to show that strongly
accumulating multivector fields can be split into their connected
components.

\begin{proposition}[Components of strongly accumulating multivector
fields]
\label{prop:strongcomponents}
Assume that~(H1) and~(H2) are satisfied, that the family~$\cX^+$ is
closed, and let~$\cV$ be a strongly
accumulating multivector field with dual multivector field~$\cV^*$.
Then for every $V \in \cV$, two toplexes in~$V$ lie in the same connected
component of~$V$ if and only if they lie in the same connected component
of~$V^*$. Consequently, the collection~$\cV^c$ of all connected
components of all multivectors in~$\cV$ is a strongly accumulating
multivector field, and its dual multivector field is the
collection~$(\cV^*)^c$ of all connected components of all multivectors
in~$\cV^*$. In particular, for every connected component~$C$ of a
multivector of~$\cV$, the set $|\mathrm{cl}\,C|$ is a strong isolating
block.
\end{proposition}

\begin{proof}
Let $V \in \cV$ and let $\omega, \omega' \in V^{\rm top}$ lie in the
same connected component of~$V^*$. Then there exists a fence
$\omega = x_0, x_1, \ldots, x_n = \omega'$ in~$V^*$. By
Theorem~\ref{thm:flowmvf}(c) applied to~$\varphi^*$, we can choose
toplexes $\tau_k \in (V^*)^{\rm top} = V^{\rm top}$ with $x_k \le \tau_k$,
where $\tau_0 = \omega$ and $\tau_n = \omega'$. For every choice of $k = 1, \ldots, n$,
let~$c$ denote the smaller of the two comparable cells~$x_{k-1}$ and~$x_k$.
Then one has both $c \in V^*$ and $\tau_{k-1}, \tau_k \in V^{\rm top} \cap
\mathrm{Star}\,c$, and Lemma~\ref{lem:dualstar} shows that~$\tau_{k-1}$
and~$\tau_k$ lie in the same component of~$V$. Thus, the toplexes~$\omega$
and~$\omega'$ lie in the same component of~$V$. The converse implication
follows analogously from the second statement of Lemma~\ref{lem:dualstar}.

By Lemma~\ref{lem:lccomponents}, both~$\cV^c$ and~$(\cV^*)^c$ are
multivector fields. For every $\sigma \in \cX^\circ$, the dynamical
transition $D_\sigma = \{\sigma\} \cup \mathrm{Ift}(\sigma)$ is connected
by Lemma~\ref{lem:Ift}(a) and contained in~$[\sigma]_\cV$. Therefore, it
is contained in the connected component of~$[\sigma]_\cV$ which
contains~$\sigma$, i.e., the multivector field~$\cV^c$ is accumulating.
In the same way one sees that~$(\cV^*)^c$ is backward accumulating.
Since every connected component of a multivector in~$\cV$ or~$\cV^*$
contains a toplex, the first part of the proof shows that
$(\cV^c)^{\rm top} = ((\cV^*)^c)^{\rm top}$. Thus, the multivector
field~$\cV^c$ is strongly accumulating with dual~$(\cV^*)^c$. The final
statement follows from Theorem~\ref{thm:strongisoblock} applied
to~$\cV^c$.
\end{proof}

It remains to show that strongly accumulating multivector fields always
exist. In analogy to Theorem~\ref{thm:flowmvf}, there is in fact a unique
finest one. For its construction, let~$\cT$ denote a partition
of~$\cX^{\rm top}$. We then let~$\cV(\cT)$ denote the minimal multivector
field on~$\cX^\circ$ which is guaranteed by Theorem~\ref{thm:dyntrans}
for the collection $\cD_\varphi \cup \cT$ of dynamical transitions,
where~$\cD_\varphi$ was introduced in Definition~\ref{def:flowmvf}. Similarly,
we let~$\cV^*(\cT)$ denote the minimal multivector field on~$\cX^\bullet$
for the collection $\cD_{\varphi^*} \cup \cT$, where~$\cD_{\varphi^*}$
consists of the sets $\{\sigma\} \cup \mathrm{Ipt}(\sigma)$ for
$\sigma \in \cX^\bullet$. By Theorem~\ref{thm:flowmvf}(b), the multivector
field~$\cV(\cT)$ is accumulating, and~$\cV^*(\cT)$ is backward accumulating.
In applications, it can be useful to require in addition that certain
sets of cells lie in a common multivector, see
Remark~\ref{rem:strongcoarser} below. For this, let~$\cA$ be a
collection of subsets of~$\cX^\circ$, and let~$\cV_\cA(\cT)$ denote the
minimal multivector field on~$\cX^\circ$ for the collection
$\cD_\varphi \cup \cA \cup \cT$. Then $\cV_\emptyset(\cT) = \cV(\cT)$,
and Theorem~\ref{thm:flowmvf}(b) shows that also~$\cV_\cA(\cT)$ is
accumulating, since every set of~$\cD_\varphi$ lies in a single
multivector of~$\cV_\cA(\cT)$.

\begin{theorem}[Finest strongly accumulating multivector field]
\label{thm:strongflowmvf}
Assume that~(H1) and~(H2) are satisfied, and that the family~$\cX^+$ is
closed. Then the following hold.
\begin{itemize}
\item[(a)] Define partitions~$\cT_k$ of~$\cX^{\rm top}$ recursively by
           letting~$\cT_0$ denote the partition into singletons, and by
           \begin{displaymath}
              \cT_{k+1} \; = \; \gpart{ \cV(\cT_k)^{\rm top} \,\cup\,
                \cV^*(\cT_k)^{\rm top} }
              \qquad\mbox{ for }\qquad k \ge 0 \; ,
           \end{displaymath}
           where~$\gpart{\cdot}$ denotes the generated partition
           of~$\cX^{\rm top}$ as in Section~\ref{subsec:dyntrans}. Then
           there exists an index~$K$ with $\cT_K = \cT_{K+1}$, and the
           multivector field $\cV_\varphi^s = \cV(\cT_K)$ is strongly
           accumulating with dual multivector field~$\cV^*(\cT_K)$.
           Moreover, if~$\cW$ is any strongly accumulating multivector
           field on~$\cX^\circ$ with dual~$\cW^*$, then
           $\cV_\varphi^s \sqsubseteq \cW$ and
           $\cV^*(\cT_K) \sqsubseteq \cW^*$. Finally, all multivectors
           of~$\cV_\varphi^s$ and of~$\cV^*(\cT_K)$ are connected.
\item[(b)] Let~$\cA$ be a collection of subsets of~$\cX^\circ$, and
           define the partitions~$\cT_k$ as in~(a), but with~$\cV(\cT_k)$
           replaced by~$\cV_\cA(\cT_k)$. Then there exists an index~$K$
           with $\cT_K = \cT_{K+1}$, the multivector field
           $\cV_{\varphi,\cA}^s = \cV_\cA(\cT_K)$ is strongly accumulating
           with dual multivector field~$\cV^*(\cT_K)$, and every set
           $A \in \cA$ is contained in a single multivector
           of~$\cV_{\varphi,\cA}^s$. Moreover, if~$\cW$ is any strongly
           accumulating multivector field on~$\cX^\circ$ with dual~$\cW^*$
           such that every set $A \in \cA$ is contained in a single
           multivector of~$\cW$, then both $\cV_{\varphi,\cA}^s \sqsubseteq \cW$
           and $\cV^*(\cT_K) \sqsubseteq \cW^*$ are satisfied. Finally,
           if every set $A \in \cA$ is connected, then all multivectors
           of~$\cV_{\varphi,\cA}^s$ and of~$\cV^*(\cT_K)$ are connected.
\end{itemize}
\end{theorem}

Part~(a) is the special case
$\cA = \emptyset$ of~(b), since $\cV_\emptyset(\cT) = \cV(\cT)$ and
$\cV_{\varphi,\emptyset}^s = \cV_\varphi^s$, and since the
connectedness assumption in~(b) is then void.

\begin{proof}
In view of the above discussion, it suffices to prove~(b). For every
partition~$\cT$ of~$\cX^{\rm top}$, the multivector field~$\cV_\cA(\cT)$
contains every set of~$\cT$ in a single multivector, which implies the
inclusion $\cT \sqsubseteq \cV_\cA(\cT)^{\rm top}$, and similarly for~$\cV^*(\cT)$.
Hence, we have the inclusion~$\cT_k \sqsubseteq \cT_{k+1}$ for all
$k \ge 0$, and as in the proof of Theorem~\ref{thm:dyntrans} the
finiteness of~$\cX$ implies the existence of an index~$K$ with
$\cT := \cT_K = \cT_{K+1}$. By the definition of the generated
partition, we then have both $\cV_\cA(\cT)^{\rm top} \sqsubseteq \cT$
and $\cV^*(\cT)^{\rm top} \sqsubseteq \cT$, and together with the reverse
inclusions this gives~$\cV_\cA(\cT)^{\rm top} = \cT = \cV^*(\cT)^{\rm top}$.
Since~$\cV_\cA(\cT)$ is accumulating and~$\cV^*(\cT)$ is backward
accumulating, the field $\cV_{\varphi,\cA}^s = \cV_\cA(\cT)$
is strongly accumulating with dual field~$\cV^*(\cT)$.
Moreover, by the definition of~$\cV_\cA(\cT)$, every set $A \in \cA$
lies in a single multivector of~$\cV_{\varphi,\cA}^s$.

Now let~$\cW$ be strongly accumulating with dual~$\cW^*$, assume that
every set $A \in \cA$ lies in a single multivector of~$\cW$, and let
$\cS = \cW^{\rm top} = (\cW^*)^{\rm top}$. We show by induction that
$\cT_k \sqsubseteq \cS$ for all $k \ge 0$. This is clear for $k = 0$. If
$\cT_k \sqsubseteq \cS$, then every set of~$\cT_k$ is contained in a single
multivector of~$\cW$. Since~$\cW$ is accumulating, it also contains
every set of~$\cD_\varphi$ in a single multivector, and by assumption
the same holds for every set of~$\cA$. Thus,
Theorem~\ref{thm:dyntrans}(b) yields $\cV_\cA(\cT_k) \sqsubseteq \cW$,
and therefore $\cV_\cA(\cT_k)^{\rm top} \sqsubseteq \cS$. Analogously,
since~$\cW^*$ is backward accumulating and $\cT_k \sqsubseteq \cS$,
one obtains $\cV^*(\cT_k)^{\rm top} \sqsubseteq \cS$, and the minimality
property of the generated partition implies
$\cT_{k+1} \sqsubseteq \cS$. This completes the induction. Finally, the
relation~$\cT_K \sqsubseteq \cS$ implies that~$\cW$ satisfies
Theorem~\ref{thm:dyntrans}(a) for the collection
$\cD_\varphi \cup \cA \cup \cT_K$, and therefore
$\cV_{\varphi,\cA}^s \sqsubseteq \cW$. The inclusion
$\cV^*(\cT_K) \sqsubseteq \cW^*$ follows in the same way.

For the last statement, assume that every set $A \in \cA$ is
connected, and let~$\cW$ denote the collection of all connected
components of all multivectors in~$\cV_{\varphi,\cA}^s$. According to
Proposition~\ref{prop:strongcomponents}, the multivector field~$\cW$ is
strongly accumulating, and its dual~$\cW^*$ is the collection of all
connected components of all multivectors in~$\cV^*(\cT_K)$. Every
set $A \in \cA$ is a connected subset of some multivector
of~$\cV_{\varphi,\cA}^s$, and therefore it is contained in a single
connected component of this multivector, i.e., in a single multivector
of~$\cW$. Clearly, we have $\cW \sqsubseteq \cV_{\varphi,\cA}^s$
and~$\cW^* \sqsubseteq \cV^*(\cT_K)$, and the minimality established
above yields the reverse relations. This shows~$\cW = \cV_{\varphi,\cA}^s$
and~$\cW^* = \cV^*(\cT_K)$, i.e., all multivectors of these two fields are
connected.
\end{proof}

We close this subsection with a few remarks. The construction in
Theorem~\ref{thm:strongflowmvf} alternates between the forward and the
backward dynamics of the flow, and at each step it merges multivectors
whenever the partitions of the toplexes induced by the two multivector
fields do not agree. This corresponds to the iterative merging procedure
based on dual sets which was developed in~\cite{thorpe:26a}. Moreover, 
as in Remark~\ref{rem:computetransitions}, the immediate futures and 
pasts in this construction can be replaced by over-approximations, and 
the resulting multivector field is still strongly accumulating. For the 
practical computation of the immediate past one can use the same routines 
as for the immediate future, applied to the negative of the vector field.
Finally, notice that the simpler approach of incorporating both the
immediate future and the immediate past into a single dynamical transition 
$\{\sigma\} \cup \mathrm{Ift}(\sigma) \cup \mathrm{Ipt}(\sigma)$ is not 
useful. In this case, every codimension-one face which is crossed 
transversally by the flow would be merged with both of its adjacent 
toplexes, and the resulting multivector field would usually be trivial.

\begin{remark}[Removing artifacts by prescribed merging]
\label{rem:strongcoarser}
{\em Since Theorem~\ref{thm:mvfperiodic} in the next section applies to
every strongly accumulating multivector field,
Theorem~\ref{thm:strongflowmvf}(b) can be used to remove combinatorial
artifacts of a triangulation. If,
for example, the digraph~$G_\cV$ of Definition~\ref{def:mvdigraph}
for $\cV = \cV_\varphi^s$ contains a small cycle which does not reflect
the dynamics of the flow, and which prevents hypothesis~(C4) of
Theorem~\ref{thm:mvfperiodic}, then one can let~$\cA$ consist of the
union~$A$ of all multivectors in this cycle. This set is connected. In
fact, every multivector of~$\cV_\varphi^s$ is connected by
Theorem~\ref{thm:strongflowmvf}(a), and an edge from~$V$ to~$W$
in~$G_\cV$ means that $\mathrm{mo}\,V \cap W \neq \emptyset$, i.e.,
that some cell of~$W$ is a face of a cell of~$V$. Thus,
Theorem~\ref{thm:strongflowmvf}(b) shows that all multivectors
of~$\cV_{\varphi,\cA}^s$ are connected, and the cycle collapses into a
single multivector. The same field is obtained for $\cA' =
\{A^{\rm top}\}$, where~$A^{\rm top}$ is the set of toplexes in~$A$.
Indeed, Theorem~\ref{thm:strongflowmvf}(b) gives $\cV_{\varphi,\cA'}^s
\sqsubseteq \cV_{\varphi,\cA}^s$. Conversely, by
Theorem~\ref{thm:strongflowmvf}(a) every multivector of the cycle lies
in a multivector of~$\cV_{\varphi,\cA'}^s$, and it contains a toplex
by Theorem~\ref{thm:flowmvf}(c). Since~$A^{\rm top}$ lies in a single
multivector, so does~$A$, and Theorem~\ref{thm:strongflowmvf}(b) gives
the reverse relation. The price for
the merging is that the coarser multivectors lead to larger sets~$B_V$,
so that hypothesis~(D) of Theorem~\ref{thm:mvfperiodic} has to be
verified for the merged multivectors, see Section~\ref{subsec:knot}
for an example.}
\end{remark}

\section{Periodic orbits, brick by brick}
\label{sec:periodic}
In this section we show how the strongly accumulating multivector fields
of Section~\ref{subsec:strongisoblocks} can be used to establish the
existence of periodic orbits of a flow~$\varphi$. In
Section~\ref{subsec:bricks}, we present a version of the recurrence
result of~\cite{mrozek:etal:22a} for brick decompositions, i.e., for
coverings of a region by finitely many isolating blocks, in which the
notions of proper pairs of bricks and of brick paths are broadened in a
way that is tailor-made for multivector fields. In
Section~\ref{subsec:mvbricks}, we show that the multivectors of a
strongly accumulating multivector field form such a brick decomposition,
whose brick paths can be read off from a directed graph on the
multivectors.
\subsection{Bricks and brick decompositions}
\label{subsec:bricks}
Throughout this section, we consider a flow~$\varphi$ on~$\R^d$, and we
use the notions of strong exit and entry sets, isolating blocks, strong
isolating blocks, and exit-time functions from Section~\ref{subsec:isoblock}. 
We begin by introducing a few concepts that are due to~\cite{mrozek:etal:22a},
but in modified form. These modifications are essential for a 
more applicable theory.
\begin{definition}[Bricks, proper pairs, and brick paths]
\label{def:brick}
Let~$\varphi$ be a flow on~$\R^d$.
\begin{itemize}
\item[(a)] A compact set $B \subset \R^d$ is called a {\em brick\/}, if it
           is a strong isolating block which in addition satisfies 
           $\mathrm{Inv}(B,\varphi) = \emptyset$.
\item[(b)] A pair $(B_1, B_2)$ of two distinct bricks is called a
           {\em proper pair of bricks\/}, if
           \begin{equation} \label{eq:proper-pair}
              B_1 \cap B_2 \; \subset \; \mathrm{bd}\,B_1 \cap \mathrm{bd}\,B_2 \; .
           \end{equation}
\item[(c)] A finite sequence $(B_0, \ldots, B_k)$ or an infinite sequence
           $(B_0, B_1, \ldots)$ of bricks is called a {\em brick path\/},
           if either $k = 0$, or if for every relevant index~$j$ the pair
           $(B_j, B_{j+1})$ is a proper pair of bricks which satisfies
           \begin{equation} \label{eq:brickpath-cond}
              B_j \cap \left( B_{j+1} \setminus B_{j+1}^- \right) \neq \emptyset \; .
           \end{equation}
\end{itemize}
\end{definition}

The notion of brick is the same as in~\cite[Definition~4.1]{mrozek:etal:22a}.
Note that by Ważewski's theorem, the exit-time function of a brick is
continuous and bounded. In contrast, the proper-pair
condition~\eqref{eq:proper-pair} replaces the requirement
$B_1 \cap B_2 = B_1^- \cap B_2^+ \neq \emptyset$
of~\cite[Definition~4.1]{mrozek:etal:22a}. The new condition is
symmetric, and it does not prescribe the direction of the flow between
the two bricks. This direction is instead encoded in the brick-path
condition~\eqref{eq:brickpath-cond}. The following lemma captures the key
consequence of~\eqref{eq:proper-pair}.

\begin{lemma}[Proper pair intersection in exit sets]
\label{lem:properpair}
If $(B_1, B_2)$ is a proper pair of bricks, then we have the inclusion
\begin{equation} \label{eq:proper-intersect}
   B_1 \cap B_2 \;\subset\; B_1^- \cup B_2^- \; .
\end{equation}
\end{lemma}

\begin{proof}
Suppose that there exists a point $x \in B_1 \cap B_2$ with $x \notin B_1^-$
and $x \notin B_2^-$. For $k = 1,2$, the set~$B_k$ is an isolating block with
$B_k^{w-} = B_k^-$, and Ważewski's theorem yields $\tau_{B_k}(x) > 0$. Thus,
there exists an $\varepsilon > 0$ with $\varphi([0,\varepsilon],x) \subset
B_1 \cap B_2 \subset \mathrm{bd}\,B_1 \cap \mathrm{bd}\,B_2$. Now let
$t \in (0,\varepsilon)$ and~$y = \varphi(t,x)$. Then $y \in \mathrm{bd}\,B_k$,
and the backward orbit segment $\varphi((-t,0),y) = \varphi((0,t),x)$ is
contained in~$B_k$, which shows $y \notin B_k^+$. Moreover, we have
$\tau_{B_k}(y) \ge \varepsilon - t > 0$, which further implies~$y \notin B_k^-$.
This contradicts $\mathrm{bd}\,B_k = B_k^- \cup B_k^+$.
\end{proof}
In addition, we need the following modification of a definition
due to~\cite{mrozek:etal:22a}.
\begin{definition}[Brick decomposition]
\label{def:brickdecomp}
Let $A \subset \R^d$ be compact. Then a {\em brick decomposition\/} of~$A$
is a finite collection~$\cA$ of subsets of~$A$ such that the following hold.
\begin{itemize}
\item[(a)] The collection~$\cA$ covers~$A$, i.e., we have
           $A = \bigcup_{\sigma \in \cA} \sigma$.
\item[(b)] Every $\sigma \in \cA$ is a brick.
\item[(c)] Any two distinct bricks $\sigma_1, \sigma_2 \in \cA$ form a proper
           pair of bricks, i.e., they satisfy the inclusion
           $\sigma_1 \cap \sigma_2 \subset
           \mathrm{bd}\,\sigma_1 \cap \mathrm{bd}\,\sigma_2$.
\end{itemize}
\end{definition}

In contrast to~\cite[Definition~4.2]{mrozek:etal:22a}, condition~(c) does
not specify which brick contributes its exit set and which its entry set to
the intersection. A brick path $(\sigma_0, \sigma_1, \ldots)$ with
$\sigma_j \in \cA$ is called {\em maximal in~$\cA$\/}, if it is infinite, or if
it is finite and cannot be extended to a longer brick path by appending a
brick of~$\cA$. The following result collects the analogues
of~\cite[Lemma~4.3 and Proposition~4.4]{mrozek:etal:22a}, but for our
modified definitions.

\begin{proposition}[Exit sets and exit times in brick decompositions]
\label{prop:exitbrick}
Let~$\cA$ be a brick decomposition of the compact set $A \subset \R^d$.
Then the following hold.
\begin{itemize}
\item[(a)] For every $x \in A$ and every time $t > 0$ with
           $\varphi([0,t],x) \subset A$ there exists at most one brick
           $\sigma \in \cA$ with $\varphi([0,t],x) \subset \sigma$.
\item[(b)] The weak exit set and the exit set of~$A$ coincide,
           i.e., we have $A^{w-} = A^-$.
\item[(c)] For every $x \in A$, one has $x \in A^-$ if and only if
           $\tau_\sigma(x) = 0$ for every $\sigma \in \cA$ with $x \in \sigma$.
\item[(d)] For every $x \in A \setminus A^-$ there exists a unique brick
           $\sigma \in \cA$ with $x \in \sigma$ and $\tau_\sigma(x) > 0$.
\end{itemize}
\end{proposition}

\begin{proof}
For~(a), suppose that there are two bricks $\sigma_1 \neq \sigma_2$
in~$\cA$ with $\varphi([0,t],x) \subset \sigma_1 \cap \sigma_2$. In view of
Definition~\ref{def:brickdecomp}(c) and Lemma~\ref{lem:properpair}, we then
have $x \in \sigma_k^-$ for some $k \in \{1,2\}$, i.e., there exists an
$\varepsilon > 0$ with $\varphi((0,\varepsilon),x) \cap \sigma_k = \emptyset$.
This contradicts $\varphi([0,t],x) \subset \sigma_k$. The proof
of~(b) and~(c) in~\cite[Proposition~4.4]{mrozek:etal:22a} carries over
verbatim, since it only uses conditions~(a) and~(b) of the definition of
a brick decomposition, which are the same as
in~\cite[Definition~4.2]{mrozek:etal:22a}. Finally, the existence
in~(d) follows from~(c). If two distinct bricks $\sigma_1, \sigma_2 \in
\cA$ contain~$x$ and satisfy $\tau_{\sigma_k}(x) > 0$, then
$\varphi([0,t],x) \subset \sigma_1 \cap \sigma_2$ for $t =
\min\{\tau_{\sigma_1}(x), \tau_{\sigma_2}(x)\} > 0$, which is impossible
by~(a).
\end{proof}

The next result is the analogue of~\cite[Proposition~4.5]{mrozek:etal:22a},
and it shows that every forward orbit in $A \setminus A^-$ induces
a unique brick path. Its proof follows the one
of~\cite[Proposition~4.5]{mrozek:etal:22a}, but one crucial step relies 
on the original definition of proper pairs, and we therefore present
the complete modified argument.

\begin{proposition}[Brick paths induced by the flow]
\label{prop:brickpath}
Let~$\cA$ be a brick decomposition of the compact set $A \subset \R^d$. Then
for every $x \in A \setminus A^-$ exactly one of the following holds.
\begin{itemize}
\item[(a)] There exists a unique finite brick path $(\sigma_0, \sigma_1, \ldots,
           \sigma_n)$ with~$\sigma_k \in \cA$, together with associated times
           $0 = t_0 < t_1 < \cdots < t_{n+1}$, such that
           \begin{equation} \label{eq:brickpath-times}
              \varphi([t_j, t_{j+1}],x) \subset \sigma_j
              \qquad\mbox{ and }\qquad
              \varphi(t_{j+1},x) \in \sigma_j^-
           \end{equation}
           for $j = 0, \ldots, n$, as well as $\varphi(t_{n+1},x) \in A^-$ and
           $\tau_A(x) = t_{n+1}$.
\item[(b)] There exists a unique infinite brick path $(\sigma_0, \sigma_1, \ldots)$
           with $\sigma_k \in \cA$, together with associated times 
           $0 = t_0 < t_1 < \cdots$ such that~\eqref{eq:brickpath-times} 
           holds for all $j \in \N_0$. Moreover, as $j \to \infty$ we have
           $t_j \to \infty$, as well as $\tau_A(x) = \infty$.
\end{itemize}
In both cases, one has $\sigma_j \neq \sigma_{j+1}$ for all relevant~$j$.
\end{proposition}

\begin{proof}
We construct the bricks and times recursively. Let $x_0 = x$ and $t_0 = 0$.
Suppose that for some $n \ge 0$ we have constructed a point
$x_n = \varphi(t_n,x) \in A \setminus A^-$. By Proposition~\ref{prop:exitbrick}(d)
there exists a unique brick $\sigma_n \in \cA$ with $x_n \in \sigma_n$ and
$\tau_{\sigma_n}(x_n) > 0$, and since~$\tau_{\sigma_n}$ is bounded, the time
$t_{n+1} = t_n + \tau_{\sigma_n}(x_n)$ is finite. Then
$\varphi([t_n,t_{n+1}],x) \subset \sigma_n$, and Ważewski's theorem shows that
$x_{n+1} = \varphi(t_{n+1},x) = \varphi(\tau_{\sigma_n}(x_n), x_n) \in 
\sigma_n^{w-} = \sigma_n^-$. In particular, we have $\tau_{\sigma_n}(x_{n+1}) = 0$. 
If $x_{n+1} \in A^-$, then the construction stops, and otherwise we have 
$x_{n+1} \in A \setminus A^-$ and continue. In the latter case, the 
brick~$\sigma_{n+1}$ satisfies $\tau_{\sigma_{n+1}}(x_{n+1}) > 0 = 
\tau_{\sigma_n}(x_{n+1})$, and therefore $\sigma_{n+1} \neq \sigma_n$. 
Moreover, $(\sigma_n, \sigma_{n+1})$ is a proper pair by 
Definition~\ref{def:brickdecomp}(c), and the point~$x_{n+1}$ lies
in $\sigma_n \cap (\sigma_{n+1} \setminus \sigma_{n+1}^-)$, since
$\tau_{\sigma_{n+1}}(x_{n+1}) > 0$. Thus, the constructed sequence of
bricks is a brick path which satisfies~\eqref{eq:brickpath-times}.

If the construction stops after finitely many steps, then one has both
$\varphi([0,t_{n+1}],x) \subset A$ and $\varphi(t_{n+1},x) \in A^-$, so that
$\tau_A(x) = t_{n+1}$, and we are in case~(a). Otherwise, we have the inclusion
$\varphi([0,t_j],x) \subset A$ for all~$j$, and it remains to show that
$t_j \to \infty$, which then implies $\tau_A(x) = \infty$. Suppose to the
contrary that the increasing sequence~$(t_j)$ is bounded, and let
$t^* = \lim t_j$ and $x^* = \varphi(t^*,x)$. Since~$\cA$ is finite, there
exist a brick $\sigma^* \in \cA$ and indices $1 \le k_1 < k_2 < \cdots$ with
$\sigma_{k_j} = \sigma^*$ for all $j \in \N$. For every~$j$, the
point~$x_{k_j}$ belongs to $\sigma_{k_j - 1} \cap \sigma^*$, and since
$\sigma_{k_j - 1} \neq \sigma^*$, Definition~\ref{def:brickdecomp}(c)
yields $x_{k_j} \in \mathrm{bd}\,\sigma^*$. Moreover, we have the strict
inequality $\tau_{\sigma^*}(x_{k_j}) > 0$, i.e., $x_{k_j} \notin (\sigma^*)^-$.
Since~$\sigma^*$ is a strong isolating block, this implies $x_{k_j} \in
(\sigma^*)^+$, and the closedness of the entry set gives
$x^* = \lim x_{k_j} \in (\sigma^*)^+$. Hence, there exists an
$\varepsilon > 0$ with $\varphi((t^*-\varepsilon, t^*),x) \cap \sigma^* =
\emptyset$. On the other hand, $\varphi([t_{k_j},t_{k_j+1}],x)
\subset \sigma^*$ for all~$j$, and $t_{k_j} \to t^*$ with $t_{k_j} < t^*$.
This is a contradiction.

Finally, we address the claimed uniqueness. Let~$(\sigma_j')$ and~$(t_j')$ 
be any bricks and times with $t_0' = 0$ which satisfy~\eqref{eq:brickpath-times}.
We show by induction that $\sigma_j' = \sigma_j$ and $t_{j+1}' = t_{j+1}$. If
one assumes that~$t_j' = t_j$, then $\varphi([t_j,t_{j+1}'],x) \subset \sigma_j'$ 
implies $\tau_{\sigma_j'}(x_j) > 0$, and Proposition~\ref{prop:exitbrick}(d) 
yields $\sigma_j' = \sigma_j$. Furthermore, $\varphi(t_{j+1}',x) \in \sigma_j^-$
shows that the solution leaves~$\sigma_j$ immediately after time~$t_{j+1}'$,
while it stays in~$\sigma_j$ on $[t_j,t_{j+1}']$. This gives
$t_{j+1}' - t_j = \tau_{\sigma_j}(x_j)$, i.e., $t_{j+1}' = t_{j+1}$. The same
argument shows that exactly one of the alternatives~(a) and~(b) can hold.
\end{proof}

The above results allow us to establish the following analogue
of~\cite[Theorem~4.6]{mrozek:etal:22a} for the new and significantly
relaxed notion of brick decompositions.

\begin{theorem}[Periodic orbits via brick decompositions]
\label{thm:brickperiodic}
Let~$\cA$ be a brick decomposition of a compact set $A \subset \R^d$ in the
sense of Definition~\ref{def:brickdecomp}, and assume that the following hold.
\begin{itemize}
\item[(a)] The set~$A$ is an isolating block for~$\varphi$, and both~$A$ and
           its exit set $A^- = A^{w-}$ are ANRs.
\item[(b)] For either $r = 0$ or $r = 1$ we have
           $\dim H_{2n+r}(A, A^-;\Q) = \dim H_{2n+1+r}(A, A^-;\Q)$ for all
           $n \in \Z$, and not all of these homology groups are trivial.
           Here $H_*(\cdot\,;\Q)$ denotes singular homology with rational
           coefficients.
\end{itemize}
In addition, assume that~$\cA$ has a coarsening into $p \in \N$ pairwise
disjoint nonempty subcollections $\cA_0, \ldots, \cA_{p-1} \subset \cA$ with
$\bigcup_{i=0}^{p-1} \cA_i = \cA$. Set $A_i := \bigcup_{\sigma \in \cA_i}
\sigma$, and perform all index arithmetic in the cyclic group~$\Z_p$.
Then we further assume the following.
\begin{itemize}
\item[(c)] The number~$p$ satisfies $p \geq 3$.
\item[(d)] We have $A_i \cap A_{i+1} \neq \emptyset$ for all $i \in \Z_p$.
\item[(e)] We have the identity $A_i \cap A_j = \emptyset$ for all $i,j \in \Z_p$
           with $j \notin \{i-1, i, i+1\}$. In addition, we suppose that
           $A_{i-1} \cap A_i \cap A_{i+1} = \emptyset$ for all $i \in \Z_p$.
\item[(f)] For every $i \in \Z_p$, every $\sigma_0 \in \cA_i$, and every maximal
           brick path $(\sigma_0, \sigma_1, \ldots)$ in~$\cA$, there exists an
           index $k \geq 0$ such that either $\sigma_k^- \subset A^-$, or
           alternatively one has~$\sigma_k \in \cA_{i+1}$ as well as
           $\sigma_\ell \notin \cA_{i+2}$ for all $\ell = 1, \ldots, k-1$.
\end{itemize}
Then the set~$A$ contains a nontrivial periodic orbit of~$\varphi$.
\end{theorem}

\begin{proof}
The proof follows the one of~\cite[Theorem~4.6]{mrozek:etal:22a}, which
applies~\cite[Theorem~1.3]{mccord:etal:95a} to a semiflow on an adjunction
space with a global section. Only two of its ingredients have to be
modified, namely the construction of the angular map $g : A \to S^1$ and
the brick paths associated with solutions which stay in~$A$ for all
forward time. We therefore only describe these two modifications.

We begin with the angular map. For $m \in \Z_p$ let
$z_m = e^{2\pi i m/p}$, and consider the compact sets
$C_m^- = A_{m-1} \cap A_m$ and $C_m^+ = A_m \cap A_{m+1}$. They are
nonempty by~(d), and the second part of~(e) shows that they are
disjoint. Hence the function
\begin{displaymath}
   h_m(x) \; = \; \frac{\mathrm{dist}(x, C_m^-)}
     {\mathrm{dist}(x, C_m^-) + \mathrm{dist}(x, C_m^+)} ,
   \qquad x \in A_m ,
\end{displaymath}
is well-defined and continuous on~$A_m$. It takes values in~$[0,1]$,
and one has both~$h_m^{-1}(0) = C_m^-$ and~$h_m^{-1}(1) = C_m^+$. We 
now define
\begin{displaymath}
   g(x) \; = \; e^{(2\pi i\,(m + h_m(x))) / p}
   \qquad\mbox{ for }\qquad x \in A_m \; .
\end{displaymath}
This function is well-defined. For this, note that if $x \in A_m \cap A_j$ with $j \ne m$,
then the first part of~(e) yields $j = m \pm 1$. If, say, $j = m+1$,
then $x \in C_m^+ = C_{m+1}^-$, which gives $h_m(x) = 1$ and
$h_{m+1}(x) = 0$, so both formulas give the value~$z_{m+1}$. Since the
sets~$A_m$ form a finite closed cover of~$A$, the map~$g$ is continuous.
Moreover, we have $g(A_m) \subset [z_m, z_{m+1}]$, and for every
$x \in A_m$ one has
\begin{equation} \label{eq:angular-levels}
   g(x) = z_{m+1} \;\Longleftrightarrow\; x \in A_{m+1}
   \qquad\mbox{ and }\qquad
   g(x) = z_m \;\Longleftrightarrow\; x \in A_{m-1} \; .
\end{equation}
These are the properties of~$g$ which are used
in~\cite{mrozek:etal:22a}. In particular,
property~\eqref{eq:angular-levels} implies that every point
$y \in A_m \setminus A_{m+1}$ satisfies $g(y) = e^{2\pi i T}$ for some
$T \in [m/p, (m+1)/p)$. Furthermore, every $y \in A$ lies in a set of
the form $A_m \setminus A_{m+1}$. This is due to the fact that if 
$y \in A_m \cap A_{m+1}$, then $y \notin A_{m+2}$ by~(e), and therefore
$y \in A_{m+1} \setminus A_{m+2}$.

The brick decomposition itself enters the proof of the theorem only through
the analysis of points $y \in A \setminus A^-$ with $\tau_A(y) = \infty$.
For these, one uses the infinite brick path associated with~$y$
via~\cite[Proposition~4.5(b)]{mrozek:etal:22a}, which is replaced here by
Proposition~\ref{prop:brickpath}(b). The resulting path is a maximal brick
path in the sense of Definition~\ref{def:brick}, since it is infinite.
None of its exit sets~$\sigma_j^-$ is contained in~$A^-$, since otherwise
the point $\varphi(t_{j+1},y) \in \sigma_j^-$ would lie in~$A^-$, and the
path would be finite by Proposition~\ref{prop:brickpath}. Thus,
assumption~(f) applies. The remainder of the argument only uses
assumptions~(a) through~(e), Wa\.zewski's theorem for the isolating
block~$A$, and the relations~\eqref{eq:brickpath-times}. In particular,
it uses the facts that $\varphi(t_k,y) \in \sigma_{k-1} \cap \sigma_k$,
and that a brick which intersects a brick of~$\cA_{m+1}$ belongs
to~$\cA_m$, $\cA_{m+1}$, or~$\cA_{m+2}$, by~(e).
\end{proof}

The second condition in~(e) is automatically satisfied if we have $p \ge 4$
segments, since in this case $A_{i-1} \cap A_{i+1} = \emptyset$ by the first
condition. For $p = 3$, however, it has to be required separately, since it 
is needed for the construction of the angular map~$g$. The same additional 
condition is also needed in the case $p = 3$
of~\cite[Theorem~4.6]{mrozek:etal:22a}, where it was left implicit.
Similarly, we have made the choice of~$g$ explicit in order to
guarantee the level-set property~\eqref{eq:angular-levels}.

We have formulated~(b) with rational coefficients, since the proof
of~\cite[Theorem~4.6]{mrozek:etal:22a} is based
on~\cite[Theorem~1.3]{mccord:etal:95a}, which relies on the relation
between fixed point indices and the Conley index via zeta functions, and
therefore requires a field of characteristic zero. This is the only place
in the paper where rational coefficients are required, i.e., all results
other than Theorems~\ref{thm:brickperiodic} and~\ref{thm:mvfperiodic} are
valid for homology with coefficients in an arbitrary field~$F$. Whether
Theorem~\ref{thm:brickperiodic} remains true for coefficients in a finite
field is an open question.
\subsection{Brick decompositions via multivector fields}
\label{subsec:mvbricks}
We now return to the setting of Section~\ref{sec:construction}, and show that
under a natural dynamical condition, the multivectors of a strongly accumulating
multivector field automatically give rise to a brick decomposition, whose brick
paths can be read off from a simple directed graph.

\begin{definition}[Multivector digraph]
\label{def:mvdigraph}
Let~$\cV$ be a multivector field on~$\cX^\circ$. The {\em multivector
digraph\/}~$G_\cV$ has the multivectors of~$\cV$ as vertices, and it 
contains a directed edge from~$V$ to~$W$ if and only if $V \neq W$ 
and $\mathrm{mo}\,V \cap W \neq \emptyset$. For a subcollection
$\cC \subset \cV$, we let~$G_\cC$ denote the subgraph of~$G_\cV$ 
induced by~$\cC$.
\end{definition}

Since the only way to leave a multivector under the flow map~$\Pi_\cV$
of~(\ref{def:piv}) is through its mouth, the digraph~$G_\cV$ describes the
dynamics of~$\cV$ at the level of multivectors. This graph was used 
in~\cite{thorpe:26a} to find isolated invariant sets and suitable 
coarsenings. We begin by showing that sets which are convex in~$G_\cV$ 
are locally closed. Recall that a subcollection $\cC \subset \cV$ is 
{\em convex\/} in~$G_\cV$, if every directed path in~$G_\cV$ which starts
and ends in~$\cC$ is contained in~$\cC$. For example, the vertex set of
every strongly connected component of~$G_\cV$ is convex.

\begin{lemma}[Convex sets in the multivector digraph]
\label{lem:digraphconvex}
Let~$\cV$ be a multivector field on~$\cX^\circ$, and let $\cC \subset \cV$
be convex in~$G_\cV$. Then $\cU = \bigcup \cC$ is locally closed and
$\cV$-compatible.
\end{lemma}

\begin{proof}
The set~$\cU$ is clearly $\cV$-compatible. By
Proposition~\ref{prop:locallyclosed}(c) it suffices to show that~$\cU$ is
convex with respect to the face relation. Let $x, z \in \cU$ and
$y \in \cX^\circ$ with $x \le y \le z$ be given, and let $V_x, V_y, V_z \in \cV$
denote the multivectors which contain~$x$, $y$, and~$z$, respectively. 
If $V_y = V_x$ or $V_y = V_z$, then $y \in \cU$. Otherwise, we have 
$y \in \mathrm{cl}\,V_z \setminus V_z = \mathrm{mo}\,V_z$ and 
$x \in \mathrm{cl}\,V_y \setminus V_y = \mathrm{mo}\,V_y$, i.e., the 
digraph~$G_\cV$ contains the edges $V_z \to V_y$ and $V_y \to V_x$. 
This yields a directed path from $V_z \in \cC$ to $V_x \in \cC$ 
through~$V_y$, and the convexity of~$\cC$ implies $V_y \in \cC$, 
i.e., $y \in \cU$. Note that the case $V_x = V_z$ is included 
in this argument.
\end{proof}

For the remainder of this section, we assume that~(H1) and~(H2) are
satisfied, that the family~$\cX^+$ is closed, and that~$\cV$ is a 
strongly accumulating multivector field on~$\cX^\circ$, such as the 
finest one~$\cV_\varphi^s$ from Theorem~\ref{thm:strongflowmvf}(a). For 
every $V \in \cV$ we consider the compact set
\begin{displaymath}
   B_V \; = \; |\mathrm{cl}\,V| \; ,
\end{displaymath}
which by Theorem~\ref{thm:strongisoblock} is a strong isolating block 
with $B_V^- = |\mathrm{mo}\,V|$ and $B_V^+ = |\mathrm{mo}\,V^*|$.

\begin{lemma}[Multivectors induce proper pairs and brick paths]
\label{lem:mvbricks}
Assume that~(H1) and~(H2) are satisfied, that the family~$\cX^+$ is
closed, and let~$\cV$ be a strongly
accumulating multivector field on~$\cX^\circ$. Then for any two distinct
multivectors $V, W \in \cV$ the following hold.
\begin{itemize}
\item[(a)] The sets~$B_V$ and~$B_W$ are distinct, and they satisfy
           $B_V \cap B_W \subset \mathrm{bd}\,B_V \cap \mathrm{bd}\,B_W$.
\item[(b)] We have $B_V \cap (B_W \setminus B_W^-) \neq \emptyset$ if and only
           if $\mathrm{mo}\,V \cap W \neq \emptyset$, i.e., if and only
           if~$G_\cV$ contains the edge $V \to W$.
\end{itemize}
In particular, if~$B_V$ and~$B_W$ are bricks, then $(B_V,B_W)$ is a proper
pair of bricks, and it satisfies~\eqref{eq:brickpath-cond} if and only
if $V \to W$ is an edge of~$G_\cV$.
\end{lemma}

\begin{proof}
(a) By Theorem~\ref{thm:flowmvf}(c), the multivector~$V$ contains a
toplex~$\omega$. If we had $B_V = B_W$, then Proposition~\ref{prop:ptocellmap}
would imply $\mathrm{cl}\,V = \mathrm{cl}\,W$, and therefore $\omega \in
\mathrm{cl}\,W$. Since toplexes are maximal with respect to the face relation,
this yields $\omega \in W$, which contradicts $V \cap W = \emptyset$. 

Now let $x \in B_V \cap B_W$ be arbitrary, and consider
$\sigma = \Sigma(x) \in \mathrm{cl}\,V \cap \mathrm{cl}\,W$. In the 
following we will show that $x \in \mathrm{bd}\,B_V$, and the inclusion 
$x \in \mathrm{bd}\,B_W$ follows by symmetry. If $\sigma \notin V$, then
$\sigma \in \mathrm{mo}\,V$, and Theorem~\ref{thm:isoblock}(a) furnishes
$x \in |\mathrm{mo}\,V| = B_V^- \subset \mathrm{bd}\,B_V$. If, on the
other hand, one has $\sigma \in V$, then $\sigma \notin W$, and 
$\sigma \in \mathrm{cl}\,W$ implies the existence of a cell $\rho \in W$
such that~$\sigma \le \rho$. If we had $\rho \in
\mathrm{cl}\,V$, then $\rho \in \mathrm{mo}\,V$, and the closedness of the
mouth of the locally closed set~$V$ would give $\sigma \in \mathrm{mo}\,V$,
which is impossible. Thus $\rho \notin \mathrm{cl}\,V$, and
Proposition~\ref{prop:opencellspartition} shows that the open
cell~$\stackrel{\circ}{\rho}$ is disjoint from~$B_V$. Since
$x \in \; \stackrel{\circ}{\sigma} \; \subset \rho = 
\mathrm{cl}\stackrel{\circ}{\rho}$, the point~$x$ is a limit 
of points outside of~$B_V$, and therefore $x \in \mathrm{bd}\,B_V$.

(b) By Theorem~\ref{thm:isoblock}(a) and Proposition~\ref{prop:support-repbl} 
one has $B_W \setminus B_W^- = |\mathrm{cl}\,W| \setminus |\mathrm{mo}\,W| = |W|$, 
and therefore $B_V \cap (B_W \setminus B_W^-) = |\mathrm{cl}\,V \cap W|$. Since
$V \cap W = \emptyset$, we have $\mathrm{cl}\,V \cap W = \mathrm{mo}\,V \cap W$,
which proves~(b). The final statement is an immediate consequence of~(a) and~(b).
\end{proof}

We can now state our main criterion for the existence of periodic orbits.
All of its assumptions, with the exception of the dynamical
hypothesis~(D), are formulated purely in terms of the multivector
field~$\cV$ and the underlying cellular decomposition, and they can
therefore be verified by finite computations.

\begin{theorem}[Periodic orbits via multivector fields]
\label{thm:mvfperiodic}
Assume that~(H1) and~(H2) are satisfied, that the family~$\cX^+$ is
closed, and let~$\cV$ be a strongly
accumulating multivector field on~$\cX^\circ$. Let $\cU \subset \cX^\circ$ be
locally closed and $\cV$-compatible, for example the union of a convex
subcollection of~$G_\cV$, and let $\cC = \{ V \in \cV \mid V \subset \cU \}$.
Assume that the following hold.
\begin{itemize}
\item[(D)]  For every $V \in \cC$, every solution of~$\varphi$ leaves the
            set~$B_V$, i.e., we have $\mathrm{Inv}(B_V,\varphi) = \emptyset$.
\item[(L)]  For either $r = 0$ or $r = 1$ we have
            $\dim H_{2n+r}(\cU) = \dim H_{2n+1+r}(\cU)$ for all $n \in \Z$,
            and not all of these Lefschetz homology groups are trivial,
            where the Lefschetz homology is computed over the
            field~$F = \Q$.
\end{itemize}
Moreover, assume that there exist pairwise disjoint nonempty subcollections
$\cC_0, \ldots, \cC_{p-1}$ of~$\cC$ with union~$\cC$, and let
$\cU_i = \bigcup \cC_i$, where again all index arithmetic is performed
in~$\Z_p$. As in the case of brick paths, a directed path in~$G_\cC$ is
called {\em maximal\/}, if it is infinite, or if its last vertex has no
outgoing edge in~$G_\cC$. Suppose that the following hold.
\begin{itemize}
\item[(C1)] The number~$p$ satisfies $p \ge 3$.
\item[(C2)] We have $\mathrm{cl}\,\cU_i \cap \mathrm{cl}\,\cU_{i+1} \neq
            \emptyset$ for all $i \in \Z_p$.
\item[(C3)] We have the identity $\mathrm{cl}\,\cU_i \cap \mathrm{cl}\,\cU_j = 
            \emptyset$ for all $i,j \in \Z_p$ which satisfy $j \notin \{i-1,i,i+1\}$. 
            In addition, we suppose that $\mathrm{cl}\,\cU_{i-1} \cap \mathrm{cl}\,\cU_i 
            \cap \mathrm{cl}\,\cU_{i+1} = \emptyset$ for all $i \in \Z_p$.
\item[(C4)] For every $i \in \Z_p$, every $V_0 \in \cC_i$, and every maximal
            directed path $(V_0, V_1, \ldots)$ in the digraph~$G_\cC$, there
            exists a $k \ge 0$ such that either $\mathrm{mo}\,V_k \subset
            \mathrm{mo}\,\cU$ is satisfied, or alternatively we have
            $V_k \in \cC_{i+1}$ as well as $V_\ell \notin \cC_{i+2}$
            for all $\ell = 1, \ldots, k-1$.
\end{itemize}
Then the set $|\mathrm{cl}\,\cU|$ contains a nontrivial periodic orbit
of~$\varphi$.
\end{theorem}
\begin{figure}[tb]
\centering
\tikzsetnextfilename{bricks}%
\newcommand{\brickcolor}[1]{\ifcase#1 oisky\or oiorange\or oipurple\fi}
\begin{tikzpicture}[scale=0.97]
  \begin{scope}
    \foreach \k in {0,...,8} {
      \pgfmathsetmacro{\aa}{90+40*\k}
      \pgfmathsetmacro{\ab}{130+40*\k}
      \pgfmathtruncatemacro{\g}{int(\k/3)}
      \fill[\brickcolor{\g}!35] (\aa:1.2) arc[start angle=\aa, end angle=\ab,
        radius=1.2] -- (\ab:2.4) arc[start angle=\ab, end angle=\aa,
        radius=2.4] -- cycle;
      \draw[black!45, line width=0.6pt] (\aa:1.2) -- (\aa:2.4);}
    \draw[black!45, line width=0.6pt] (0,0) circle (1.2) (0,0) circle (2.4);
    \foreach \s/\ph in {1/100,-1/280} {
      \draw[oigreen!75, line width=1.0pt]
        plot[variable=\t, domain=0:660, samples=160, smooth]
          ({\t+\ph}:{1.8+\s*0.6*exp(-\t/170)});
      \foreach \t in {25,145,265,385,505} {
        \pgfmathsetmacro{\ra}{1.8+\s*0.6*exp(-\t/170)}
        \pgfmathsetmacro{\rb}{1.8+\s*0.6*exp(-(\t+6)/170)}
        \draw[oigreen!75, line width=1.0pt, -{Stealth[length=5pt,width=4.5pt]}]
          ({\t+\ph}:\ra) -- ({\t+\ph+6}:\rb);}}
    \draw[oivermillion, line width=1.6pt] (0,0) circle (1.8);
    \foreach \a in {90,210,330}
      \draw[black, line width=2.0pt] (\a:1.2) -- (\a:2.4);
    \node at (150:2.75) {$A_0$}; \node at (270:2.75) {$A_1$};
    \node at (30:2.75) {$A_2$};
    \node at (0,-3.35) {(a) bricks $B_V$ and the flow};
  \end{scope}
  \begin{scope}[xshift=6.2cm]
    \draw[black!30, line width=0.6pt] (0,0) circle (1.2) (0,0) circle (2.4);
    \foreach \k in {0,...,8} {
      \pgfmathsetmacro{\aa}{90+40*\k}
      \draw[black!30, line width=0.6pt] (\aa:1.2) -- (\aa:2.4);}
    \foreach \k in {0,...,8} {
      \pgfmathsetmacro{\am}{110+40*\k}
      \pgfmathsetmacro{\an}{110+40*\k+40}
      \draw[black, line width=1.0pt, -{Stealth[length=6pt,width=5pt]},
            shorten <=5pt, shorten >=5pt]
        (\am:1.8) arc[start angle=\am, end angle=\an, radius=1.8];}
    \foreach \k in {0,...,8} {
      \pgfmathsetmacro{\am}{110+40*\k}
      \pgfmathtruncatemacro{\g}{int(\k/3)}
      \filldraw[fill=\brickcolor{\g}, draw=black, line width=0.6pt]
        (\am:1.8) circle (3.6pt);}
    \node at (150:2.75) {$\cC_0$}; \node at (270:2.75) {$\cC_1$};
    \node at (30:2.75) {$\cC_2$};
    \node at (0,-3.35) {(b) the digraph $G_\cC$};
  \end{scope}
\end{tikzpicture}
\caption{Schematic illustration of Theorem~\ref{thm:mvfperiodic} for an
attracting periodic orbit, which is shown in vermillion. (a)~The set
$A = |\mathrm{cl}\,\cU|$ is an annulus which is decomposed into nine
bricks~$B_V$ with $V \in \cC$. Solutions spiral toward the periodic orbit,
and therefore every brick is entered through its two arcs and through one
of its radial sides, and it is left through its other radial side. Since
$A^- = \emptyset$ and~$A$ is an annulus, assumption~(L) is satisfied. The
bricks are colored according to the subcollections~$\cC_0$, $\cC_1$,
and~$\cC_2$, i.e., we have $p = 3$, and the thick radial segments are the
sets $A_i \cap A_{i+1}$. (b)~The corresponding multivector digraph~$G_\cC$.
Every maximal path starting in~$\cC_i$ reaches~$\cC_{i+1}$ before it
reaches~$\cC_{i+2}$, i.e., also~(C4) is satisfied.}
\label{fig:bricks}
\end{figure}
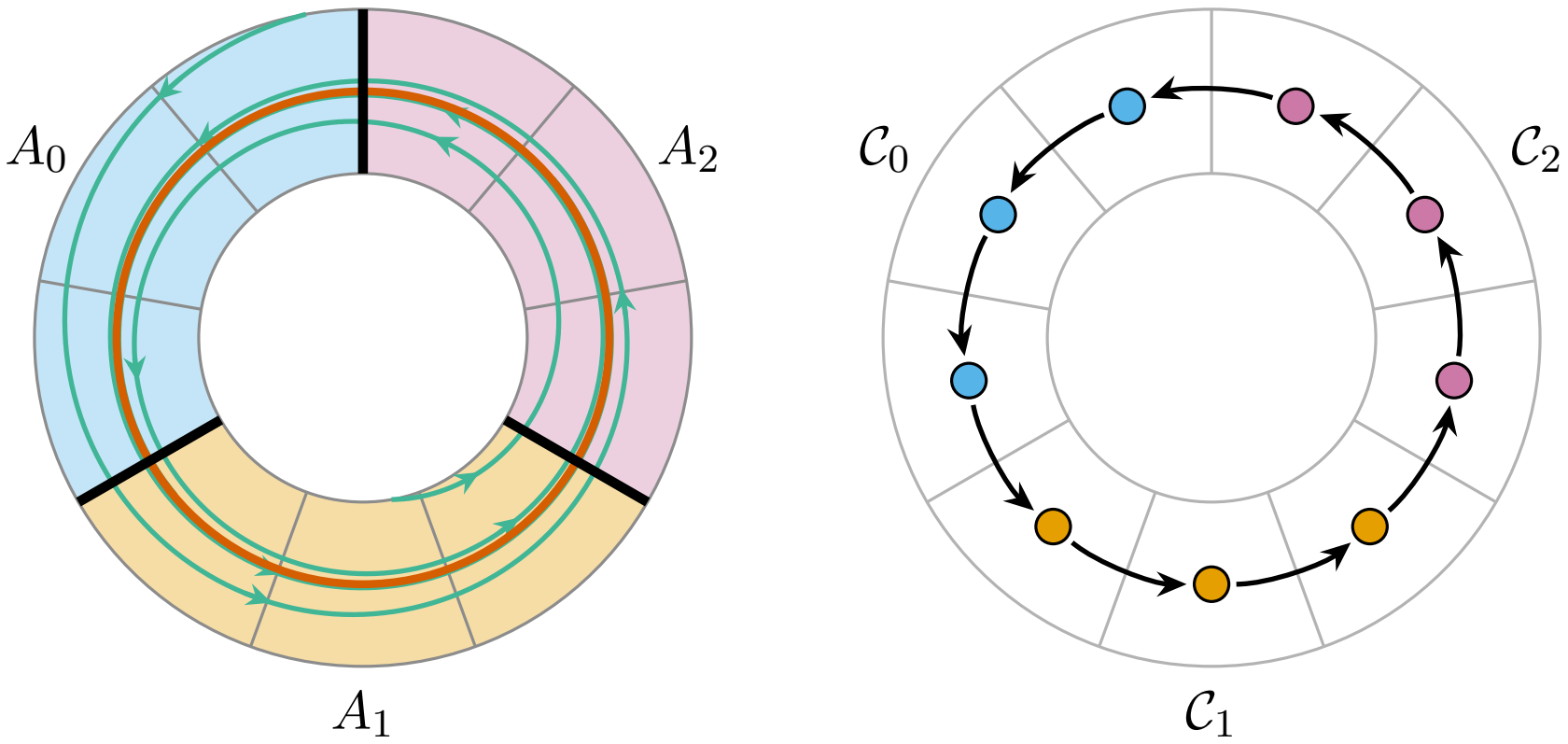

\begin{proof}
We verify the assumptions of Theorem~\ref{thm:brickperiodic} for
$A = |\mathrm{cl}\,\cU|$ and $\cA = \{ B_V \mid V \in \cC \}$, together
with the coarsening $\cA_i = \{ B_V \mid V \in \cC_i \}$. In view of
Theorem~\ref{thm:strongisoblock} and~(D), every~$B_V$ with $V \in \cC$ is a
brick. Moreover, we have $A = \bigcup_{V \in \cC} B_V$, and
Lemma~\ref{lem:mvbricks}(a) shows that~$\cA$ is a brick decomposition
of~$A$, and that $V \mapsto B_V$ is a bijection between~$\cC$ and~$\cA$.
In particular, the subcollections~$\cA_i$ are pairwise disjoint and nonempty,
and~(c) follows from~(C1).

According to Theorem~\ref{thm:isoblock}, the set~$A$ is an isolating block
with exit set $A^- = |\mathrm{mo}\,\cU|$. Since~$\mathrm{cl}\,\cU$
and~$\mathrm{mo}\,\cU$ are closed subfamilies of~$\cX$, both~$A$ and~$A^-$
are compact ANRs by Proposition~\ref{prop:anr}, which establishes~(a).
Furthermore, Theorem~\ref{thm:isoblock}(c), applied with coefficients in 
the field $F = \Q$, gives $H_*(A,A^-;\Q) \cong H_*(\cU)$, and therefore~(b)
follows from~(L). Next, we have
$A_i = \bigcup_{V \in \cC_i} |\mathrm{cl}\,V| = |\mathrm{cl}\,\cU_i|$,
and Proposition~\ref{prop:support-repbl} yields $A_i \cap A_j =
|\mathrm{cl}\,\cU_i \cap \mathrm{cl}\,\cU_j|$, as well as
$A_{i-1} \cap A_i \cap A_{i+1} = |\mathrm{cl}\,\cU_{i-1} \cap
\mathrm{cl}\,\cU_i \cap \mathrm{cl}\,\cU_{i+1}|$. Since a subfamily
of~$\cX$ is empty if and only if its support is empty, (d) and~(e) are
equivalent to~(C2) and~(C3), respectively.

It remains to verify~(f). By Lemma~\ref{lem:mvbricks}, a sequence of bricks
$(B_{V_0}, B_{V_1}, \ldots)$ in~$\cA$ is a brick path if and only if
$(V_0, V_1, \ldots)$ is a directed path in~$G_\cC$. In particular, a finite
brick path ending in~$B_{V_k}$ can be extended within~$\cA$ if and only
if~$V_k$ has an outgoing edge in~$G_\cC$, i.e., the correspondence preserves
maximality. Moreover, $B_{V_k}^- = |\mathrm{mo}\,V_k|$ and
$A^- = |\mathrm{mo}\,\cU|$ show that $B_{V_k}^- \subset A^-$ is equivalent
to $\mathrm{mo}\,V_k \subset \mathrm{mo}\,\cU$. Thus~(f) follows from~(C4),
and Theorem~\ref{thm:brickperiodic} completes the proof.
\end{proof}

We close this section with a few comments on Theorem~\ref{thm:mvfperiodic}.
The structure of its assumptions is illustrated schematically in
Figure~\ref{fig:bricks}. In view of Theorem~\ref{thm:isoblock}(c), the
Conley index of every set~$B_V$ with $V \in \cC$ is given by~$CH_*(V)$, 
and hypothesis~(D) therefore implies that all multivectors in~$\cC$ are 
regular. Conversely, a regular multivector only guarantees that the Conley 
index of~$B_V$ is trivial, which in general does not imply that its 
invariant part is empty. Hypothesis~(D) is the only assumption of the 
theorem which is not purely combinatorial. For sufficiently fine cellular 
decompositions, it can be expected to hold for all regular multivectors 
which are small compared to the scale of the recurrent dynamics of~$\varphi$,
and it could be verified rigorously, for example, using an appropriate 
Lyapunov-type function on each brick. Moreover, in view of
Lemma~\ref{lem:digraphconvex}, a natural choice for~$\cU$ is 
the union of a strongly connected component of~$G_\cV$ whose 
Lefschetz homology satisfies~(L), such as a Morse set of the 
finest Morse decomposition of~$\cV$ whose Conley index is that 
of a periodic orbit.

\section{Outlook}
\label{sec:outlook}
While the results of this paper guarantee that for any given discretization
of phase space one can construct a strongly accumulating multivector field
which provides dynamical information about the underlying flow, it is 
certainly possible that this multivector field consists of a single multivector,
and in such a situation this gives no useful insight. Near strongly rotating foci, we observed 
numerically that the multivector of the flow-induced multivector field which 
contains the equilibrium covers a fixed fraction of a neighborhood of the 
equilibrium, independently of the resolution of the triangulation, in two and 
three dimensions. While the dynamical transitions themselves remain small, 
the iterative merging of locally closed hulls in Theorem~\ref{thm:dyntrans} 
propagates around the equilibrium. Since multivectors have to be locally 
closed, every accumulating multivector field on a non-adapted triangulation is 
at least this coarse. A natural remedy in such situations
are cellular decompositions which are adapted to the dynamics. For example, 
if a closed surface which is transverse to the flow, such as the boundary 
of an isolating block of the equilibrium, is contained in the triangulation 
as a subcomplex, then no dynamical transition crosses it. Examples are the 
periodic orbits of rotated vector fields in Section~\ref{subsec:vdp} and 
the level sets of a Lyapunov function in Section~\ref{subsec:knot}. For 
general surfaces in three dimensions, however, the locally closed hulls 
can still leak around the edges where entrance and exit parts of the 
surface meet. The systematic construction of cellular decompositions 
which are adapted to the dynamics is therefore an important direction
for future work. Nevertheless, it is possible to prove a general result
which states that for any smooth flow with a fixed finite Morse 
decomposition there exists a triangulation of the phase region for 
which the approach of this paper yields a combinatorial multivector 
field with the same Conley-Morse graph. This will be shown in a 
forthcoming paper.

We would like to emphasize that a validated implementation of the 
dynamical transitions based on interval arithmetic would turn all 
results of this paper into computer-assisted proofs, see 
Remark~\ref{rem:computetransitions}. Similarly, hypothesis~(D) of
Theorem~\ref{thm:mvfperiodic} could be verified rigorously, for example
via Lyapunov-type functions on the individual bricks. Moreover, Theorem~\ref{thm:dyntrans}
applies to arbitrary prescribed dynamical transitions, and it therefore 
opens the door to the application of combinatorial topological dynamics 
to sampled data.

Finally, every Morse decomposition of a multivector field on a
Lefschetz complex gives rise to a Conley complex and a connection
matrix~\cite{mrozek:wanner:25a}, which encode information about the
connections between the Morse sets, see Section~\ref{subsec:knot} for
an example. Moreover, 
since the construction of the flow-induced multivector field is 
local, it is also well-suited for the study of parameter-dependent
problems. Taken together, for low-dimensional systems the approach
developed in this paper enables the study of global attractors and how 
they change under parameter variations. Such results could potentially
provide information even for partial differential equation models such 
as the Cahn-Hilliard equation~\cite{maier:etal:07a} discussed in 
Section~\ref{subsec:ch3d}, since for certain parameter ranges the 
structure of its global attractor resembles the one for its 
low-dimensional Galerkin projection.

\section*{Data availability}
The Julia programs and the data files which reproduce all computations
and figures of Section~\ref{sec:useful_example}, see~\cite{thorpe:wanner:p26b},
are available in the public repository at the address
\url{https://github.com/almost6heads/global-mvf-dynamics}.

\section*{Use of generative-AI tools declaration}
The authors declare that they have used artificial intelligence (AI)
tools in the creation of this article, i.e., the AI assistant Claude
Opus~5.5 (Anthropic), through the command-line tool Claude Code.

The mathematical content of this
paper, including all results and their proofs, is based on the
dissertation~\cite{thorpe:26a} of the first author and on detailed notes
of the second author. The AI tools were used to help formulate, draft,
and edit the text, to check the written arguments for gaps, and to
prepare figures. In addition, they were used to help write the Julia
programs for the examples in Section~\ref{sec:useful_example}. These
programs are based on the package {\tt ConleyDynamics.jl\/}, which was
written by the second author largely without the use of AI tools. The
authors reviewed and verified all content, including all mathematical
statements and proofs, and they take full responsibility for the
content of this paper.

\section*{Acknowledgments}
We would like to thank Jakub Le\'{s}kiewicz for suggesting the
vector field with a knotted periodic orbit which is used in
Section~\ref{subsec:knot}. The research of T.W.\ was partially
supported by the Simons Foundation Awards~581334 
and~SFI-MPS-TSM-00013686.

\bibliographystyle{abbrv}
\end{document}